%% file: mzhr_maks_inject_fund.tex
\documentclass[12pt, reqno]{amsart}
\usepackage[utf8]{inputenc}
\usepackage[english]{babel}
\usepackage{amsmath}
\usepackage{amsfonts}
\usepackage{amssymb}
\usepackage{amsthm}
\usepackage{mathtools}
\usepackage[shortlabels]{enumitem}

\usepackage[dvipsnames]{xcolor}
\usepackage{booktabs}

\usepackage{bm} % bold font for greek letters

\usepackage{hyperref}
\hypersetup{
    hypertexnames=false,
    colorlinks,
    linkcolor={red!50!black},
    citecolor={blue!50!black},
    urlcolor={blue!80!black}
}

\usepackage{graphicx}
\usepackage[all,color]{xy}
\usepackage[margin=2.7cm]{geometry}

\input{macro_main.tex}
\title[Lifting orbits of smooth functions]
{Lifting orbits of smooth functions on surfaces along orientable double cover}

\author{Bohdan Mazhar}
\address{Department of Algebra and Topology, Institute of Mathematics of NAS of Ukraine, Teresh\-chenkivska str. 3, Kyiv, 01601, Ukraine}
\email{mazhar@imath.kiev.ua}

\author{Sergiy Maksymenko}
\address{Department of Algebra and Topology, Institute of Mathematics of NAS of Ukraine, Teresh\-chenkivska str. 3, Kyiv, 01601, Ukraine}
\curraddr{}

\email{maks@imath.kiev.ua}


\begin{document}

\begin{abstract}
Let $N$ be a compact surface and $P$ be either the real line $\mathbb{R}$ or the circle $S^1$.
The paper continues a series of works related with the study of the natural right action $C^{\infty}(N,P)\times\mathcal{D}(N)\to C^{\infty}(N,P)$, $(f,h)\mapsto f\circ h$, of the diffeomorphism group $\mathcal{D}(N)$ of $N$ on the space $C^{\infty}(N,P)$ of smooth maps $f\colon N \to P$.
For $f\in C^{\infty}(N,P)$ denote by $\mathcal{O}(f) = \{f \circ h \mid h \in \mathcal{D}(N)\}$ the orbit of $f$ with respect to that action.

Suppose $N$ is connected and nonorientable.
Let also $p\colon \widetilde{N} \to N$ be the oriented double covering of $N$, $f\in C^{\infty}(N,P)$, and $\widetilde{f} = f \circ p \colon \widetilde{N} \to P$ be the induced map from $\widetilde{N}$.

We first observe that for every $f\in C^{\infty}(N,P)$ the composition map $\theta\colon C^{\infty}(N,P) \to C^{\infty}(\widetilde{N},P)$, $\theta(g) = g\circ p$, sends the orbit $\mathcal{O}(f)$ into the orbit $\mathcal{O}(\widetilde{f})$.
Further for a large set of smooth maps $f\colon N \to P$, containing all Morse maps, we prove that the induced map $\theta\colon \mathcal{O}(f) \to \mathcal{O}(\widetilde{f})$ is $\pi_1$-injective and yields isomorphisms between the corresponding higher homotopy groups. 
\end{abstract}

\maketitle

\input{text.tex}

\bibliographystyle{plainurl} %amsalpha %apsrev %plain %nature %gost780u .....
\bibliography{biblio}

\end{document}

%% file: macro_main.tex
\newcommand\mycolor[2]{#2}

\setlist[enumerate]{itemsep=0.3ex, topsep=0.3ex, label={\rm(\arabic*)}}
\setlist[itemize]{itemsep=0.3ex, topsep=0.3ex, leftmargin=4ex}

\newtheoremstyle{plainupright} % name
  {3pt}   % Space above
  {3pt}   % Space below
  {\normalfont} % Body font (upright)
  {}      % Indent amount
  {\bfseries} % Theorem head font
  {.}     % Punctuation after theorem head
  { }     % Space after theorem head
  {}      % Theorem head spec

\newtheorem*{theorem*}{Theorem}
\newtheorem*{proposition*}{Proposition}
\newtheorem*{remark*}{Remark}

\newtheorem{aclaim}{Claim}

\newtheorem{subtheorem}[subsubsection]{Theorem}
\newtheorem{sublemma}[subsubsection]{Lemma}

\newtheorem{subcorollary}[subsubsection]{Corollary}

\newtheorem{subremark}[subsubsection]{Remark}

\newtheorem{subcounterexample}[subsubsection]{Counterexample}
\newtheorem{subdefinition}[subsubsection]{Definition}

\makeatletter
\@addtoreset{subsection}{section}
\@addtoreset{equation}{section}
\@addtoreset{figure}{section}
\@addtoreset{table}{section}
\makeatother

\newcommand{\firstenumnoindent}[1]{%
  \ifnum\value{enumi}=1 \hspace*{-\parindent}\fi #1%
}

\makeatletter
\newcommand\testshape{family=\f@family; series=\f@series; shape=\f@shape.}
\def\myemphInternal#1{\if n\f@shape%
\begingroup\itshape #1\endgroup\/%
\else\begingroup\sf\itshape\small #1\endgroup%
\fi}
\def\myemph{\futurelet\testchar\MaybeOptArgmyemph}
\def\MaybeOptArgmyemph{\ifx[\testchar \let\next\OptArgmyemph
                 \else \let\next\NoOptArgmyemph \fi \next}
\def\OptArgmyemph[#1]#2{\index{#1}\myemphInternal{#2}}
\def\NoOptArgmyemph#1{\myemphInternal{#1}}
\makeatother

\newcommand\term[1]{\textsf{#1}}

\newcommand\gen[1]{\langle#1\rangle}
\newcommand\monoArrow{\lhook\joinrel\rightarrow}

\newcommand\amatr[4]{\bigl(\!\begin{smallmatrix}#1\ &#2\\[0.5mm] #3\ &#4 \end{smallmatrix}\!\bigr)}
\newcommand\avect[2]{\left(\begin{smallmatrix}#1 \\ #2 \end{smallmatrix}\right)}
\newcommand\uobrackets[7]{\underbrace{#1#2\mathrlap{\overbrace{\phantom{#3#4#5}}^{#7}}#3}_{#6}#4\,#5}

\newcommand\Aman{A}
\newcommand\Bman{B}

\newcommand\Fman{F}
\newcommand\Gman{G}

\newcommand\Kman{K}

\newcommand\Qman{Q}

\newcommand\Uman{U}
\newcommand\Vman{V}
\newcommand\Wman{W}
\newcommand\Xman{X}
\newcommand\Yman{Y}

\newcommand\bC{\mathbb{C}}
\newcommand\bD{\mathbb{D}}

\newcommand\bR{\mathbb{R}}
\newcommand\bZ{\mathbb{Z}}
\newcommand\id{\mathrm{id}}                % identity map
\newcommand\Int[1]{\operatorname{Int}(#1)} % interior
\newcommand\Cl[1]{\overline{#1}}           % closure
\newcommand\eps{\varepsilon}                   % epsilon
\newcommand\restr[2]{#1\vert_{#2}}

\newcommand\GL{\mathrm{GL}}

\newcommand\SO{\mathrm{SO}}
\newcommand\Ort{\mathrm{O}}

\newcommand\GLZ[1]{\GL(#1,\bZ)}
\newcommand\Aut{\operatorname{Aut}}       % automorphisms
\newcommand\Diff{\mathcal{D}}       % diffeomorphisms
\newcommand\RP[1]{\mathbb{RP}^{#1}}

\newcommand\Dih{\mathrm{Dih}}       % Dihedral extension
\newcommand\Cr[1]{\mathcal{C}^{#1}}
\newcommand\Cinfty{\mathcal{C}^{\infty}}
\newcommand\Crm[3]{\Cr{#1}\!\left(#2,#3\right)}
\newcommand\Ci[2]{\mathcal{C}^{\infty}(#1,#2)}               % space of C^\infty maps
\newcommand\fixsymbol{\mathrm{fix}}%{\!\times}
\newcommand\invsymbol{}
\newcommand\nbsymbol{\mathrm{nb}}
\newcommand\folsymbol{*}%{\approx}

\newcommand\DiffInv[3][\empty]{\Diff_{\invsymbol}(#2,#3\ifx\empty #1\relax\else,#1\fi)}

\newcommand\DiffFix[3][\empty]{\Diff_{\fixsymbol}(#2,#3\ifx\empty #1\relax\else,#1\fi)}

\newcommand\DiffNb[3][\empty]{\Diff_{\nbsymbol}(#2,#3\ifx\empty #1\relax\else,#1\fi)}

\newcommand\DiffHFix[3][\empty]{\Diff^{0}_{\fixsymbol}(#2,#3\ifx\empty #1\relax\else,#1\fi)}

\newcommand\DiffHNb[3][\empty]{\Diff^{0}_{\nbsymbol}(#2,#3\ifx\empty #1\relax\else,#1\fi)}

\newcommand\DiffPlusFix[3][\empty]{\Diff^{+}_{\fixsymbol}(#2,#3\ifx\empty #1\relax\else,#1\fi)}

\newcommand\FDiff[2][\empty]{\Diff^{\folsymbol}(#2\ifx\empty #1\relax\else,#1\fi)}
\newcommand\FDiffFix[2][\empty]{\Diff^{\folsymbol}_{\fixsymbol}(#2\ifx\empty #1\relax\else,#1\fi)}
\newcommand\FDiffA[2][\empty]{\Diff^{=}(#2\ifx\empty #1\relax\else,#1\fi)}

\newcommand\VBAut[2][\empty]{\GL(#2\ifx\empty #1\relax\else,#1\fi)}

\newcommand\DiffLP{\Diff}  % leaf preserving diffeomorphisms
\newcommand\DiffLPInv[3][\empty]{\DiffLP_{inv}(#2,#3\ifx\empty#1\relax\else,#1\fi)}

\newcommand\DiffLPFix[3][\empty]{\DiffLP_{fix}(#2,#3\ifx\empty#1\relax\else,#1\fi)}

\newcommand\DiffLPNb[3][\empty]{\DiffLP_{nb}(#2,#3\ifx\empty#1\relax\else,#1\fi)}

\newcommand\func{f}
\newcommand\gfunc{g}

\newcommand\apt{a}

\newcommand\zpt{z}

\newcommand\rotact{\rho}

\newcommand\tShiftX[1]{\mathbf{r}_{#1}}
\newcommand\tShiftZW[2]{\tShiftX{(#1,#2)}}
\newcommand\tLinDif[1]{\mathbf{m} _{#1}}

\newcommand\tsigma{\tilde{\sigma}}

\newcommand\torShiftLongitK[1][\empty]{r_{#1}}  % torus: rotation along longitude by 2\pi i/k
\newcommand\torMeridRefl{\bm{\mu}}              % torus: reflection of meridians
\newcommand\torMeridTwist{\bm{\tau}}            % torus: Deth twist along meridian

\newcommand\klnYHomeo{\mathbf{y}}        % Klein bottle: mutual reflection of parallel and meridian
\newcommand\klnMerTwist{\bm{\theta}}     % Klein botle: Deth twist along meridian
\newcommand\liftklnMeridTwist{\tilde{\klnMerTwist}}   % Klein botle: Deth twist along meridian

\newcommand\unityRoot[1][\empty]{\zeta_{#1}}

\newcommand\Holom[1]{\mathbf{H}(#1)}
\newcommand\HolomId[1]{\mathbf{H}_{\id}(#1)}
\newcommand\torHolom{\Holom{\Torus}}%{\mathbf{T}}
\newcommand\torHolomId{\HolomId{\Torus}}%{\mathbf{T}_{\id}}

\newcommand\withof{(\ofunc)}
\newcommand\ofGStab{\mathbf{S}\withof}
\newcommand\ofGStabIs{\mathbf{S}'\withof}
\newcommand\withnf{(\nfunc)}
\newcommand\nfGStab{\mathbf{S}\withnf}
\newcommand\nfGStabIs{\mathbf{S}'\withnf}
\newcommand\covShift{\mycolor{Green}{\alpha}}
\newcommand\covInv{\mycolor{Green}{\beta}}

\newcommand\klnHolom{\Holom{\KleinBottle}}
\newcommand\klnHolomId{\HolomId{\KleinBottle}}

\newcommand\homol{\kappa}

\newcommand\tordif{\mycolor{blue}{g}}          % diffeomorphism of a torus
\newcommand\cyldif{\mycolor{red}{\tilde{g}}}  % its lifting
\newcommand\kldif{h}

\newcommand\ShFDiff[1]{\Gamma_{#1}}

\newcommand\shmap{\mycolor{red}{\mathsf{sh}}}

\newcommand\olev[1]{\tilde{C}_{#1}}
\newcommand\sincl{\mycolor{red}{\j}} % inclusion of stab \subset \diff

\newcommand\ofOrb{\orb{\ofunc}}
\newcommand\offOrb{\orbsub{\ofunc}{\ofunc}}
\newcommand\torDiff{\diff{\Torus}}
\newcommand\torDiffId{\diffid{\Torus}}
\newcommand\ofStab{\stab{\ofunc}}
\newcommand\ofStabId{\stabid{\ofunc}}
\newcommand\ofStabIs{\stabis{\ofunc}}

\newcommand\nfOrb{\orb{\nfunc}}
\newcommand\nffOrb{\orbsub{\nfunc}{\nfunc}}
\newcommand\klnADiff{\widetilde{\mathcal{D}}(\KleinBottle)}
\newcommand\klnADiffId{\widetilde{\mathcal{D}}_{\id}(\KleinBottle)}
\newcommand\klnDiff{\diff{\KleinBottle}}
\newcommand\klnDiffId{\diffid{\KleinBottle}}
\newcommand\nfStab{\stab{\nfunc}}

\newcommand\nfStabIs{\stabis{\nfunc}}

\newcommand\RxC{\bR\times\Circle}

\newcommand\kdg{\mycolor{blue}{m}}

\newcommand\btimes{\bowtie}
\newcommand\XMer[5][\empty]{#5_{#2}\ifx#3''\else^{#3}\fi(#4\ifx#1\empty\relax\else,#1\fi)}
\newcommand\GMer[4][\empty]{\XMer[#1]{#2}{#3}{#4}{\mathcal{M}}}%_{#2}\ifx#3''\else^{#3}\fi(#4\ifx#1\empty\relax\else,#1\fi)}
\newcommand\GTorMer[3][\empty]{\GMer[#1]{#2}{#3}{\Torus}}
\newcommand\TMerFolDiff{\GTorMer{}{}}     % M(T^2)  pres. foliation by meridians
\newcommand\TMerFolDiffIs{\GTorMer{}{'}}  % M'(T^2) pres. foliation by meridians, isotopic to id
\newcommand\TMerLPDiff{\GTorMer{0}{}}  % M'_0(T^2) pres. each meridian, itotopic to id
\newcommand\TMerLPDiffIs{\GTorMer{0}{'}}  % M'_0(T^2) pres. each meridian, itotopic to id
\newcommand\TeMerLPDiffIs{\GTorMer[e]{0}{'}} % M'_0(T^2,e) pres. each meridian, isotopic to id, fix e
\newcommand\GKleinMer[3][\empty]{\XMer[#1]{#2}{#3}{\KleinBottle}{\widetilde{\mathcal{M}}}}
\newcommand\KMerFolDiff{\GKleinMer{}{}}     % M(K)  pres. foliation by meridians
\newcommand\KMerFolDiffIs{\GKleinMer{}{'}}  % M'(K) pres. foliation by meridians, isotopic to id
\newcommand\KMerLPDiff{\GKleinMer{0}{}}  % M'_0(K) pres. each meridian, itotopic to id
\newcommand\KMerLPDiffIs{\GKleinMer{0}{'}}  % M'_0(K) pres. each meridian, itotopic to id
\newcommand\KMerLPDiffCommList{\GKleinMer{\covInv}{'}} % M_l(K) pres. each meridian, has lift commuting with beta

\newcommand\KXMerFolDiff{\mathcal{M}(\KleinBottle,\nclset)}

\newcommand\torMerHolom{\mathbf{R}_{\mu}}     % rotations along meridians
\newcommand\torParHolom{\mathbf{R}_{\lambda}} % rotations along parallels

\newcommand\STorMer[3][\empty]{\XMer[#1]{#2}{#3}{\ofunc}{\mathbf{S}}}
\newcommand\SMerFolDiff{\STorMer{}{}}     % M(T^2)  pres. foliation by meridians
\newcommand\nSTorMer[3][\empty]{\XMer[#1]{#2}{#3}{\nfunc}{\mathbf{S}}}
\newcommand\nSMerFolDiff{\nSTorMer{}{}}

\newcommand\Agrp{A}
\newcommand\Bgrp{B}

\newcommand\Pgrp{P}

\newcommand\sdeg[1]{\mathrm{sdeg}_{#1}}
\newcommand\vind[2]{\mathrm{ind}_{#1}(#2)}

\newcommand\CTSubs[1][]{\Wman_{#1}}

\newcommand\CYSubs[1][]{\Yman_{#1}}
\newcommand\CDiff{\diff{\Circle}}
\newcommand\CDiffPl{\diffpl{\Circle}}
\newcommand\CDiffOdd{\diffodd{\Circle}}
\newcommand\CDiffPlOdd{\diffplodd{\Circle}}

\newcommand\CDiffEPl{\diffpl{\Circle,1}}
\newcommand\CDiffEPlOdd{\diffplodd{\Circle,1}}

\newcommand\CDiffY{\diff{\Circle,\CYSubs}}
\newcommand\CDiffYPl{\diffpl{\Circle,\CYSubs}}
\newcommand\CDiffYPlOdd{\diffplodd{\Circle,\CYSubs}}
\newcommand\CDiffYOdd{\diffodd{\Circle,\CYSubs}}
\newcommand\conj{c}
\newcommand\rrt[1]{r_{#1}}

\newcommand\torHMeridian{\mathbf{M}(\Torus)}

\newcommand\zcoord{Z_{\tordif}}
\newcommand\wcoord{W_{\tordif}}
\newcommand\scoordHom{s} % second coordiante homomorphism
\newcommand\jcoordHom{j} % section of second coordiante homomorphism
\newcommand\mcoordProj{u}

\newcommand\MTau{T}
\newcommand\MRefl{M}

\newcommand\thomo{\psi}
\newcommand\tkhomo{\hat{\psi}}
\newcommand\ccnt{c}
\newcommand\yrot{\mathsf{r}}
\newcommand\ykrot{\hat{\yrot}}
\newcommand\ttwist{\mathsf{t}}
\newcommand\tktwist{\hat{\ttwist}}
\newcommand\GYrot{G_{\Yman}}

\newcommand\TCYMerFol{\GTorMer[\Circle\times\Yman]{}{}}
\newcommand\TCYMerFolIs{\GTorMer[\Circle\times\Yman]{}{'}}
\newcommand\TCYMerLP{\GTorMer[\Circle\times\Yman]{0}{}}
\newcommand\TCYMerLPIs{\GTorMer[\Circle\times\Yman]{0}{'}}

\newcommand\KCYMerFol{\GKleinMer[\Circle\times\Yman]{}{}}
\newcommand\KCYMerFolIs{\GKleinMer[\Circle\times\Yman]{}{'}}
\newcommand\KCYMerLP{\GKleinMer[\Circle\times\Yman]{0}{}}
\newcommand\KCYMerLPIs{\GKleinMer[\Circle\times\Yman]{0}{'}}

%% file: text.tex
% !TeX encoding = UTF-8
% !TeX spellcheck = en_US

\newcommand\im{\operatorname{im}}

\newcommand\znumbers{\mathbb{Z}}
\newcommand\rnumbers{\mathbb{R}}

\newcommand\cclass[1]{\mathcal{C}^{\infty}(#1)}
\newcommand\bclass[1]{\mathcal{C}_{\partial}^{\infty}(#1)}
\newcommand\fclass[1]{\mathcal{F}(#1)}

\newcommand\orbsymb{\mathcal{O}}
\newcommand\orb[1]{\mathcal{O}(#1)}
\newcommand\orbsub[2]{\mathcal{O}_{#1}(#2)}
\newcommand\orbsup[2]{\mathcal{O}^{#1}{#2}}
\newcommand\orbsubsup[3]{\mathcal{O}_{#1}^{#2}{#3}}

\newcommand\orborient[1]{\mathcal{O}^{+}(#1)}
\newcommand\orbcover{\widetilde{\mathcal{O}}}

\newcommand\stabsymb{\mathcal{S}}
\newcommand\stab[1]{\mathcal{S}(#1)}
\newcommand\stabis[1]{\mathcal{S}'(#1)}
\newcommand\stabsub[2]{\mathcal{S}_{#1}(#2)}
\newcommand\stabsup[2]{\mathcal{S}^{#1}(#2)}

\newcommand\centralizer[1]{C(#1)}
\newcommand\centralizerpl[1]{C^{+}(#1)}

\newcommand\stabid[1]{\mathcal{S}_{\id}(#1)}
\newcommand\staborient[1]{\mathcal{S}^{+}(#1)}

\newcommand\diffsymb{\mathcal{D}}
\newcommand\diff[2][\empty]{\mathcal{D}^{#1}(#2)}
\newcommand\diffpl[1]{\mathcal{D}^{+}(#1)}
\newcommand\diffodd[1]{\mathcal{D}_{odd}(#1)}
\newcommand\diffplodd[1]{\mathcal{D}^{+}_{odd}(#1)}
\newcommand\diffid[1]{\mathcal{D}_{\id}(#1)}
\newcommand\difforient[1]{\mathcal{D}^{+}(#1)}

\newcommand\critpt[1]{\Sigma_{#1}} % the set of critical points of a function

\newcommand\dlift{\iota}  % lifting of diffeomorphisms
\newcommand\flift{\theta} % lifting of orbits

\newcommand\pii{\pi_1}
\newcommand\pio{\pi_0}

\newcommand\reebgraph[1]{\Gamma_{#1}}
\newcommand\reebgraphenh[1]{\hat{\Gamma}_{#1}}
\newcommand\graphprojf{p_{\nfunc}}
\newcommand\reebimagestabis[1]{\mathcal{G}'_{#1}}
\newcommand\reebkernelstabis[1]{\Delta'_{#1}}

\newcommand\nfunctext{$f$}
\newcommand\two{$2$}

\newcommand\nfunc{f}
\newcommand\ofunc{\tilde{\nfunc}}

\newcommand\ndif{\mycolor{red}{h}}
\newcommand\odif{\mycolor{blue}{\tilde{h}}}

\newcommand\bfunf{\mathbf{\nfunc}}

\newcommand\fung{g}

\newcommand\doublecover{\mycolor{red}{p}}
\newcommand\cycliccover{\mycolor{red}{q}}

\newcommand\actmap{q}
\newcommand\oactmap{\tilde{\actmap}}
\newcommand\nactmap{\actmap}

\newcommand\flow[1][\empty]{\Phi_{#1}}
\newcommand\gflow[1][\empty]{\Psi_{#1}}
\newcommand\vfld{F}
\newcommand\gfld{G}

\newcommand\surf{M}
\newcommand\onemanif{P}
\newcommand\nsurf{N}
\newcommand\osurf{{\widetilde{N}}}
\newcommand\nclset{X}
\newcommand\bclosedset{\mathbf{\nclset}}

\newcommand\oclset{\widetilde{\nclset}}
\newcommand\inv{\xi}
\newcommand\homotopy{H}
\newcommand\iinterval{[0,1]}
\newcommand\gluesurface{X}
\newcommand\liftgluesurface{\widetilde{X}}

\newcommand\Mobius{\mathbb{M}}
\newcommand\Circle{S^1}
\newcommand\nTorus[1]{\mathbb{T}^{#1}}
\newcommand\Torus{\nTorus{2}}
\newcommand\KleinBottle{\mathbb{K}}
\newcommand\Sphere{S^2}
\newcommand\Annulus{A}
\newcommand\Singelton{\bullet}

\newcommand\orig{O}

\newcommand\ori{\delta}
\newcommand\tansurface[1][\empty]{T_{#1}\surf}
\newcommand\cotansurface[1][\empty]{T^{*}_{#1}\surf}

%------------------------------------------
%------------------------------------------
%------------------------------------------
%------------------------------------------
%------------------------------------------
%------------------------------------------

\newcommand\lpi{\term{LPI}}
\newcommand\alpi{\term{ALPI}}

\newcommand\bsurf{\mathbf{\surf}}
\newcommand\bdif{\mathbf{\ndif}}
\newcommand\grp{G}

\newcommand\adim{a}
\newcommand\bdim{b}
\newcommand\RRa{\bR^{\adim}}
\newcommand\RRb{\bR^{\bdim}}
\newcommand\gdiff[2][1]{\mathcal{D}^{#1}_{0}(\bR^{#2})}
\newcommand\gcont[3][\empty]{\Crm{#1}{(\bR^{#2},0)}{(\bR^{#3},0)}}
\newcommand\gcontab[1][\empty]{\gcont[#1]{\adim}{\bdim}}
\newcommand\gdiffa{\gdiff{\adim}}
\newcommand\gdiffb{\gdiff{\bdim}}
\newcommand\JMT[1]{J_{#1}}

\newcommand\trans{Y}
\newcommand\cfuncs[1]{\mathcal{C}(#1,\bR)}
\newcommand\cmaps[3][\empty]{\mathcal{C}_{#1}(#2,#3)}
\newcommand\cflmaps[2]{\cmaps[#1]{#2}{#2}}
\newcommand\sh[1][\empty]{\mathsf{sh}\ifx#1\empty\else_{#1}\fi}

\newcommand\Rgrp{R}
\newcommand\Ggrp{G}
\newcommand\cnj[1][\empty]{\mathbf{c}_{#1}}
\newcommand\lin[1][\empty]{\gamma_{#1}}
\newcommand\gsk[1]{\mathcal{SK}(#1)}
\newcommand\act[2]{#1*#2}
\newcommand\FUNCS{\mathcal{A}(\Xman)}

\newcommand\nullSect[1][\surf]{0_{#1}}
\newcommand\pullb[2]{#1^{*}#2} % pull back
\newcommand\pushf[2]{#1_{*}#2} % push forward
% map between tagent bundles A
% restricted to a fiiber over a point x:  (A)_x
% its value at the tangent vector u to x:  A(x)(u)
% df(x) (df)_{(u,v)
\newcommand\fmap[2][\empty]{#2_{#1}}
\newcommand\ptriv{\eta} % trivialization of TP -> P x R

\newcommand\xs{s}
\newcommand\xt{t}

\newcommand\Hf[1][\empty]{H_{#1}}
\newcommand\RHf[1][\empty]{\widehat{H}_{#1}}

\newcommand\yHf{\Hf'}
\newcommand\yvfld{\vfld'}

\newcommand\orbnum{s}
\newcommand\gorb[1]{\mathcal{O}_{#1}}

\newcommand\Aisot[1][\empty]{\mycolor{red}{A_{#1}}}
\newcommand\Bisot[1][\empty]{\mycolor{red}{B_{#1}}}

%------------------------------------------
%------------------------------------------
%------------------------------------------
%------------------------------------------
%------------------------------------------
%------------------------------------------
%------------------------------------------
%------------------------------------------

%%%%%%%%%%%%%%%%%%%%%%%%%%%%%%%%%%%%%%%%%%%%%%%%%%%%%%%%%%%%%%%%%%%%%%%%%%%%%%%%%%%%%%%
% \newcommand\showmap[3][\empty]{%
%     \ifx#1\empty$#2$, $#3$%
%     \else\ifx#1-\[#2,\qquad #3\]%
%          \else\begin{equation}\label{#1}#2,\qquad #3\end{equation}\fi%
%     \fi}

\section{Introduction}\label{sect:intro}

Given two smooth ($\Cinfty$) manifolds $\nsurf$ and $\onemanif$, consider the following right action of its $\Cinfty$ diffeomorphism group $\diff{\nsurf}$ on the space $\Ci{\nsurf}{\onemanif}$ defined by
\begin{equation}\label{intro:diff-action}
    \actmap\colon\Ci{\nsurf}{\onemanif}\times\diff{\nsurf}\to\Ci{\nsurf}{\onemanif},
    \quad
    \actmap(\nfunc,\ndif) = \nfunc\circ\ndif.
\end{equation}
For a closed subset $\nclset \subset \nsurf$ denote by $\diff{\nsurf,\nclset}$ the subgroup of $\diff{\nsurf}$ consisting of diffeomorphisms fixing $\nclset$ pointwise.
Given $\nfunc\in\Ci{\nsurf}{\onemanif}$, denote by
\begin{align*}
\stab{\nfunc,\nclset} &= \{\ndif\in\diff{\nsurf,\nclset}\mid\nfunc\circ\ndif=\nfunc\} =
\stab{\nfunc} \cap \diff{\nsurf,\nclset}, \\
\orb{\nfunc,\nclset}  &= \{\nfunc\circ\ndif\mid\ndif\in\diff{\nsurf,\nclset}\} = \actmap(\{\nfunc\} \times\diff{\nsurf,\nclset}).
\end{align*}
the respective stabilizer and orbit of $\nfunc$ under the action of $\diff{\nsurf,\nclset}$.
If will be convenient to say that diffeomorphisms from $\stab{\nfunc}$ \emph{preserve} $\nfunc$.

We will endow the above spaces with the corresponding $\Cinfty$ Whitney topologies.
Let also $\diffid{\nsurf,\nclset}$ and $\stabid{\nfunc,\nclset}$ be the identity path components of $\diff{\nsurf,\nclset}$ and $\stab{\nfunc,\nclset}$ respectively, and $\orbsub{\nfunc}{\nfunc,\nclset}$ be the connected component of $\orb{\nfunc,\nclset}$ containing $\nfunc$.
If $\nclset = \varnothing$, we will omit it from notations, e.g.\ $\stab{\nfunc}=\stab{\nfunc,\varnothing}$ and $\orb{\nfunc}=\orb{\nfunc,\varnothing}$.

The present paper continues a series of works, initiated in~\cite{Maksymenko:AGAG:2006,Kudryavtseva:DAN:2016,Kudryavtseva:sing:2021}, on homotopy types of stabilizers and orbits of maps $\nsurf \to \onemanif$ for the case when $\nsurf$ is a compact surface and $\onemanif = \bR$ or $\Circle$.
We consider functions on nonorientable surfaces and their ``liftings'' to the corresponding orientable double coverings, and establish the relations between the homotopy types of the corresponding orbits and stabilizers, see Theorems~\ref{th:main:maps-with-critical-points}, \ref{th:main:maps-no-critical-points}, and~\ref{th:main:maps-no-critical-points:relat}.

In what follows $\Circle = \{|z|=1\}$ is the unit circle in the complex plane $\bC$, $\Annulus=\Circle\times[-1;1]$ is the annulus, $\nTorus{n} = \underbrace{\Circle\times\cdots\times\Circle}_{n}$ is the $n$-torus, $\RP{2}$ is the projective plane, $\Mobius$ is the M\"obius band, $\KleinBottle$ is the Klein bottle, $\Singelton$ is a single point space, $|\nclset|\in\{0,1,2,\dots,\infty\}$ denotes the number of points in a set $\nclset$, and $\bZ_{n} = \{ e^{2\pi i k/n} \mid k=0,\ldots,n-1\}$ is the finite cyclic subgroup of $\Circle$ of order $n$.

\subsection{Homotopy properties of orbits and stabilizers}
Let $\nsurf$ be a compact surface, $\onemanif$ be either the real line $\rnumbers$ or the circle $\Circle$, and $\nfunc\in\Ci{\nsurf}{\onemanif}$.
We will denote by $\critpt{\nfunc}$ the set of critical points of $\nfunc$.
By a \term{contour} of $\nfunc$ we will mean a connected component of a level set $\nfunc^{-1}(c)$, for some $c\in\onemanif$.
A contour is called \term{critical} if it contains a critical point of $\nfunc$.
Otherwise it is called \term{regular}.
\begin{subdefinition}\label{def:f-adapted_subsets}
A subset $\nclset\subset\nsurf$ will be called \term{$\nfunc$-adapted submanifold} if it is a (possibly empty) finite disjoint union of critical points of $\nfunc$, regular contours of $\nfunc$, and compact subsurfaces of $\nsurf$ whose boundary components are regular contours of $\nfunc$.
\end{subdefinition}
Denote by $\fclass{\nsurf,\onemanif}$ the subset of $\nfunc\in\Ci{\nsurf}{\onemanif}$ consisting of maps satisfying the following two axioms:
\begin{enumerate}[leftmargin=*,label={\rm(B)}]
\item\label{cond:B} (local boundary constancy)
the boundary $\partial\nsurf$ contains no critical point of $\func$, and for each connected component $B$ of $\partial\nsurf$ the restriction $\restr{\func}{B}$ is constant;
\end{enumerate}
\begin{enumerate}[leftmargin=*,label={\rm(H)}]
\item\label{cond:H} (local homogeneity)
for each critical point $z$ of $\nfunc$, germ $(\nfunc,z)$ is smoothly equivalent to the germ $(\fung_z,0)$ of some homogeneous real polynomial of two variables $\fung_z$ having \emph{no multiple linear factors}, so
\begin{equation}\label{equ:fung_z}
    \fung_z=\prod_{i=1}^{l} L_i \prod_{j=1}^{q} Q_j^{\beta_j},
\end{equation}
where $L_i(x,y) = a_i x + b_i y$ and $Q_j = c_j x^2 + d_j xy + e_j y^2$ are non-zero real polynomials, $\beta_j\geq1$, each $Q_j$ is irreducible over $\bR$, and $L_{i}/L_{i'}$ and $Q_{j}/Q_{j'}$ are not constant for $i\ne i'$ and $j\ne j'$.
\end{enumerate}

The assumption of Axiom~\ref{cond:H} to have no multiple linear factors implies that $z$ is an isolated critical point of $\nfunc$.
Moreover, it is easy to see that the degree $\deg\fung_z$ and the number $l$ of linear factors of $\func_z$ in~\eqref{equ:fung_z} does not depend on a particular choice of a coordinate representation of $\func$ at $z$ as in Axiom~\ref{cond:H}.
It will be convenient to denote $\sdeg{z} = l$ and call this number the \term{saddle degree} of $z$.
In particular, if $l=0$, then $z$ is a \term{local extreme} of $\nfunc$.
It will also be convenient to say that $z$ is a \term{saddle} if $\sdeg{z}\geq1$.

Note also that the polynomials $\fung_z=\pm x^2 \pm y^2$ satisfy condition~\ref{cond:H}, and therefore $\fclass{\nsurf,\onemanif}$ contains an open and everywhere dense subset of Morse maps additionally satisfying~\ref{cond:B}.
Moreover, it also easily follows that $\fclass{\nsurf,\onemanif}$ is invariant under the action~\eqref{intro:diff-action}.

The following statement is a particular case of results by Sergeraert~\cite{Sergeraert:ASENS:1972} about functions of finite codimension on compact manifolds.
It was adapted to Morse maps in~\cite[Theorem~2.1]{Maksymenko:AGAG:2006}, see also~\cite[Theorem~4.2]{KuznietsovaMaksymenko:TMNA:2025} for a detailed discussion.

\begin{subtheorem}\label{th:action-map-fibration}
Let $\nsurf$ be a compact surface, $\nfunc\in\fclass{\nsurf,\onemanif}$, and $\nclset$ be an $\nfunc$-adapted submanifold.
Then the mapping into the orbit
\[
    \actmap_{\nfunc}\colon\diff{\nsurf,\nclset}\to\orb{\nfunc,\nclset},
    \qquad
    \actmap_{\nfunc}(\ndif) = \nfunc\circ\ndif,
\]
is a principal locally trivial $\stab{\nfunc,\nclset}$-fibration.
Denote $\stabis{\nfunc,\nclset}:=\stab{\nfunc,\nclset}\cap\diffid{\nsurf,\nclset}$.
Then the restriction map between the corresponding path components $\actmap_{\nfunc}\colon\diffid{\nsurf,\nclset}\to\orbsub{\nfunc}{\nfunc,\nclset}$ is a principal locally trivial $\stabis{\nfunc,\nclset}$-fibration.
\end{subtheorem}

In particular, this theorem gives the long sequence of homotopy groups of the second fibration $\actmap_{\nfunc}\colon\diffid{\nsurf,\nclset}\to\orbsub{\nfunc}{\nfunc,\nclset}$:
\begin{equation}\label{equ:long_ex_seq_sdo}
\begin{aligned}
 \cdots \to
 &\pi_k\stabid{\nfunc,\nclset} \xrightarrow{~\sincl_k~}
 \pi_k\diffid{\nsurf,\nclset} \xrightarrow{~\actmap_k~}
 \pi_k\orbsub{\nfunc}{\nfunc,\nclset} \xrightarrow{~\partial_k~}
 \pi_{k-1}\stabid{\nfunc,\nclset} \to \cdots \\
 &\cdots \to
 \pi_1\stabid{\nfunc,\nclset} \xrightarrow{~\sincl_1~}
 \pi_1\diffid{\nsurf,\nclset} \xrightarrow{~\actmap_1~}
 \pi_1\orbsub{\nfunc}{\nfunc,\nclset} \xrightarrow{~\partial_1~}
 \pi_0\stabis{\nfunc,\nclset} \to 0,
\end{aligned}
\end{equation}
where $\id_{\nsurf}$ is the base point for $\stabid{\nfunc,\nclset}$ and $\diffid{\nsurf}$, $\nfunc$ is a base point for $\orbsub{\nfunc}{\nfunc,\nclset}$, and $\sincl_k$ is a homomorphism induced by the inclusion $\sincl\colon\stabid{\nfunc,\nclset}\subset\diffid{\nsurf,\nclset}$.

Now assume that $\nsurf$ is a \term{connected nonorientable compact surface}, and $\doublecover\colon\osurf\to\nsurf$ is its oriented double covering.
Then it is well known, see Lemma~\ref{lm:lift_nonor_diff}, that there is an \term{inclusion of topological groups} $\dlift\colon\diff{\nsurf}\to\diff{\osurf}$, associating to each $\ndif\in\diff{\nsurf}$ its unique lifting $\odif\in\diff{\osurf}$ which preserves orientation below.

Define also another \term{injective continuous map} $\flift\colon\Ci{\nsurf}{\onemanif}\to\Ci{\osurf}{\onemanif}$, $\flift(\nfunc)=\nfunc\circ\doublecover$.

Given a map $\nfunc\in\Ci{\nsurf}{\onemanif}$ and a subset $\nclset\subset\nsurf$ denote $\ofunc = \flift(\nfunc)=\nfunc\circ\doublecover$ and $\oclset = \doublecover^{-1}(\nclset)$.
Then, see Corollary~\ref{cor:theta_orb_to_orb_X} below, we have the following commutative diagram:
\begin{equation}\label{equ:nsdo_osdo}
\begin{gathered}
\xymatrix@C=5.6em@R=1.5em{
    \stabis{\ofunc,\oclset} \ar@{^(->}[r]^-{\sincl} &
    \diffid{\osurf,\oclset}
        \ar[r]^-{\actmap_{\ofunc}\colon \odif \, \mapsto \, \ofunc \circ \odif} &
    \orbsub{\ofunc}{\ofunc,\oclset}  \\
    \stabis{\nfunc,\nclset} \ar@{^(->}[r]^-{\sincl}  \ar[u]^-{\dlift} &
    \diffid{\nsurf,\nclset}
        \ar[r]^-{\actmap_{\nfunc}\colon \ndif \, \mapsto \, \nfunc \circ \ndif}
        \ar[u]^-{\dlift} &
    \orbsub{\nfunc}{\nfunc,\nclset} \ar[u]_-{\flift\colon \gfunc \, \mapsto \, \gfunc\circ\doublecover}
}
\end{gathered}
\end{equation}
In particular, \eqref{equ:nsdo_osdo} yields a morphism of the corresponding long exact sequences of homotopy groups of these fibrations:
\begin{equation}\label{equ:morphism_pik__nsdo_osdo}
\begin{gathered}
\xymatrix@R=1.6em{
    \cdots \ar[r] &
    \pi_1\stabis{\ofunc,\oclset} \ar[r]^-{\sincl_1} &
    \pi_1\diffid{\osurf,\oclset}
        \ar[r]^-{\actmap_{\ofunc}} &
    \pi_1\orbsub{\ofunc}{\ofunc,\oclset} \ar@{->>}[r]^-{\partial} &
    \pi_{0}\stabis{\ofunc,\oclset}
     \\
    \cdots \ar[r] &
    \pi_1\stabis{\nfunc,\nclset} \ar[r]^-{\sincl_1}  \ar[u]^-{\dlift} &
    \pi_1\diffid{\nsurf,\nclset}
        \ar[r]^-{\actmap_{\nfunc}}
        \ar[u]^-{\dlift} &
    \pi_1\orbsub{\nfunc}{\nfunc,\nclset} \ar[u]_-{\flift} \ar@{->>}[r]^-{\partial} &
    \pi_{0}\stabis{\nfunc,\nclset}  \ar[u]_-{\dlift}
}
\end{gathered}
\end{equation}
In fact, in Diagram~\eqref{equ:morphism_pik__nsdo_osdo} only the last two vertical arrows are interesting.
Namely, the homotopy types of the groups $\diffid{\nsurf,\nclset}$ are well known and computed in~\cite{Smale:ProcAMS:1959, EarleEells:JGD:1969, EarleSchatz:DG:1970, Gramain:ASENS:1973}.
It is shown in~\cite{Maksymenko:TA:2003,Maksymenko:AGAG:2006,Maksymenko:OsakaJM:2011,Maksymenko:UMZ:ENG:2013} that the identity path components $\stabid{\nfunc,\nclset}$ is either contractible or homotopy equivalent to the circle.
Then~\eqref{equ:morphism_pik__nsdo_osdo} yields isomorphisms $\pi_k\diffid{\nsurf,\nclset}\cong\pi_k\orbsub{\nfunc}{\nfunc,\nclset}$ for $k\geq3$ and even for $k=2$ except for few special cases.
Hence the principal information specific for a concrete map $\nfunc\in\fclass{\nsurf,\onemanif}$ is contained in the groups presented in Diagram~\eqref{equ:morphism_pik__nsdo_osdo}.

In~\cite{Maksymenko:AGAG:2006,Kudryavtseva:DAN:2016,Kudryavtseva:sing:2021} it was proved that $\orbsub{\nfunc}{\nfunc,\nclset}$ has the homotopy type of $(\nTorus{n}/G) \times R$, where $G$ is a finite group acting on $n$-torus $\nTorus{n}$ and $R=\SO(3)$ if $\nsurf=S^2$ or $\RP{2}$ and $\nclset=\varnothing$, and $R=\Singelton$ is a single point otherwise.

Further, in~\cite{Maksymenko:TA:2020,KuznietsovaMaksymenko:TMNA:2025} it was computed \emph{an explicit algebraic structure} of fundamental groups $\pi_1\orb{\nfunc,\nclset}$ of orbits and groups $\pi_0\stabis{\nfunc,\nclset}$ for all $\nfunc\in\fclass{\nsurf,\onemanif}$, where $\nsurf$ is an arbitrary compact surface distinct from Klein bottle, projective plane, $2$-sphere, and $2$-torus, and $\nclset$ contains more points than the Euler characteristic of $\nsurf$.
The case of torus was completely described in the papers by Feshchenko and Maksymenko, see e.g.~\cite{Feshchenko:MFAT:2016,Feshchenko:PIGC:2021}, while the case of Klein bottle was partially settled in~\cite{MazharMaksymenko:MFM:2026}.

Our main results, see Theorems~\ref{th:main:maps-with-critical-points}, \ref{th:main:maps-no-critical-points}, and~\ref{th:main:maps-no-critical-points:relat}, provide a certain ``bridge'' between the fundamental groups of orbits of maps in orientable and nonorientable cases.
It will be convenient to split the statements into two cases: maps having critical point and maps without critical points.

\section{Main results}
\label{sect:main-results}

\subsection{Maps $\func\colon\nsurf\to\onemanif$ having critical points}
\begin{subtheorem}\label{th:main:maps-with-critical-points}
Let $\nfunc\in\fclass{\nsurf,\onemanif}$ and $\nclset\subset\nsurf$ be a $\nfunc$-adapted submanifold of $\nsurf$.
Then $\ofunc = \nfunc\circ\doublecover\in\fclass{\osurf,\onemanif}$ and $\oclset=\doublecover^{-1}(\nclset)$ is an $\ofunc$-adapted submanifold of $\osurf$.
If $\nfunc$ has at least one critical point, then it always has a saddle.
In this case both $\stabid{\nfunc,\nclset}$ and $\stabid{\ofunc,\oclset}$ are contractible.
Hence, $\pi_{l}\stabis{\nfunc,\nclset} = \pi_{l}\stabis{\ofunc,\oclset}=0$ for $l\geq1$ and in the induced squares of~\eqref{equ:morphism_pik__nsdo_osdo} for $k\geq2$ all arrows are isomorphisms:
\begin{equation}\label{equ:morphism_pik__nsdo_osdo:rp2:k_geq_2}
\begin{gathered}
\xymatrix{
    \pi_k\diffid{\osurf,\oclset}  \ar[r]^-{\actmap_{\ofunc}}_-{\cong} &
    \pi_k\orbsub{\ofunc}{\ofunc,\oclset}
     \\
    \pi_k\diffid{\nsurf,\nclset}  \ar[u]^-{\dlift}_-{\cong} \ar[r]^-{\actmap_{\nfunc}}_-{\cong} &
    \pi_k\orbsub{\nfunc}{\nfunc,\nclset} \ar[u]^-{\flift}_-{\cong}
}
\end{gathered}
\end{equation}
Moreover, in the remaining part of~\eqref{equ:morphism_pik__nsdo_osdo} the horizontal sequences are short exact, while all the vertical arrows are injective:
\begin{equation}\label{equ:morphism_pik__nsdo_osdo:rp2:k_1}
\begin{gathered}
\xymatrix{
    \pi_1\diffid{\osurf,\oclset}
        \ar@{^(->}[r]^-{\actmap_{\ofunc}} &
    \pi_1\orbsub{\ofunc}{\ofunc,\oclset} \ar@{->>}[r]^-{\partial} &
    \pi_{0}\stabis{\ofunc,\oclset}
     \\
    \pi_1\diffid{\nsurf,\nclset}
        \ar@{^(->}[r]^-{\actmap_{\nfunc}}
        \ar@{^(->}[u]^-{\dlift} &
    \pi_1\orbsub{\nfunc}{\nfunc,\nclset} \ar@{^(->}[u]^-{\flift} \ar@{->>}[r]^-{\partial} &
    \pi_{0}\stabis{\nfunc,\nclset} \ar@{^(->}[u]^-{\dlift}
}
\end{gathered}
\end{equation}
\end{subtheorem}

Consider the particular cases of this theorem for distinct $(\nsurf,\nclset)$.
\begin{enumerate}[wide, label={\rm\arabic*)}]
\item
Suppose $(\nsurf,\nclset)=(\RP{2},\varnothing)$.
Then, see Table~\ref{tab:homotopy-type-diffeomorphisms} below, $\diffid{\RP{2}}$ and $\diffid{S^2}$ are homotopy equivalent to the group $\SO(3)$.
Hence all the groups $\pi_k$ in~\eqref{equ:morphism_pik__nsdo_osdo:rp2:k_geq_2} are isomorphic to $\pi_k S^2$, while the diagram~\eqref{equ:morphism_pik__nsdo_osdo:rp2:k_1} reduces to the following one:
\begin{gather*}
\xymatrix{
    \bZ_{2}
        \ar@{^(->}[r]^-{\actmap_{\ofunc}} &
    \pi_1\offOrb \ar@{->>}[r]^-{\partial} &
    \pi_{0}\ofStabIs
     \\
    \bZ_{2}
        \ar@{^(->}[r]^-{\actmap_{\nfunc}}
        \ar@{=}[u]^-{\dlift} &
    \pi_1\orbsub{\nfunc}{\nfunc} \ar@{^(->}[u]^-{\flift} \ar@{->>}[r]^-{\partial} &
    \pi_{0}\stabis{\nfunc} \ar@{^(->}[u]^-{\dlift}
}
\end{gather*}

\item
Suppose $(\nsurf,\nclset)$ is either $(\RP{2},\Singelton)$ or $(\Mobius,\varnothing)$, where $\Singelton$ is a single point.
Then again, as indicated in Table~\ref{tab:homotopy-type-diffeomorphisms}, the group $\diffid{\nsurf,\nclset}$ is homotopy equivalent to the circle $S^1$, so the groups in~\eqref{equ:morphism_pik__nsdo_osdo:rp2:k_geq_2} are trivial, while the diagram~\eqref{equ:morphism_pik__nsdo_osdo:rp2:k_1} reduces to the following one:
\begin{gather*}
\xymatrix{
    \bZ
        \ar@{^(->}[r]^-{\actmap_{\ofunc}} &
    \pi_1\orbsub{\ofunc}{\ofunc,\oclset} \ar@{->>}[r]^-{\partial} &
    \pi_{0}\stabis{\ofunc,\oclset}
     \\
    \bZ
        \ar@{^(->}[r]^-{\actmap_{\nfunc}}
        \ar@{=}[u]^-{\dlift} &
    \pi_1\orbsub{\nfunc}{\nfunc,\nclset} \ar@{^(->}[u]^-{\flift} \ar@{->>}[r]^-{\partial} &
    \pi_{0}\stabis{\nfunc,\nclset} \ar@{^(->}[u]^-{\dlift}
}
\end{gather*}

\item
In all other cases of $(\nsurf,\nclset)$, also due to that Table~\ref{tab:homotopy-type-diffeomorphisms}, the groups $\diffid{\nsurf,\nclset}$ and $\diffid{\osurf,\oclset}$ are contractible, so the groups in~\eqref{equ:morphism_pik__nsdo_osdo:rp2:k_geq_2} are trivial as well, while the diagram~\eqref{equ:morphism_pik__nsdo_osdo:rp2:k_1} reduces to the following commutative squares in which horizontal arrows are isomorphisms:
\[
\xymatrix{
    \pi_1\orbsub{\ofunc}{\ofunc,\oclset}
        \ar@{->>}[r]^-{\partial}_-{\cong} &
    \pi_{0}\stabis{\ofunc,\oclset}
     \\
    \pi_1\orbsub{\nfunc}{\nfunc,\nclset}
        \ar@{^(->}[u]_-{\flift}
        \ar@{->>}[r]^-{\partial}_-{\cong} &
    \pi_{0}\stabis{\nfunc,\nclset}
        \ar@{^(->}[u]_-{\dlift}
}
\]
\end{enumerate}
As noted above an explicit algebraic structure of these groups $\pi_1\orbsub{\nfunc}{\nfunc,\nclset}$ is already known in many cases.
We will discuss exact formulas for these inclusions in another paper.

\subsection{Maps $\func\colon\nsurf\to\onemanif$ without critical points}
\label{sect:fibr-torus-klain-over-s12_s1}

Suppose $\func\colon\nsurf\to\onemanif$ is a map without critical points.
Then $\nfunc$ is a submersion and thus a locally trivial fibration whose fiber is a disjoint union of finitely many, say $\kdg$, circles.
This is possible only when $\nsurf=\KleinBottle$ is a Klein bottle and $\onemanif = \Circle$ is the circle.

Moreover, let $\doublecover\colon\Torus\to\KleinBottle$ be the orientable double covering map.
Then $\ofunc = \nfunc\circ\doublecover\colon\Torus\to\Circle$ is a locally trivial fibration whose fiber is a disjoint union of $2\kdg$ circles.

The homotopy types of stabilizers and orbits of locally trivial fibrations $\Torus\to\Circle$ and $\KleinBottle\to\Circle$ with fibre $\Circle$, were described in~\cite[Theorem~1.9, Claim~6.5.2]{Maksymenko:AGAG:2006} and~\cite[Theorem~1.3]{Maksymenko:AGAG:2006}.
In fact, in~\cite{Maksymenko:AGAG:2006} the computations were just skipped as ``being elementary''.
Moreover, in~\cite[Theorem~1.6]{MaksymenkoFeshchenko:MFAT:2015} and~\cite[Theorem~4.1]{Feshchenko:PIGC:2021} it was described the homotopy types of $\orbsub{\gfunc}{\gfunc}$ for maps $\gfunc\in\fclass{\Torus,\onemanif}$ whose Reeb graph contains a cycle for the cases $\onemanif=\bR$ and $\Circle$ respectively, which includes the above submersion $\ofunc\colon\Torus\to\Circle$.
However, both of them use the assumption that $\gfunc$ has some critical points.

For completeness in Sections~\ref{sect:fibration-T2-S1} and~\ref{sect:fibration-K-S1} we will present short elementary and \term{unified} computation of homotopy types of $\nfStab$, $\nffOrb$, $\ofStab$, and $\offOrb$ being adaptation of \cite[Theorem~1.6]{MaksymenkoFeshchenko:MFAT:2015} and~\cite[Theorem~4.1]{Feshchenko:PIGC:2021} to the case when $\ofunc$ has no critical points.
The main result of this section, Theorem~\ref{th:main:maps-no-critical-points}, shows that all the information about homotopy types of $\torDiff$, $\klnDiff$, and stabilizers and orbits of $\ofunc$ and $\nfunc$ is already contained in the \term{holomorph} $\torHolom = \Torus\rtimes\Aut(\Torus)$ of $\Torus$.

Let us also mention that the proofs in \cite{Maksymenko:AGAG:2006} were based on studying ``shift functions'' for diffeomorphisms preserving orbits of flows, which are useful for maps having critical points.
In our case the maps $\ofunc$ and $\nfunc$ have no critical points, and this allows to present more straightforward proofs and avoid a ``layer'' of a context of shift functions.

Consider the following involution $\inv\colon\Torus\to\Torus$, $\inv(z,w)=(\bar{z}, -w)$, which reverses orientation and has no fixed points.
It induces a free action of the group $\bZ_{2}$ on $\Torus$, so the quotient space $\Torus/\gen{\inv} = \KleinBottle$ is the Klein bottle, while the corresponding quotient map $\doublecover\colon\Torus\to\KleinBottle$ is an orientable double covering for $\KleinBottle$.
The images $\doublecover(\Circle\times\{b\})$ and $\doublecover(\{a\}\times\Circle)$ will be called the \term{meridians} and \term{parallels} of $\KleinBottle$ respectively.

\begin{figure}[htbp!]
\includegraphics[height=5cm]{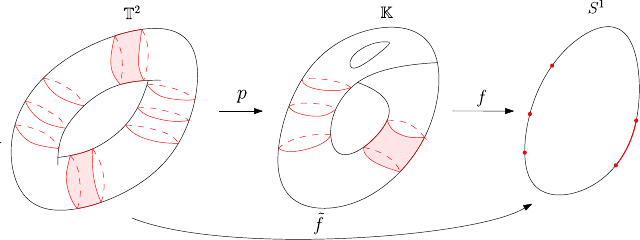}
\caption{Locally trivial fibrations for $\kdg=2$}\label{fig:t2_k2_s1}
\end{figure}

Since all fibrations of $\KleinBottle$ and $\Torus$ over $\Circle$ are determined by the number of components of the fibers, one can assume that $\ofunc(z,w) = w^{2\kdg}$, see Figure~\ref{fig:t2_k2_s1}.

Let $e=(1,1) \in \Torus = \Circle\times\Circle$ be the unit element of $\Torus$ as a connected Lie group.
For a matrix $A=\amatr{p}{q}{r}{s}\in\GLZ{2}$ define the following \term{Lie group automorphism}:
\begin{equation}\label{equ:tlindif}
    \tLinDif{A}\colon\Torus\to\Torus,
    \qquad
    \tLinDif{A}(z,w)=(z^p w^q, z^r w^s).
\end{equation}
Also, for $x = (a,b)\in\Torus = \Circle\times\Circle$ consider the corresponding left shift
\[
    \tShiftX{x}\colon\Torus\to\Torus,
    \qquad
    \tShiftX{x}(z,w) = (az,bw).
\]
Lemma~\ref{lm:AutT2_GLZ2} below says that $\Aut(\Torus) = \{ \tLinDif{A}\mid  A \in \GLZ{2}\}$.
Hence
\begin{equation}\label{equ:torus_holomorph}
    \torHolom = \gen{\tShiftX{x}, \tLinDif{A} \mid x\in\Torus, A \in \GLZ{2}} = \Torus\rtimes\GLZ{2}
\end{equation}
is the \term{holomorph} of $\Torus$.

Also, as noted above, we have a ``lifting'' isomorphism
\[
    \dlift\colon\klnDiff\to\centralizerpl{\inv} = \{ \odif\in\torDiff \mid \odif\circ\inv=\inv\circ\odif \},
\]
between $\klnDiff$ and the centralizer of $\inv$, associating to each $\ndif\in\klnDiff$ its unique preserving orientation lifting $\dlift(\ndif)\in\centralizerpl{\inv} \subset \torDiff$, see Lemma~\ref{lm:lift_nonor_diff} below.
Denote
\begin{equation}\label{equ:kln_holomorph}
    \klnHolom := \dlift^{-1}(\torHolom \cap \centralizerpl{\inv})
\end{equation}
be the group diffeomorphisms of $\KleinBottle$ induced by elements of $\torHolom$ commuting with $\inv$.
Note that $\KleinBottle$ is \term{not a Lie group}, however just for the unifications of notations it will be convenient to ``loosely'' denote that intersection~\eqref{equ:kln_holomorph} with $\klnHolom$, like ``the holomorph of $\KleinBottle$''.

Let also $\klnHolomId$ and $\torHolomId$ be the identity path components of $\klnHolom$ and $\torHolom$.

Note that, due to~\eqref{lm:dlift_flift_sdo}, $\dlift(\nfStab) = \ofStab\cap\centralizerpl{\inv}$, whence $\nfStab = \dlift^{-1}(\ofStab\cap\centralizerpl{\inv})$.
Define also the following groups:
\begin{align*}
    &\nfGStab   := \nfStab  \cap \klnHolom, &
    &\ofGStab   := \ofStab  \cap \torHolom, \\
    &\nfGStabIs := \nfGStab \cap \klnDiffId, &
    &\ofGStabIs := \ofGStab \cap \torDiffId,
\end{align*}
consisting of elements of $\klnHolom$ and $\torHolom$ preserving $\nfunc$ and $\ofunc$ respectively.

We will discuss in details the algebraic structure of all those groups later but now let us formulate the general results.

\newcommand\nOincl{\nu}
\newcommand\oOincl{\tilde{\nOincl}}

\begin{sublemma}
There are injective continuous maps
\begin{align*}
    &\oOincl\colon\torHolom/\ofGStab\to\ofOrb, &
    &\nOincl\colon\klnHolom/\nfGStab\to\nfOrb
\end{align*}
making commutative the following diagram:
\begin{equation}\label{equ:st_diff_incl}
\begin{aligned}
    \xymatrix@C=2.8em@R=1.6em{
        \ofStab      \ar@{^(->}[rr] &&
        \ \torDiff \ \ar@{->>}[rr]^-{\oactmap\colon\odif\ \mapsto\ \ofunc\circ\odif} &&
        \ofOrb    \\
        %%%%%%%%%%%%%%%%%%%%%%%%
        &\ofGStab     \ar@{^(->}[r]  \ar@{_(-->}[lu] \ar@{}[ur]^(0.3){\text{\framebox{1}}} &
        \ \torHolom \ \ar@{->>}[r]   \ar@{^(-->}[u]  &
        \torHolom/\ofGStab  \ar@{-->}[ru]^-{\oOincl} \\
        %%%%%%%%%%%%%%%%%%%%%%%%
        &\nfGStab     \ar@{^(->}[r]   \ar@{_(-->}[ld]  \ar[u]^-{\dlift}
                      \ar@{}[dr]_(0.3){\text{\framebox{2}}} &
        \ \klnHolom \ \ar@{->>}[r]    \ar@{_(-->}[d]   \ar[u]^-{\dlift}    &
        \klnHolom/\nfGStab  \ar@{-->}[rd]^-{\nOincl}   \ar[u]^-{\flift}    \\
        %%%%%%%%%%%%%%%%%%%%%%%%
        \nfStab       \ar@{^(->}[rr]           \ar[uuu]^-{\dlift} &&
        \ \klnDiff \  \ar@{->>}[rr]^-{\nactmap\colon\ndif\ \mapsto\ \nfunc\circ\ndif}
                      \ar@/^4.5ex/[uuu]^-{\dlift}    &&
        \nfOrb  \ar[uuu]^-{\flift\colon \gfunc \ \mapsto\ \gfunc\circ\doublecover}
    }
\end{aligned}
\end{equation}
\end{sublemma}
\begin{proof}
Note that $\oactmap$ and $\nactmap$ induce bijections 
\begin{align*}
    &\torDiff/\ofStab \to \ofOrb, &
    &\klnDiff/\nfStab \to \nfOrb.
\end{align*}
Then the existence of $\nOincl$ and $\oOincl$ follows from the first statement of Lemma~\ref{lm:GA_HB_incl} and commutativity of ``trapezoids'' \fbox{$1$} and \fbox{$2$}.
Continuity of $\nOincl$ and $\oOincl$ is implied by continuity of both $\actmap$.
Finally, since by definition $\ofGStab=\ofStab\cap\torHolom$ and $\nfGStab=\nfStab\cap\klnHolom$ and $\dlift$ is injective, the second statement of Lemma~\ref{lm:GA_HB_incl} guarantees injectivity of $\nOincl$ and $\oOincl$.
\end{proof}

In particular, we get another commutative diagram corresponding to the identity path components of $\torDiff$ and $\klnDiff$:
\begin{equation}\label{equ:st_diff_incl:ids}
\begin{aligned}
    \xymatrix@C=2.8em@R=1.6em{
        \ofStabIs      \ar@{^(->}[rr] &&
        \ \torDiffId \ \ar@{->>}[rr]^-{\oactmap} &&
        \offOrb   \\
        %%%%%%%%%%%%%%%%%%%%%%%%
        &\ofGStabIs  \ar@{^(->}[r] \ar@{_(-->}[lu] \ar@{}[ur]^(0.3){\text{\framebox{1}}} &
        \ \torHolomId \ \ar@{->>}[r]     \ar@{^(-->}[u]  &
        \torHolomId/\ofGStabIs  \ar@{-->}[ru]^-{\oOincl} \\
        %%%%%%%%%%%%%%%%%%%%%%%%
        &\nfGStabIs     \ar@{^(->}[r]   \ar@{_(-->}[ld]    \ar[u]^-{\dlift}
                        \ar@{}[dr]_(0.3){\text{\framebox{2}}} &
        \ \klnHolomId \ \ar@{->>}[r]    \ar@{_(-->}[d]     \ar[u]^-{\dlift}    &
        \klnHolomId/\nfGStabIs \ar@{-->}[rd]^-{\nOincl}     \ar[u]^-{\flift}    \\
        %%%%%%%%%%%%%%%%%%%%%%%%
        \nfStabIs      \ar@{^(->}[rr]                  \ar[uuu]^-{\dlift} &&
        \ \klnDiffId \ \ar@{->>}[rr]^-{\nactmap} \ar@/^5ex/[uuu]^-{\dlift}    &&
        \nffOrb                               \ar[uuu]^-{\flift}
    }
\end{aligned}
\end{equation}

The following statement describes homotopy properties of Diagram~\eqref{equ:st_diff_incl:ids}.

\begin{subtheorem}\label{th:main:maps-no-critical-points}
In Diagrams~\eqref{equ:st_diff_incl} and~\eqref{equ:st_diff_incl:ids} all dashed arrows are homotopy equivalences.
Moreover, the inner subdiagram of~\eqref{equ:st_diff_incl:ids} is isomorphic to the following one:
\begin{equation}\label{equ:q_i__th_q_pathcomps_klein}
\begin{gathered}
% \[
\xymatrix@C=5em@R=1.8em{
    \Circle \times \bZ_{2\kdg} \ar@{^(->}[r]^-{} &
    \Circle\times\Circle  \ar[r]^-{(z,w) \,\mapsto\, w^{2\kdg}} &
    \Circle  \\
    \bZ_{2\kdg}
        \ar@{^(->}[r]^-{s \,\mapsto\, e^{2\pi i (s/2\kdg)}}  \ar[u]^-{s \,\mapsto\, (1, s)} &
    \Circle
        \ar[r]^-{w \,\mapsto\, w^{2\kdg}}
        \ar[u]^-{w \,\mapsto\, (1,w)} &
    \Circle
        \ar@{=}[u]_-{\id_{\Circle}}
}
% \]
\end{gathered}
\end{equation}
\end{subtheorem}

The proof will be given in Section~\ref{sect:proof:th:rel_sdo_torus_kln}.
Note that the fact that the middle ``dashed'' inclusions $\torHolom\subset\torDiff$ and $\klnHolom\subset\klnDiff$ are homotopy equivalences is well known, see Theorems~\ref{th:difft2_hom_type} and~\ref{th:diffKln_hom_type}.
For the proof of Theorem~\ref{th:main:maps-no-critical-points} we will deduce from these theorems that all other dashed arrows are homotopy equivalences as well.

\subsection{Relative variant of Theorem~\ref{th:main:maps-no-critical-points}}
Recall that we regard the circle $\Circle = \{|z|=1\}$ as the nunit circel in the complex plane.
Therefore for every susbet $A\subset\Circle$ one can define the folowing set $-A = \{-z\mid z\in A\}$.

Now let $\nclset\subset\KleinBottle$ be a \term{non-empty} $\nfunc$-adapted submanifold and $\oclset = \doublecover^{-1}(\nclset)$.
Denote by $\ccnt$ the number of connected components of $\nclset$.
By definition, every connected component of $\nclset$ is either a critical point of $\nfunc$ or a contour of $\nfunc$ or a subsurface whose boundary consists of contours of $\nfunc$.
Since $\nfunc$ has no critical points and every contour of $\nfunc$ is a meridian, it follows that $\oclset:= \Circle\times\CYSubs$, where $\CYSubs\subset\Circle$ is a disjoint union of $2\ccnt$ closed segments and points.
Moreover, $\CYSubs = -\CYSubs$.
Therefore one can even enumerate them as follows: $\CYSubs[1,0],\ldots,\CYSubs[\ccnt,0],\CYSubs[1,1],\ldots,\CYSubs[\ccnt,1]$, so that
\[
    \Circle\times\CYSubs[i,1] = \inv(\Circle\times\CYSubs[i,0]) = \Circle\times(-\CYSubs[i,0])
\]
for all $i=1,\ldots,\ccnt$.
In particular, $\oclset$ is an $\ofunc$-adapted submanifold of $\Torus$.

\begin{subtheorem}\label{th:main:maps-no-critical-points:relat}
$\stab{\nfunc,\nclset} = \stabis{\nfunc,\nclset}$, the path components
\begin{align*}
    &\stabid{\ofunc,\oclset},&&  \diff{\Torus,\oclset},&
    &\stabid{\nfunc,\nclset},&&  \diff{\KleinBottle,\nclset},&
\end{align*}
are contractible, and we have the following commutative diagram:
\[
\xymatrix{
    \pi_1\orbsub{\ofunc}{\ofunc,\oclset}
        \ar@{->>}[r]^-{\partial}_-{\cong} &
    \pi_{0}\stabis{\ofunc,\oclset}
        \ar[r]^-{\alpha}_-{\cong} &
    \bZ^{2\ccnt-1}
     \\
    \pi_1\orbsub{\nfunc}{\nfunc,\nclset}
        \ar@{^(->}[u]_-{\flift}
        \ar@{->>}[r]^-{\partial}_-{\cong} &
    \pi_{0}\stabis{\nfunc,\nclset}
        \ar@{^(->}[u]_-{\dlift}
        \ar[r]^-{\beta}_-{\cong} &
    \bZ^{\ccnt}  \ar[u]^{\gamma}
}
\]
in which the left square coincides with the right square of~\eqref{equ:morphism_pik__nsdo_osdo}, $\alpha$ and $\beta$ are isomorphisms, while $\gamma\colon\bZ^{\ccnt}\to\bZ^{2\ccnt-1}$ is the \term{monomorphism} given by
\[
    \gamma(a_1,\ldots,a_{\ccnt-1}, k) = (a_1,\ldots,a_{\ccnt-1}, k, k - a_1,\ldots,k - a_{\ccnt-1}).
\]
\end{subtheorem}

As a consequence we get the following statement:

\begin{subcorollary}\label{cor:injectivity_dlift0_flift1}
Let $\nsurf$ be a connected nonorientable compact surface, $\doublecover\colon\osurf\to\nsurf$ be its orientable double covering, $\nfunc\in\Ci{\nsurf}{\onemanif}$, $\ofunc = \nfunc\circ\doublecover\in\Ci{\osurf}{\onemanif}$, $\nclset\subset\nsurf$ be a $\nfunc$-adapted submanifold, and $\oclset=\doublecover^{-1}(\nclset)$.
Then both latter vertical arrows in~\eqref{equ:morphism_pik__nsdo_osdo}
\begin{align*}
    &\flift_1\colon\pi_1\orbsub{\nfunc}{\nfunc,\nclset}\to\pi_1\orbsub{\ofunc}{\ofunc,\oclset},&
    &\dlift_0\colon\pi_{0}\stabis{\nfunc,\nclset}\to\pi_{0}\stabis{\ofunc,\oclset}
\end{align*}
are injective.
\end{subcorollary}
\begin{proof}
If $\nfunc$ has at least one critical point, then injectivity of those homomorphisms is asserted in Theorem~\ref{th:main:maps-with-critical-points}.
If $\nfunc$ has no critical points, then those homomorphisms are injective by Theorem~\ref{th:main:maps-no-critical-points} (when $\nclset=\varnothing$), and by Theorem~\ref{th:main:maps-no-critical-points:relat} (when $\nclset\ne\varnothing$).
\end{proof}

\begin{subremark}\rm
\begin{enumerate}[wide, format=\firstenumnoindent, label={\rm\arabic*)}]
\item Injectivity of the homomorphism 
\[
    \dlift_0\colon\pi_0\stabis{\nfunc,\nclset} \to \pi_0\stabis{\ofunc,\oclset}
\]
can be viewed as a certain variant of \emph{Birman-Hilden correspondence}, e.g.\ \cite[Theorem~2]{BirmanHilden:AnnM:1973} for function preserving diffeomorphisms.
That correspondence claims that for any finite regular covering $\doublecover\colon\osurf\to\nsurf$ between surfaces with solvable groups of covering transformations we have an \emph{injective} lifting homomorphism $\dlift\colon\pi_0\diff{\nsurf}\to\pi_0\diff{\osurf}$, see also \cite{MargalitWinarski:BLMS:2021, Raman:JRAM:2025, Lucas:AM:2025} for the current state of the problem.
In fact, injectivity of $\dlift_0$ implies injectivity of $\flift_1$.

\item In general, the homomorphism $\dlift_0\colon\pi_0\stab{\nfunc,\nclset} \to \pi_0\stab{\ofunc,\oclset}$ between ``full'' mapping class groups preserving maps $\nfunc$ and $\ofunc$ is defined only when $\nclset$ is either empty or has a non-empty interior.
However, there are examples when even $\dlift_0\colon\pi_0\stab{\nfunc} \to \pi_0\stab{\ofunc}$ is not injective.
\end{enumerate}
\end{subremark}

\subsection{Structure of the paper}
Section~\ref{sect:preliminaries} contains some algebraic preliminaries.
We recall Zappa-Szép and semidirect products of groups (\S\ref{sect:zappa-szep-product}), the holomorph of a Lie group (\S\ref{sect:holomorph}), and homotopy equivalence of fibrations (\S\ref{sect:homot-equiv-fibrations}).
In Section~\ref{sect:lift-diff-manifs} we study some properties of maps $\dlift$ and $\flift$ in case of surfaces.
In particular, in Corollary~\ref{cor:theta_orb_to_orb_X} we show existence of the diagram~\eqref{equ:nsdo_osdo}.

Sections~\ref{sect:fibration-T2-S1} and~\ref{sect:fibration-K-S1} are preparatory for the proofs of Theorems~\ref{th:main:maps-no-critical-points} and~\ref{th:main:maps-no-critical-points:relat}.
Note that the fact that the middle ``dashed'' inclusions $\torHolom\subset\torDiff$ and $\klnHolom\subset\klnDiff$ from Diagram~\eqref{equ:st_diff_incl} are homotopy equivalences is well known, see Theorems~\ref{th:difft2_hom_type} and~\ref{th:diffKln_hom_type}.
Using those theorems we compute there the homotopy types of different subgroups of the diffeomorphism groups of $\Torus$ and $\KleinBottle$, including the stabilizers of locally trivial fibrations of $\Torus$ and $\KleinBottle$ over the circle $\Circle$.
In particular, the stabilizer of the fibrations $\ofunc\colon\Torus\to\Circle$ is described in Lemma~\ref{lm:ofstab_ex_factor} and~\ref{lm:ofstab_ex_factor:rel}, while the stabilizers of $\nfunc\colon\KleinBottle\to\Circle$ in Lemma~\ref{lm:nfstab_ex_factor}.

In Section~\ref{sect:lift_diff_nsurf} we discuss the homotopy types of diffeomorphism groups $\diff{\surf,\nclset}$ of other surfaces.
Section~\ref{sect:funct-on-surfaces} recalls the known facts about the homotopy types of stabilizers and orbits of maps $\nfunc\to\onemanif$ having critical points.

\section{Preliminaries}\label{sect:preliminaries}
\subsection{Morphisms of diagrams}
The following lemma is well known and elementary.
We will use it several times and therefore mention explicitly.
\begin{sublemma}\label{lm:GA_HB_incl}
Let $\alpha\colon G \to H$ be a homomorphism of groups, $A\subset G$ and $B\subset H$ be subgroups such that $\alpha(A) \subset B$.
Then we have the induced map $\hat{\alpha}\colon G/A \to H/B$ between the \term{left} cosets making commutative the following diagram:
\[
\xymatrix@C=4em@R=1.5em{
    B \ar@{^(->}[r] &
    H \ar@{->>}[r] &
    H/B \\
    A \ar@{^(->}[r] \ar[u]^{\alpha}&
    G \ar@{->>}[r]  \ar[u]^{\alpha}&
    G/A             \ar[u]^{\hat{\alpha}}
}
\]
Moreover, suppose $\alpha$ is injective.
Then $\hat{\alpha}$ is injective iff $\alpha(A) = B \cap \alpha(G)$.
\end{sublemma}

\begingroup
\subsection{Zappa-Szép products}
\label{sect:zappa-szep-product}
The following lemma is well known and elementary:
\begin{sublemma}\label{lm:grp_split_kxa}
Let $\grp$ be a topological group with the unit element $e$ and $\Agrp,\Bgrp \subset \grp$ are subgroups.
Then following conditions are equivalent:
\begin{enumerate}[leftmargin=*, label={\rm(\alph*)}]
\item\label{lm:grp_split_kxa:mult_AB}
the multiplication map $\gamma\colon\Agrp\times\Bgrp \to \grp$, $\gamma(a,b) = ab$, is a homeomorphism;
\item\label{lm:grp_split_kxa:mult_BA}
the multiplication map $\delta\colon\Bgrp\times\Agrp \to \grp$, $\delta(b,a) = ba$, is a homeomorphism;
\item\label{lm:grp_split_kxa:retr_to_A}
there is a retraction $\alpha\colon\grp\to\Agrp$ taking constant values on \term{left} cosets $\grp/\Bman=\{g\Bman \mid g\in\grp\}$ and fixed on $\Agrp$, i.e.\ $\alpha(ab) = a$ for all $a\in\Agrp$ and $b\in\Bgrp$;
\item\label{lm:grp_split_kxa:retr_to_B}
there is a retraction $\beta\colon\grp\to\Bgrp$ taking constant values on \term{right} cosets $\Aman\!\setminus\!\grp=\{\Aman g \mid g\in\grp\}$, i.e.\ $\beta(ab) = b$ for all $a\in\Agrp$ and $b\in\Bgrp$.
\end{enumerate}
\end{sublemma}
\begin{proof}
\ref{lm:grp_split_kxa:mult_AB}$\Leftrightarrow$\ref{lm:grp_split_kxa:mult_BA}.
Note that we have the following commutative diagram:
\[
\xymatrix@C=8em{
    \Agrp\times\Bgrp
        \ar@{->>}[r]^-{(a,b) \ \mapsto \ (b^{-1}, a^{-1})}
        \ar[d]_-{\gamma\colon (a,b) \ \mapsto \ ab} &
    \Bgrp\times\Agrp      \ar[d]^-{\delta\colon (b,a) \ \mapsto \ ba} \\
    \grp \ar@{->>}[r]^-{g \ \mapsto \ g^{-1}} &
    \grp
}
\]
Since the horizontal arrows are homeomorphisms, it follows that $\gamma$ is a homeomorphisms if and only if $\delta$ is so.

\ref{lm:grp_split_kxa:mult_AB}$\Rightarrow$\ref{lm:grp_split_kxa:retr_to_A}\&\ref{lm:grp_split_kxa:retr_to_B}
Suppose the map $\gamma\colon\Agrp\times\Bgrp \to \grp$, $\gamma(a,b) = ab$, is a bijection, so every $g\in\grp$ is represented as a product $g=ab$ for a unique $a\in\Agrp$ and $b\in\Bgrp$, and $(a,b) = \gamma^{-1}(g)$.

Let $p_1\colon\Agrp\times\Bgrp\to\Agrp$, $p_1(a,b) = a$, and $p_2\colon\Agrp\times\Bgrp\to\Bgrp$, $p_2(a,b) = b$ be the canonical projections.
Then the following two maps $\alpha=p_1\circ\gamma^{-1}\colon\grp\to\Agrp$ and $\beta=p_2\circ\gamma^{-1}\colon\grp\to\Bgrp$ satisfy \ref{lm:grp_split_kxa:retr_to_A} and \ref{lm:grp_split_kxa:retr_to_B} respectively.

Indeed, let $a\in\Agrp$ and $b\in\Bgrp$.
Then $\alpha(ab) = p_1\circ\gamma^{-1}(ab) = p_1(a,b)=a$, and similarly $\beta(ab)=b$.
This implies that $\alpha$ takes the same value $a$ on all the left coset $aB$, while $\beta$ takes the same value $b$ on all the right coset $Ab$.
Moreover, $\alpha(a)=a$ and $\beta(b)=b$.
Hence, if $\gamma$ is a homeomorphism, i.e.\ $\gamma^{-1}$ is continuous, then $\alpha$ and $\beta$ are desired retractions.

\ref{lm:grp_split_kxa:retr_to_A}$\Rightarrow$\ref{lm:grp_split_kxa:mult_AB}
Suppose $\alpha\colon\grp\to\Agrp$ is a retraction which takes constant values of left cosets $\grp/\Bgrp$.
This means that $\alpha(ab) = \alpha(a) = a$ for all $a\in\Agrp$ and $b\in\Bgrp$.
In particular, $b=\alpha(ab)^{-1} ab$, and hence $\alpha(g)^{-1} g \in \Bgrp$ for every $g\in\grp$.
Hence we get a well defined map $\gamma'\colon\grp\to\Agrp\times\Bgrp$, $\gamma'(g) = (\alpha(g), \alpha(g)^{-1} g)$.
It easily follows that $\gamma'$ is a continuous inverse of $\gamma$, so $\gamma$ is a homeomorphism.

The proof of \ref{lm:grp_split_kxa:retr_to_B}$\Rightarrow$\ref{lm:grp_split_kxa:mult_AB} is similar.
In this case the inverse $\gamma^{-1}\colon\grp\to\Agrp\times\Bgrp$ is given by $\gamma^{-1}(g) = (g \beta(g)^{-1}, \beta(g))$.
\end{proof}

\begin{subdefinition}
If either of the equivalent conditions of Lemma~\ref{lm:grp_split_kxa} hold, then $\grp$ is called an \term{(internal) Zappa-Szép product} of $\Agrp$ and $\Bgrp$, and denoted as $\grp = \Agrp\btimes\Bgrp$.

If in this case $\Agrp$ is normal, then $\grp$ is called a \term{semidirect product} of $\Agrp$ and $\Bgrp$ and denoted by $\grp = \Agrp\rtimes\Bgrp$.

Moreover, if both $\Agrp$ and $\Bgrp$ are normal, then $\gamma$ is an isomorphism of groups and $\grp$ is a \term{direct product} of these subgroups and denoted by $\grp = \Agrp\times\Bgrp$.
\end{subdefinition}

For detailed properties of Zappa-Szép product, see e.g.~\cite{Brin:CA:2005}.

Note that the equivalence \ref{lm:grp_split_kxa:mult_AB}$\Leftrightarrow$\ref{lm:grp_split_kxa:mult_BA} implies that $\grp = \Agrp\btimes\Bgrp$ is the same as $\grp = \Bgrp\btimes\Agrp$, so Zappa-Szép product of two groups is commutative.
However, for associativity one needs some ``compatibility'' axiom.

Let $\grp$ be a topological group and $\Agrp_1,\ldots,\Agrp_k\subset\grp$ be some subgroups.
We will say that \term{$\grp$ factors exactly into subgroups $\Agrp_1\ldots,\Agrp_k$} if the map
\[
    \gamma\colon\Agrp_1\times\cdots\times\Agrp_k \to \grp,
    \qquad
    \gamma(a_1,\ldots,a_k) = a_1\cdots a_k,
\]
is a homeomorphism.
We will denote this as $\grp = \Agrp_1\btimes\cdots\btimes\Agrp_k$.
Let us emphasize that this is just a formal notation depending on the order of multiples.

The following lemma will be used several times.
\begin{sublemma}\label{lm:ex_factor_inclusions}
Let $\grp$ be a topological group and $\Agrp, \grp_1,\ldots,\grp_k\subset\grp$ be some subgroups.
Denote $\Agrp_i = \Agrp\cap\grp_i$, $i=1,\ldots,k$.
Suppose $\grp = \grp_1\btimes\cdots\btimes\grp_k$, $\Agrp = \Agrp_1\btimes\cdots\btimes\Agrp_k$, and for each $i=1,\ldots,k$ the inclusion $j_i\colon\Agrp_i\subset\grp_i$ is a homotopy equivalence.
Then the inclusion $j\colon\Agrp\subset\grp$ is a homotopy equivalence as well.
\end{sublemma}
\begin{proof}
The assumptions $\grp = \grp_1\btimes\cdots\btimes\grp_k$ and $\Agrp = \Agrp_1\btimes\cdots\btimes\Agrp_k$ mean that we have the following commutative diagram
\[
\xymatrix@C=8em{
    \grp_1\times\cdots\times\grp_k
        \ar@{->>}[r]^-{\gamma\colon(g_1,\ldots,g_k) \ \mapsto \ g_1\cdots g_k}_-{\cong} &
    \grp \\
    \Agrp_1\times\cdots\times\Agrp_k
        \ar@{^(->}[u]^-{j_1\times\cdots\times j_k}
        \ar@{->>}[r]^-{\gamma}_-{\cong} &
    \Agrp
        \ar@{^(->}[u]
}
\]
in which the horizontal arrows are homeomorphisms.
Moreover, since every $j_i$ is a homotopy equivalence, it easily follows that so is their product $j_1\times\cdots\times j_k$.
Hence $j$ is also a homotopy equivalence.
\end{proof}

\subsection{Dihedral extension of an abelian group}
\label{sect:holomorph}
Let $(\Agrp,+)$ be an abelian group and $\bZ_{2} = \{0,1\}$ be the cyclic group of order $2$.
Then it has an automorphism $\eps\colon \Agrp\to\Agrp$, $\eps(a) = -a$ of order two, and this allows to define the semidirect product $\Dih(\Agrp):= \Agrp\rtimes_{\eps}\bZ_{2}$ corresponding to that automorphism.
Thus $\Dih(\Agrp)$ is a cartesian product of sets $\Agrp\times\bZ_{2}$ with the following operation: $(a,s)(b,t) = (a+(-1)^{s}b, s+t)$.

For example, the usual dihedral group $\bD_{n}$ is $\Dih(\bZ_{n})$, the orthogonal group $\Ort(2)$ is $\Dih(\SO(2)) = \Dih(\Circle)$.
We will also consider below the group $\Dih(\bZ)$.
\endgroup

\subsection{Holomorph of a Lie group}
\label{subsect:holomorph}
Let $\grp$ be a Lie group with the unit element $e$, and $\diff{\grp}$ be the group of its $\Cinfty$ diffeomorphisms.
Then for each $g\in\grp$ the corresponding \term{left shift} $\tShiftX{g}\colon\grp\to\grp$, $\tShiftX{g}(x) = gx$, is a diffeomorphism as well, and the correspondence $\rotact\colon\grp\to\diff{\grp}$, $\rotact(g) = \tShiftX{g}$, is a \term{monomorphism}.
Thus, one can regard $\grp$ as a subgroup of $\diff{\grp}$.

Let $\Aut(\grp)$ be the group of Lie group automorphisms of $\grp$.
They are also $\Cinfty$ diffeomorphisms of $\grp$, and hence we have the subgroup $\Holom{\grp}:=\gen{\grp, \Aut(\grp)}$ of $\diff{\grp}$ generated by left shifts and automorphisms of $\grp$, called the \term{holomorph} of $\grp$.

For example, $\Holom{\Circle} = \Dih(\Circle) = \Ort(2)$.

\begin{sublemma}\label{lm:incl_G_AutG__DiffG}
The holomorph $\Holom{\grp}$ splits into semidirect product $\Holom{\grp} = \grp\rtimes\Aut(\grp)$ of its subgroups $\grp$ and $\Aut(\grp)$.
\end{sublemma}
\begin{proof}
Evidently, $\grp\cap\Aut(\grp)=\{\id_{\grp}\}$, since every automorphism of $\grp$ fixes $e$, while a left shift by $g\in\grp\setminus\{e\}$ has no fixed points.
Moreover, for each $\phi\in\Aut(\grp)$ and $g\in\grp$
\[
    \phi\circ\tShiftX{g}\circ\phi^{-1}(x) = \phi( g \phi^{-1}(x) ) =  \phi( g )\circ \phi(\phi^{-1}(x) ) = \phi(g) x = \tShiftX{\phi(g)}(x),
\]
so $\grp$ is normal in $\Holom{\grp}$.
Hence $\Holom{\grp} = \grp\rtimes\Aut(\grp)$.
\end{proof}

\subsection{Diffeomorphisms of the circle}

Let $\CDiff$ be the group of diffeomorphisms of the circle and $\CYSubs\subset\Circle$ a non-empty closed subset.
For $a\in\Circle$, let $\rrt{a}\colon\Circle\to\Circle$, $\rrt{a}(w) = aw$ be the rotation by $a$.
Let also $\conj\colon\Circle\to\Circle$, $\conj(w) = \bar{w} = w^{-1}$, be the conjugation isomorphism, being a reflection with respect to the $x$-axis.
Note that then $\rrt{a}\conj\rrt{a}^{-1} = \rrt{a^2}\conj$ is a reflection with respect to the line passing through $\{\pm a\}$.
Define the following subgroups of $\CDiff$.
Let
\begin{itemize}
\item $\CDiffPl$ is the subgroup of orientation preserving diffeomorphisms;
\item $\CDiffY$ is the subgroup fixing $\CYSubs$ pointwise;
\item $\CDiffOdd = \{ \phi\in\CDiff \mid \phi(-w)=-\phi(w)\}$ is the subgroup of $\CDiff$ consisting of \term{odd} diffeomorphisms, i.e.\ commuting with the involution $w\mapsto -w$, and
\begin{align*}
\CDiffPlOdd  &:= \CDiffPl\cap\CDiffOdd,&
\CDiffYPl    &:= \CDiffPl\cap\CDiffY,\\
\CDiffYOdd   &:= \CDiffOdd\cap\CDiffY,&
\CDiffYPlOdd &:= \CDiffPlOdd\cap\CDiffY.
\end{align*}
\end{itemize}
The following statement is trivial:
\begin{sublemma}\label{lm:rev_or_circle}
Let $\phi\in\CDiff$ be a homeomorphism reversing orientation.
Then $\phi$ has exactly two fixed points, say $a_0$ and $a_1$.

Moreover, let $V_0, V_1$ be the connected components of $\Circle\setminus\{a_0,a_1\}$.
Then for $i=0,1$ there exists a unique point $b_i \in V_i$, such that $\phi(b_i) = -b_i$, so $\phi$ maps $b_i$ to its antipodal.

If $\phi$ is odd, then $a_0=-a_1$, and $b_0 = -b_1$, i.e.\ $\phi$ fixes an antipodal pair $\{\pm a_0\}$ and exchanges another antipodal pair $\{\pm b_0\}$, and no other fixed points or invariant antipodal pairs exist.
\end{sublemma}

\begin{sublemma}\label{lm:diffpl_circle}
Let $\CYSubs\subset\Circle$ be any \term{nonempty} subset.
Then the groups $\diffpl{\Circle,\CYSubs}$ and $\diffplodd{\Circle,\CYSubs}$ are contractible.
Moreover we have the following exact factorings:
\begin{align*}
\CDiff    &= \underbrace{\CDiffEPl\btimes\SO(2)}_{\CDiffPl} \rtimes \gen{\conj}, &
\CDiffOdd &= \underbrace{\CDiffEPlOdd\btimes\SO(2)}_{\CDiffPlOdd} \rtimes \gen{\conj}.
\end{align*}

Let $a\in\Circle$.
Then
\begin{align*}
\diff{\Circle,a} &= \diffpl{\Circle,a} \rtimes \gen{\rrt{a^2}\conj}, &
\underbrace{\diffodd{\Circle,a}}_{\diffodd{\Circle,\{\pm a\}}}
    &= \underbrace{\diffplodd{\Circle,a}}_{\diffplodd{\Circle,\{\pm a\}}} \rtimes \gen{\rrt{a^2}\conj}.
\end{align*}

Let $a,b\in\Circle$ be two distinct points.
Fix any diffeomorphism $q\in\CDiff$ such that $q(1)=a$ and $q(-1)=b$.
Then 
\[
    \diff{\Circle,\{a,b\}} = \diffpl{\Circle,\{a,b\}} \rtimes \gen{q \conj q^{-1}}.
\]

Finally, if $|\CYSubs|\geq3$, then $\diff{\Circle,\CYSubs}=\diffpl{\Circle,\CYSubs}$, $\diffodd{\Circle,\CYSubs}=\diffplodd{\Circle,\CYSubs}$.
\end{sublemma}
\begin{proof}[Sketch of proof]
This statement is also well known and elementary.
We will just indicate the main arguments.

Clearly, the subgroups $\CDiffPl$ and $\gen{\conj}$ intersects by $\{\id_{\Circle}\}$, generate $\CDiff$, and $\CDiffPl$ is normal.
Hence $\CDiff = \CDiffPl\rtimes\gen{\conj}$.

Consider further the following map 
\[
    \alpha\colon\CDiffPl\to\SO(2), 
    \qquad 
    \alpha(\phi)(w) = \phi(1)w,
\]
associating to each $\phi\in\CDiffPl$ rotation by $\phi(1)$.
Then it is a retraction taking constant values on left cosets $\CDiffPl/\CDiffEPl$, whence 
\[\CDiffPl = \CDiffEPl\btimes\SO(2).\]
Hence by Lemma~\ref{lm:grp_split_kxa}, $\CDiffPl$ factors exactly into subgroups $\CDiffEPl$ and $\SO(2)$.

It is easy to see that the restriction $\restr{\alpha}{\CDiffPlOdd}$ takes constant values on the left cosets $\CDiffPlOdd/\CDiffEPlOdd$.
This gives the exact factoring 
\[\CDiffPlOdd = \CDiffEPlOdd\btimes\SO(2).\]

Finally, let $p\colon\bR\to\Circle$, $p(s) = e^{2\pi i s}$, be the universal covering map.
Then every $\phi\in\CDiffEPl$ has a unique lifting $\tilde{\phi}\in\diff{\bR}$ having the properties $\tilde{\phi}(0)=0$ and $\tilde{\phi}(s+1)=\tilde{\phi}(s)+1$ for all $s\in\bR$.
Moreover, if $\phi$ is odd, then $\tilde{\phi}(s+\tfrac{1}{2})=\tilde{\phi}(s)+\tfrac{1}{2}$.
Also, in the following \term{isotopy} $\tilde{\phi}_{t} = t\tilde{\phi} + (1-t)\id_{\bR}$, $t\in[0;1]$, between $\tilde{\phi}=\tilde{\phi}_{1}$ and $\id_{\bR}=\tilde{\phi}_{0}$ every $\tilde{\phi}_{t}$ has the same corresponding properties as $\tilde{\phi}$.
Hence it induces an isotopy between $\phi$ and $\id_{\Circle}$ which also preserves oddness (if $\phi$ is odd).
This gives a contractibility of $\diffpl{\Circle,1}$ and $\diffplodd{\Circle,1}$.
All other statements are left for the reader.
\end{proof}

\subsection{Homotopy equivalence of fibrations}
\label{sect:homot-equiv-fibrations}
Recall that a continuous \term{surjective} map $\alpha\colon\Xman\to\Aman$ between topological spaces is a \term{Serre fibration} if it has homotopy lifting property for $n$-disks.
This means that for any $n\geq0$, a continuous map $H\colon D^n \times[0;1]\to \Aman$ and a continuous map $\tilde{h}\colon D^n \to \Xman$ such that $H(x,0) = \alpha\circ \tilde{h}(x)$ for all $x\in D^n$, there exists a continuous map $\tilde{H}\colon D^n \times [0;1]\to\Xman$ such that $\tilde{H}(x,0) = \tilde{h}(x)$, $(x\in D^n)$, and $H = \alpha\circ\tilde{H}$.

In particular, every locally trivial fibration, in particular, a covering map, is a Serre fibration.
The principal property of Serre fibrations is the long exact sequence of homotopy groups.
So if $a\in\Aman$, $\Fman = \alpha^{-1}(a)\subset\Xman$ is the corresponding fiber over the point $a$, and $x\in\Fman$ is any point, then $\alpha$ yields an isomorphism $\pi_k(\Xman,\Fman,x) \cong \pi_k(\Aman,a)$.
Then the long exact sequence of $(\Xman,\Fman,x)$ reduces to the following one:
\[
    \cdots\to \pi_k(\Fman,x) \to \pi_k(\Xman,x) \to \pi_k(\Aman,a) \to \pi_{k-1}(\Fman,x)\to \cdots
\]
The following elementary statement will be used several times:
\begin{sublemma}\label{lm:serre_fibration_homeq}
Let $\alpha\colon\Xman\to\Aman$ and $\beta\colon\Yman\to\Bman$ be two Serre fibrations, and $\Xman$ and $\Yman$ are path connected.
Suppose we have the following commutative diagram of continuous maps
\[
\begin{gathered}
\xymatrix{
    \Xman \ar@{->>}[r]^-{\alpha}  \ar[d]_-{p} &
    \Aman               \ar[d]^-{q} \\
    \Yman \ar@{->>}[r]^-{\beta} &
    \Bman
}
\end{gathered}
\]
For each $a\in \Aman$ denote $\Fman_a = \alpha^{-1}(a)$ and $\Gman_{q(a)} = \beta^{-1}(q(a))$, so $p(\Fman_a) \subset \Gman_{q(a)}$, and we get the following commutative diagram:
\begin{equation}\label{equ:morphism_sh_ex_seq}
\begin{gathered}
\xymatrix{
    \Fman_a \ar@{^(->}[r] \ar[d]_-{\restr{p}{\Fman_a}} &
    \Xman \ar@{->>}[r]^-{\alpha}  \ar[d]^-{p} &
    \Aman               \ar[d]^-{q} \\
    \Gman_{q(a)} \ar@{^(->}[r] &
    \Yman \ar@{->>}[r]^-{\beta} &
    \Bman
}
\end{gathered}
\end{equation}
Suppose that for each $a\in\Aman$ in the above diagram any two vertical arrows are weak homotopy equivalences.
Then the third arrow is also a weak homotopy equivalence.
\end{sublemma}
\begin{proof}
Let $x\in\Xman$ be any point, $y=p(x) \in \Yman$, $a=\alpha(x)\in\Aman$, and $b = \beta(y) = q(a) \in\Bman$.
Consider the induced morphisms of the corresponding long exact sequences of homotopy groups:
\[
\xymatrix{
    \cdots \ar[r] &
    \pi_k(\Fman_a,x)     \ar[r]           \ar[d]^-{(\restr{p}{\Fman_a})_k} &
    \pi_k(\Xman,x)       \ar[r]^-{\alpha} \ar[d]^-{p_k} &
    \pi_k(\Aman,a)       \ar[r]           \ar[d]^-{q_k} &
    \pi_{k-1}(\Fman_a,x) \ar[r]           \ar[d]^-{(\restr{p}{\Fman_a})_{k-1}} & \cdots \\
    \cdots \ar[r] &
    \pi_k(\Gman_{b},y)  \ar[r] &
    \pi_k(\Yman,y)         \ar[r]^-{\beta} &
    \pi_k(\Bman,b)      \ar[r] &
    \pi_{k-1}(\Gman_{b},y)     \ar[r] & \cdots
}
\]

Suppose that, say $\restr{p}{\Fman_a}$ and $p$, are weak homotopy equivalences, i.e.\ the corresponding arrows $(\restr{p}{\Fman_a})_{k}$ and $p_{k}$ are isomorphisms for all $k\geq1$ and bijections for $k=0$.
Then by Five Lemma so is $q_k$, but one should just be careful for the maps between $\pi_0$-sets and use only their bijectivity.
Hence $q$ is a weak homotopy equivalence as well.
Similar arguments hold for other pairs of vertical arrows in~\eqref{equ:morphism_sh_ex_seq}.
\end{proof}

\subsection{Liftings of diffeomorphisms and functions to orientable double coverings of nonorientable manifolds}\label{sect:lift-diff-manifs}

Let $\nsurf$ be a connected non\-orientable $n$-manifold, $\doublecover\colon\osurf\to\nsurf$ be an oriented double covering of $\nsurf$, and $\inv\colon\osurf\to\osurf$ be the corresponding smooth orientation reversing involution without fixed points generating the group $\bZ_{2}$ of covering transformations of $\osurf$, i.e.\ $\doublecover\circ\inv=\doublecover$ and $\inv^2 = \id_{\osurf}$.
Let also
\begin{itemize}
\item $\diffpl{\osurf}$ be the group of orientation preserving diffeomorphisms of $\osurf$,
\item $\centralizer{\inv} := \{\odif\in\diff{\osurf} \mid \inv\circ\odif = \odif\circ \inv \}$ be the \emph{centralizer} of $\inv$, i.e.\ the subgroup of $\diff{\osurf}$ consisting of diffeomorphisms commuting with $\inv$;
\item
$\centralizerpl{\inv} := \centralizer{\inv} \cap \diffpl{\osurf}$.
% \item
% given a closed subset, put $\oclset\subset\osurf$ $\centralizerpl{\inv,\oclset} := \centralizer{\inv} \cap \diffpl{\osurf,\oclset}$.
\end{itemize}
The following statement was used several times in the previous papers by the authors, e.g.~\cite[Lemma~4.8]{Maksymenko:AGAG:2006}.
We refer the reader to the book~\cite{Lima:pi1:2003} by E.~Lima for the proof, which is based on general theory of vector bundles and covering maps and the construction of the orientable double covering $\osurf$.
\begin{sublemma}[{\rm c.f.\ \cite[Proposition~8.6]{Lima:pi1:2003}},{~\cite[Lemma~2.2.2]{MaksymenkoKuznietsova:PIGC:2019}}]\label{lm:lift_nonor_diff}
For every $\ndif\in\diff{\nsurf}$ there exists a unique preserving orientation lifting $\odif\in\diffpl{\osurf}$, i.e.\ a diffeomorphism such that $\doublecover \circ \odif = \ndif \circ \doublecover$, so the following diagram is commutative:
\[
\xymatrix{
    \osurf \ar[r]^-{\odif} \ar[d]_-{\doublecover} &
    \osurf \ar[d]^-{\doublecover} \\
    \nsurf     \ar[r]^-{\ndif} &
    \nsurf
}
\]
This diffeomorphism $\odif$ also commutes with $\inv$, i.e.\ belongs to $\centralizerpl{\inv}$, and the correspondence $\ndif\mapsto\odif$ is an isomorphism of topological groups 
\[\dlift\colon\diff{\nsurf} \xrightarrow{~\cong~} \centralizerpl{\inv} \subset \diff{\osurf}.\]
\end{sublemma}

Define further the following \term{injective continuous map}:
\[
    \flift\colon\Ci{\nsurf}{\onemanif}\to\Ci{\osurf}{\onemanif},
    \qquad
    \flift(\nfunc)=\nfunc\circ\doublecover.
\]
\begin{sublemma}\label{lm:theta_orb_to_orb}
Let $\nfunc\in\Ci{\nsurf}{\onemanif}$ and $\ofunc = \nfunc\circ\doublecover\in\Ci{\osurf}{\onemanif}$.
Then
\begin{align}\label{lm:dlift_flift_sdo}
    &\dlift\bigl(\stab{\nfunc}\bigr) = \stab{\ofunc}\cap\dlift\bigl(\diff{\nsurf}\bigr)
    = \stab{\ofunc}\cap\centralizerpl{\inv}, &
    &\flift\bigl(\orb{\nfunc}\bigr)  \subset \orb{\ofunc},
\end{align}
and we have the following commutative diagram:
\begin{equation}\label{equ:q_i__th_q}
\begin{gathered}
\xymatrix@C=5.6em{
    \stab{\ofunc} \ar@{^(->}[r]^-{\sincl} &
    \diff{\osurf}
        \ar[r]^-{\actmap_{\ofunc}\colon \odif \, \mapsto \, \ofunc \circ \odif} &
    \orb{\ofunc}  \\
    \stab{\nfunc} \ar@{^(->}[r]^-{\sincl}  \ar[u]^-{\dlift} &
    \diff{\nsurf}
        \ar[r]^-{\actmap_{\nfunc}\colon \ndif \, \mapsto \, \nfunc \circ \ndif}
        \ar[u]^-{\dlift}
    & \orb{\nfunc} \ar[u]_-{\flift\colon \gfunc \, \mapsto \, \gfunc\circ\doublecover}
}
\end{gathered}
\end{equation}
\end{sublemma}
\begin{proof}
Let $\ndif\in\diff{\nsurf}$ and $\odif=\dlift(\ndif)\in\diff{\osurf}$.
Then we have the following commutative diagram:
\[
\xymatrix{
    \osurf \ar[r]^-{\odif} \ar[d]_-{\doublecover} &
    \osurf \ar[d]^-{\doublecover} \ar[rd]^-{\ofunc} \\
    \nsurf     \ar[r]^-{\ndif} &
    \nsurf     \ar[r]^-{\nfunc} &
    \onemanif
}
\]
Hence
\begin{equation}\label{equ:lift_foh}
    \flift\circ\actmap_{\nfunc}(\ndif) =
    \flift(\nfunc\circ\ndif) =
    \nfunc\circ\ndif\circ\doublecover =
    \nfunc\circ\doublecover\circ\dlift(\ndif) =
    \ofunc\circ\dlift(\ndif) =
    \actmap_{\ofunc}\circ\dlift(\ndif),
\end{equation}
which implies $\flift\bigl(\orb{\nfunc}\bigr) \subset \orb{\ofunc}$ and proves commutativity of the right square of~\eqref{equ:q_i__th_q}.

Moreover, if $\ndif\in\stab{\nfunc}$, i.e.\ $\nfunc\circ\ndif=\nfunc$, then $\ofunc\circ\dlift(\ndif)\stackrel{\eqref{equ:lift_foh}}{=}\nfunc\circ\ndif\circ\doublecover=\nfunc\circ\doublecover=\ofunc$.
This shows that $\dlift\bigl(\stab{\nfunc}\bigr) \subset \stab{\ofunc}\cap\dlift\bigl(\diff{\nsurf}\bigr)$ and thus proves commutativity of the left square of~\eqref{equ:q_i__th_q}.

Conversely, let $\odif\in\stab{\ofunc}\cap\dlift\bigl(\diff{\nsurf}\bigr)$, so $\ofunc\circ\odif=\ofunc$ and $\odif=\dlift(\ndif)$ for some $\ndif\in\diff{\nsurf}$.
We need to show that $\nfunc\circ\ndif=\nfunc$.
Let $x\in\nsurf$ and $y\in\osurf$ be any point such that $x = \doublecover(y)$.
Then
\[
    \nfunc\circ\ndif(x) =
    \nfunc\circ\ndif\circ\doublecover(y) =
    \nfunc\circ\doublecover\circ\odif(y) =
    \ofunc\circ\odif(y) =
    \ofunc(y) =
    \nfunc\circ\doublecover(y) =
    \nfunc(x).
    \qedhere
\]
\end{proof}

Let us discuss the liftings of diffeomorphisms fixed on some closed subset $\nclset$ of $\nsurf$.
\begin{subcorollary}\label{cor:lift_nonor_did__or_did}
Let $\nclset\subset\nsurf$ be a closed subset and $\oclset = \doublecover^{-1}(\nclset) \subset \osurf$.
Then
\begin{equation}\label{equ:dlift_dnx_dox}
    \dlift\bigl(\diffid{\nsurf,\nclset}\bigr)
        \subset
    \diffid{\osurf,\oclset}.
\end{equation}
In particular, we obtain a monomorphism of topological groups 
\[\dlift\colon\diffid{\nsurf,\nclset} \to \diffid{\osurf,\oclset}.\]

Moreover, if $\nclset = \Cl{\Int{\nclset}}$, then $\dlift\bigl(\diff{\nsurf,\nclset}\bigr) \subset \diff{\osurf,\oclset}$.
\end{subcorollary}
\begin{proof}
1) Let $\ndif\in\diffid{\nsurf,\nclset}$, so there is an isotopy $\ndif_t\colon\nsurf\to\nsurf$, $t\in[0;1]$, such that $\ndif_0 = \id_{\nsurf}$, $\ndif_1 = \ndif$, and each $\ndif_t$ is fixed on $\nclset$.
Let also $\odif_t = \dlift(\ndif_t)\colon\osurf\to\osurf$, $t\in[0;1]$, be the corresponding lifting of that isotopy.
We claim that $\odif_t(y)=y$ for all $y\in\oclset$, i.e.\ the isotopy $\{\odif_t\}_{t\in[0;1]}$ is fixed on $\oclset$, which will imply that $\dlift(\ndif_1) = \odif_1 \in\diffid{\osurf,\oclset}$.

Indeed, let $y\in\oclset$ be any point, $y'=\inv(y)$, and $x = \doublecover(y) \in \nclset$, so $\doublecover^{-1}(x) = \{y,y'\}$.
Then the identity $\doublecover\circ\odif_t(y) = \ndif_t\circ\doublecover(y) = \ndif_t(x)=x$, implies that $\odif_t(y) \in \doublecover^{-1}(x) = \{y,y'\}$.
Hence, we get a continuous map $\gamma\colon[0;1]\to\{y,y'\}$, $\gamma(t) = \odif_t(y)$.
Since $\{y,y'\}$ is discrete, $\gamma$ must be constant.

Now note that $\odif_0 = \dlift(\id_{\nsurf})$ is a preserving orientation lifting of $\id_{\nsurf}$, and therefore it must be $\id_{\osurf}$.
Hence $\gamma(t) = \odif_t(y) = \odif_0(y) = y$ for all $t\in[0;1]$.
Thus the isotopy $\{\odif_t\}_{t\in[0;1]}$ is fixed on $\oclset$.

2) Suppose $\nclset = \Cl{\Int{\nclset}}$ so it is the closure of its interior.
Recall, e.g.~\cite[Exercise~1.4.C]{Engelking:GT:1989}, that a map $\doublecover\colon\osurf\to\nsurf$ is open iff either of the following conditions holds:
\begin{itemize}
\item $\Int{\doublecover^{-1}(\nclset)}  = \doublecover^{-1}(\Int{\nclset})$ for every subset $\nclset\subset\nsurf$;
\item $\Cl{\doublecover^{-1}(\nclset)}  = \doublecover^{-1}(\Cl{\nclset})$ for every subset $\nclset\subset\nsurf$.
\end{itemize}
Since the covering map $\doublecover$ is open, it follows that
\begin{align}
    \Int{\oclset} &= \Int{\doublecover^{-1}(\nclset)} = \doublecover^{-1}(\Int{\nclset}), \nonumber \\
    \label{equ:cl_int_tx__tx}
    \Cl{\Int{\oclset}} &=
    \Cl{\doublecover^{-1}(\Int{\nclset})} =
    \doublecover^{-1}(\Cl{\Int{\nclset}}) =
    \doublecover^{-1}(\nclset) = \oclset.
\end{align}

Let $\ndif\in\diff{\nsurf,\nclset}$.
We should prove that $\odif = \dlift(\ndif)\in\diff{\osurf,\oclset}$.
Since $\Cl{\Int{\oclset}}=\oclset$, it suffices to prove that $\odif(y)=y$ for every $y\in\Int{\oclset}$.
Then due to~\eqref{equ:cl_int_tx__tx} it will also be fixed on its closure $\oclset$.

Let $y'=\inv(y)$ and $x = \doublecover(y)=\doublecover(y')\in\Int{\nclset}$.
Let also $\Uman\subset\Int{\nclset}$ be an open neighborhood of $x$ such that $\doublecover^{-1}(\Uman)$ is a disjoint union of two open neighborhoods $\Vman$ and $\Vman'$ of $y$ and $y'$ respectively, each of which is homeomorphically mapped onto $\Uman$ via $\doublecover$.
By assumption $\ndif$ is fixed on $\Uman$.
Then there are exactly two liftings of $\restr{\ndif}{\Uman}$, namely
$\id_{\Vman\cup\Vman'}$ and $\restr{\inv}{\Vman\cup\Vman'}$.
But the latter one reverses orientation, whence $\restr{\odif}{\Vman\cup\Vman'} = \id_{\Vman\cup\Vman'}$, so $\odif$ is fixed on $\Vman\cup\Vman'$.
In particular, $\odif(y)=y$.
\end{proof}
Notice that if $\Cl{\Int{\nclset}}\ne\nclset$, then in general,
\[
    \dlift\bigl(\diff{\nsurf,\nclset}\bigr) \not\subset \diff{\osurf,\oclset}.
\]
\begin{subcounterexample}\rm
Let $\Circle = \{|z|=1\}$ be the unit circle in the complex plane $\bC$, $\osurf = \Circle\times[-1;1]$ be the cylinder.
Consider the following reversing orientation involution without fixed points: $\inv\colon\osurf\to\osurf$, $\inv(z,t) = (-z,-t)$.
It defines a free action of a group $\bZ_{2}$ on $\osurf$
Then the quotient space $\nsurf:=\osurf/\inv$ is a M\"obius band, and the corresponding quotient map $\doublecover\colon\osurf\to\nsurf$ is an orientable double covering for $\nsurf$.

Let $\oclset = \{\pm1\} \times [-1;1]$ and $\nclset=\doublecover(\oclset)$.
Evidently, $\oclset$ is $\inv$-invariant, so $\oclset = \doublecover^{-1}(\nclset)$.
Note also that $\Int{\nclset}=\varnothing$, and therefore $\nclset \ne \Cl{\Int{\nclset}}$.

Consider the following diffeomorphism $\odif\colon\osurf\to\osurf$, $\odif(z,t) = (\bar{z}, t)$, being fixed on $\oclset$, so $\odif\in\diff{\osurf,\oclset}$.
Note that $\odif$ also commutes with $\inv$:
\[
    \odif\circ\inv(z,t) = \inv\circ\odif(z,t) = (-\bar{z}, -t),
\]
whence it induces some diffeomorphism $\ndif\in\diff{\nsurf,\nclset}$ fixed on $\nclset$.
In particular, $\odif$ is a lifting of $\ndif$.
However, $\odif$ \term{reverses} orientation of $\osurf$, and therefore $\dlift(\ndif) = \odif\circ\inv$, which is \term{not fixed on $\oclset$}.
Thus $\dlift\bigl(\diff{\nsurf,\nclset}\bigr) \not\subset \diff{\osurf,\oclset}$.
\end{subcounterexample}

\begin{subcorollary}\label{cor:theta_orb_to_orb_X}
Let $\nfunc\in\Ci{\nsurf}{\onemanif}$, $\ofunc = \flift(\nfunc)=\nfunc\circ\doublecover\in\Ci{\osurf}{\onemanif}$, $\nclset \subset \nsurf$ be a closed subset, and $\oclset = \doublecover^{-1}(\nclset)$.
Denote $\stabis{\nfunc,\nclset} := \stab{\nfunc} \cap \diffid{\nsurf,\nclset}$.
\begin{enumerate}[leftmargin=*, label={\rm(\arabic*)}]
\item\label{enum:cor:theta_orb_to_orb_X:stab}
Then $\dlift\bigl(\stabis{\nfunc,\nclset}\bigr) \subset \stabis{\ofunc,\oclset}$.
\item\label{enum:cor:theta_orb_to_orb_X:orb}
If the map $\actmap_{\nfunc}\colon\diffid{\nsurf,\nclset} \to \orbsub{\nfunc}{\nfunc,\nclset}$ is surjective, then $\flift\bigl(\orbsub{\nfunc}{\nfunc,\nclset}\bigr) \subset \orbsub{\ofunc}{\ofunc,\oclset}$ and we have the following commutative diagram:
\begin{equation}\label{equ:q_i__th_q_pathcomps}
\begin{gathered}
\xymatrix{
    \stabis{\ofunc,\oclset} \ar@{^(->}[r]^-{\sincl} &
    \diffid{\osurf,\oclset}
        \ar[r]^-{\actmap_{\ofunc}} &
    \orbsub{\ofunc}{\ofunc,\oclset}  \\
    \stabis{\nfunc,\nclset} \ar@{^(->}[r]^-{\sincl}  \ar[u]^-{\dlift} &
    \diffid{\nsurf,\nclset}
        \ar@{->>}[r]^-{\actmap_{\nfunc}}
        \ar[u]^-{\dlift}
    & \orbsub{\nfunc}{\nfunc,\nclset} \ar[u]_-{\flift}
}
\end{gathered}
\end{equation}
\end{enumerate}
\end{subcorollary}
\begin{proof}
\ref{enum:cor:theta_orb_to_orb_X:stab}    
First note that $\actmap_{\nfunc}\colon\diff{\nsurf,\nclset}\to\orb{\nfunc,\nclset}$ is continuous.
Therefore it sends path components to path components and, in particular, $\actmap_{\nfunc}\bigl(\diffid{\nsurf,\nclset}\bigr) \subset \orbsub{\nfunc}{\nfunc,\nclset}$.
Hence the arrow $\actmap_{\nfunc}$ in~\eqref{equ:q_i__th_q_pathcomps} is well defined.
Similarly, the arrow $\actmap_{\ofunc}$ in~\eqref{equ:q_i__th_q_pathcomps} is defined as well.

Since $\diffid{\nsurf,\nclset} \subset \diff{\nsurf,\nclset}$, we see that
\[
    \stabis{\nfunc,\nclset} = \stab{\nfunc} \cap \diffid{\nsurf,\nclset} =
    \stab{\nfunc} \cap \diff{\nsurf,\nclset} \cap \diffid{\nsurf,\nclset} =
    \stab{\nfunc,\nclset} \cap \diffid{\nsurf,\nclset}.
\]
Moreover, $\dlift\bigl(\stab{\nfunc}\bigr) \subset \stab{\ofunc}$ and $\dlift\bigl(\diffid{\nsurf,\nclset}\bigr) \subset \diffid{\osurf,\oclset}$, due to~\eqref{lm:dlift_flift_sdo} and~\eqref{equ:dlift_dnx_dox} respectively.
Therefore $\dlift\bigl(\stabis{\nfunc,\nclset}\bigr) \subset \stabis{\ofunc,\oclset}$, and we also get a commutativity of the left square in~\eqref{equ:q_i__th_q_pathcomps}.

\ref{enum:cor:theta_orb_to_orb_X:orb}
Suppose $\actmap_{\nfunc}$ is surjective, and let $\gfunc \in \orbsub{\nfunc}{\nfunc,\nclset}$, so $\gfunc = \nfunc\circ\ndif$ for some $\ndif\in\diffid{\nsurf,\nclset}$.
Then by~\eqref{equ:lift_foh}, $\flift(\gfunc) = \flift(\nfunc\circ\ndif) = \ofunc\circ\dlift(\ndif)$.
Since $\dlift(\ndif)\in\diffid{\osurf,\oclset}$, we obtain that $\flift(\gfunc) \in \orbsub{\ofunc}{\ofunc,\oclset}$.
\end{proof}

\section{Locally trivial fibration $\ofunc\colon\Torus\to\Circle$}\label{sect:fibration-T2-S1}
\subsection{Diffeomorphisms of $2$-torus $\Torus$}
\label{subsect:diff_t2}
Recall, see~\eqref{equ:tlindif}, that for every integral matrix $A=\amatr{p}{q}{r}{s}\in\GLZ{2}$ we have the following Lie group automorphism $\tLinDif{A}(z,w)=(z^p w^q,z^r w^s)$, of $\Torus$.
\begin{sublemma}\label{lm:AutT2_GLZ2}
$\Aut(\Torus) = \{ \tLinDif{A} \mid A \in \GLZ{2} \} \cong \GLZ{2}$.
\end{sublemma}
\begin{proof}
Note that we have a canonical trivialization of the tangent bundle $T\Torus = \Torus \times \bR^2$ so that the corresponding exponential map $\exp\colon T_{e}\Torus \to \Torus$ is a covering map given by $\exp(s,t) = (e^{2\pi i s}, e^{2\pi i t})$.
It is also well known that for every automorphism $\tordif\colon\Torus\to\Torus$ we have the following commutative diagram
\[
    \xymatrix{
        \bR^2 \ar@/^4ex/[rrr]^-{A_{\tordif}} \ar@{=}[r] &
        T_{e}\Torus \ar[r]^-{T_{e}\tordif} \ar[d]_-{\exp} &
        T_{e}\Torus \ar@{=}[r] \ar[d]^-{\exp} & \bR^2 \\
        & \Torus \ar[r]^{\tordif} & \Torus
    }
\]
As $\exp$ is a local diffeomorphism, $\tordif$ is completely determined by the matrix $A_{\tordif}$ of the isomorphism $T_{e}\tordif\colon \bR^2 = T_{e}\Torus \to T_{e}\Torus = \bR^2$.
Due to commutativity of the diagram, $T_{e}\tordif$ must preserve $\exp^{-1}(e) = \bZ^2$, whence $A_{\tordif}$ should have integer coefficients, i.e.\ $A_{\tordif} \in \GLZ{2}$.
This gives a monomorphism $\gamma\colon\Aut(\Torus) \to \GLZ{2}$, $\tordif\mapsto A_{\tordif}$.
One easily checks that $\gamma(\tLinDif{A}) = A$, whence $\gamma$ is an isomorphism.
\end{proof}

Recall further that the first homology group of $\Torus$ is $H_1(\Torus,\bZ) = \bZ^2$.
One can assume that the basis elements $(1,0),(0,1)\in\bZ^2$ are represented by the \term{meridian} $\Circle\times\{1\}$ and the \term{parallel} $\{1\}\times\Circle$ respectively.
This gives a homomorphism
\begin{equation}\label{equ:homol_DT_GL2Z}
    \homol\colon\diff{\Torus} \to \Aut\bigl( H_1(\Torus,\bZ) \bigr) = \GLZ{2},
\end{equation}
associating to $\tordif\in\diff{\Torus}$ the matrix of the automorphism of $H_1(\Torus,\bZ)$ induced by $\tordif$.
One easily checks that $\homol(\tLinDif{A}) = A$, i.e.\ the inclusion $\GLZ{2} \subset \diff{\Torus}$ is a \term{section} of $\homol$.
Hence, one can regard $\homol$ as a \term{retraction} of $\diff{\Torus}$ onto its subgroup $\GLZ{2}$.

The following lemma show that the middle upper inclusions in~\eqref{equ:st_diff_incl} and~\eqref{equ:st_diff_incl:ids} are homotopy equivalences.
\begin{subtheorem}[{\rm\cite{EarleEells:JGD:1969, Gramain:ASENS:1973}}]
\label{th:difft2_hom_type}
$\torDiffId = \ker(\homol)$ and the inclusion 
\[
    \rotact\colon\Torus\to\torDiffId, 
    \qquad
    \rotact(x) = \tShiftX{x},
\]
is a homotopy equivalence.
In particular, $\pi_0\diff{\Torus} \cong \GLZ{2}$ and the inclusion $\torHolom = \Torus\rtimes\GLZ{2}\subset \diff{\Torus}$ is a homotopy equivalence as well.
\end{subtheorem}
\begin{proof}
The statement that $\rotact$ is a homotopy equivalence can be found in~\cite{EarleEells:JGD:1969} or \cite[Th\'eor\`eme~1]{Gramain:ASENS:1973}, and the identity $\torDiffId = \ker(\homol)$ is proved e.g.\ in \cite[Theorem~2.5]{FarbMargalit:MGC:2012}.
\end{proof}

Define the following two subgroups
\begin{align*}
\torMerHolom &:= \{ \tShiftZW{a}{1} \mid a \in \Circle\}, &
\torParHolom &:= \{ \tShiftZW{1}{b} \mid b \in \Circle\},
\end{align*}
consisting of rotations along meridians and parallels respectively.
Clearly
\[
    \torHolomId = \torMerHolom \times \torParHolom.
\]

\subsection{Diffeomorphisms preserving foliation by meridians}
\label{sect:diff-pres-meridians-foliation}
Let $\TMerFolDiff$ be the subgroup of $\torDiff$ consisting of diffeomorphisms which send meridians to meridians but can interchange them, and $\torHMeridian = \torHolom\cap\TMerFolDiff$.

Remember that those meridians are contours of our fibration $\ofunc\colon\Torus\to\Circle$.
Our aim is to compute the homotopy types of certain subgroups of $\TMerFolDiff$.

1) Note that every $\tordif\in\TMerFolDiff$ is given by the formula 
\[\tordif(z,w) = (\zcoord(z,w), \wcoord(w)),\]
so its second coordinate function does not depend on $z$.
As $\tordif$ is a diffeomorphism, it easily follows that the map $w\mapsto\wcoord(w)$ is a diffeomorphism of $\Circle$, and the correspondence $\scoordHom\colon\TMerFolDiff\to\CDiff$, $\scoordHom(\tordif) = \wcoord$, is a surjective homomorphism.
Let $\TMerLPDiff = \ker(\scoordHom)$, so it consists of diffeomorphisms $\tordif$ of the form $\tordif(z,w) = (\zcoord(z,w), w)$.

Note that $\scoordHom$ admits a section $\jcoordHom\colon\CDiff \to \TMerFolDiff$, $\jcoordHom(\phi)(z,w) = (z,\phi(w))$ being also a homomorphism.
This gives a splitting into a semidirect product
\[\TMerFolDiff=\TMerLPDiff \rtimes j(\CDiff).\]

2) Consider further the homomorphism $\homol\colon\TMerFolDiff\to\GLZ{2}$ associating to each $\tordif\in\TMerFolDiff$ the corresponding automorphism of the homology group $H_1(\Torus,\bZ)$ induces by $\tordif$.
Let also $\TMerFolDiffIs$ be its kernel.
Then, by Theorem~\ref{th:difft2_hom_type}, $\TMerFolDiffIs$ coincides with the subgroup of $\TMerFolDiff$ consisting of diffeomorphisms isotopic to $\id_{\Torus}$.

3) Denote also $\TMerLPDiffIs = \TMerLPDiff \cap \TMerFolDiffIs$ and let $\TeMerLPDiffIs$ be the subgroup of $\TMerLPDiffIs$ consisting of diffeomorphisms fixing $e$.

4) Finally, we will need to consider the following two matrices $\MTau=\amatr{1}{1}{0}{1}$, $\MRefl = \amatr{-1}{0}{0}{1}$ and the following diffeomorphisms $\klnMerTwist=\tShiftZW{-1}{1}$, $\torMeridTwist=\tLinDif{\MTau}$, $\torMeridRefl = \tLinDif{\MRefl}$, $\klnYHomeo=\tLinDif{-E} \in\torHolom$:
\begin{equation}\label{equ:torus_diffs_tau_refls}
\begin{aligned}
    \torMeridTwist(z,w)      &= (zw, w),&  \qquad
    \torMeridRefl(z,w)       &= (\bar{z},w), \\
    \klnMerTwist(z,w)        &= (-z, w), &
    \klnYHomeo(z,w)          &= (\bar{z}, \bar{w}).
\end{aligned}
\end{equation}

Thus $\torMeridTwist$ is a Dehn twist along the meridian of $\Torus$, while $\torMeridRefl$ is a reflection of all meridians.
Denote by $\Pgrp = \gen{\torMeridTwist, \torMeridRefl, \klnYHomeo}$ the group generated by $\torMeridTwist, \torMeridRefl, \klnYHomeo$.
% Recalling that $\klnMerTwist(z,w) = (-z,w)$ and $\klnYHomeo(z,w) = (\bar{z},\bar{w})$,
One easily checks the following relations:
\begin{align*}
    &\klnMerTwist^2 = \klnYHomeo^2 = \torMeridRefl^2 =
    [\klnMerTwist,\torMeridTwist] =
    [\klnMerTwist,\klnYHomeo] =
    [\klnMerTwist,\torMeridRefl] =
    [\torMeridTwist,\klnYHomeo] = [\torMeridRefl,\klnYHomeo] = 1, &
    &\torMeridRefl\torMeridTwist \torMeridRefl = \torMeridTwist^{-1}.
\end{align*}
Hence
\[
    \Pgrp := \gen{\torMeridTwist, \torMeridRefl, \klnYHomeo}
           =  \bigl(\gen{\torMeridTwist} \rtimes \gen{\torMeridRefl} \bigr)
              \times \gen{\klnYHomeo}
           \cong (\bZ\rtimes\bZ_{2}) \times \bZ_{2} = \Dih(\bZ) \times \bZ_{2}.
\]

\begin{sublemma}\label{lm:TMerFolDiff:3x3}
We have the following commutative $3\times3$-diagram in which all rows and columns are short exact sequences:
\[
\xymatrix@C=5em{
    \TMerLPDiffIs  \ar@{^(->}[r] \ar@{^(->}[d] &
    \TMerFolDiffIs \ar@{->>}[r]  \ar@{^(->}[d] &
    \CDiffPl \ar@{^(->}[d] \ar@/^2ex/[l]^-{\jcoordHom}
    \\
    \TMerLPDiff \ar@{^(->}[r]               \ar@{->>}[d]^-{\homol'} &
    \TMerFolDiff \ar@{->>}[r]^-{\scoordHom} \ar@{->>}[d]^-{\homol'} &
    \CDiff \ar@{->>}[d] \ar@/^2ex/[l]^-{\jcoordHom}
    \\
    \gen{\torMeridTwist, \torMeridRefl} \ar@{^(->}[r] \ar@/^2ex/@{^(->}[u] &
    \Pgrp = \gen{\torMeridTwist, \torMeridRefl, \klnYHomeo}
       \ar@{->>}[r]^-{\torMeridTwist^{k} \torMeridRefl^{l} \klnYHomeo^{u} \ \mapsto \ \conj^{u} }
       \ar@/^2ex/@{^(->}[u]
       &
    \gen{\conj}
}
\]
where $\conj\colon\Circle\to\Circle$, $\conj(w) = \bar{w}$, is the complex conjugation, and $\homol'$ are homomorphisms retractions onto subgroups.
\end{sublemma}
\begin{proof}
We claim that
\[
    \homol(\TMerFolDiff)
        = \homol(\torHMeridian)
        = \homol(P)
        = \gen{\MTau, \MRefl, -E} =
        \bigl\{ \amatr{p}{q}{0}{s} \mid q\in\bZ, p,s=\pm1 \bigr\}.
\]
Indeed, the inclusion $\homol(\TMerFolDiff) \supset \homol(\torHMeridian)$ is trivial.
Conversely, let $\tordif\in\TMerFolDiff$ and $A=\homol(\tordif) = \amatr{p}{q}{r}{s}$.
Since $\tordif$ sends meridians to meridians, it follows that $p=\pm1$ and $r=0$.
But then $s=\pm1$, since $\pm1=|A|=ps$.
Hence $A\in\homol(\torHMeridian)$.

It also easily follows that $\homol(\TMerLPDiff) = \homol(\gen{\torMeridTwist, \torMeridRefl})$.

Note further, that the restriction $\restr{\homol}{\Pgrp}$ is injective, i.e.\ $\homol$ isomorphically maps $\Pgrp$ onto its image.
Hence the composition 
\[\homol'\colon\TMerFolDiff \xrightarrow{~\homol~} \homol(\Pgrp) \xrightarrow{~\homol^{-1}~} \Pgrp\]
is a retraction onto subgroup $\Pgrp$, while its restriction to $\TMerLPDiff$ is a retraction onto $\gen{\torMeridTwist, \torMeridRefl}$.
\end{proof}

\begin{sublemma}\label{lm:torHMeridian_torMeridian_homot_eq}
The groups $\TMerFolDiff$ and $\torHMeridian$ factor exactly into the following subgroups:
\begin{align}
    \label{equ:torMeridian_ex_factor_long}
    \TMerFolDiff \ &= \
        \overbrace{
            \underbrace{   \TeMerLPDiffIs \ \btimes \ \torMerHolom }_{\TMerLPDiffIs} \ \rtimes \
            \underbrace{   j(\CDiffEPl) \ \btimes \ \torParHolom   }_{j(\CDiffPl)}
        }^{\TMerFolDiffIs} \
     \ \rtimes \
        \overbrace{\gen{\torMeridTwist, \torMeridRefl, \klnYHomeo}}^{\Pgrp},
          \\
     \label{equ:torMeridian_ex_factor_shorter}
    \torHMeridian \ &= \
        \underbrace{
            \bigl(
                \underbrace{\{e\} \times \torMerHolom}_{\torHolom \cap \TMerLPDiffIs} \ \times \
                \underbrace{\{e\} \times \torParHolom}_{\torHolom \cap j(\CDiffPl)}
            \bigr)
        }_{\torHolomId = \torMerHolom \times \torParHolom = \torHolom \cap \TMerFolDiffIs}
        \ \rtimes \ \Pgrp.
\end{align}
Moreover, the groups $\TeMerLPDiffIs$ and $\CDiffEPl$ are contractible.
Therefore the inclusion $\torHMeridian \subset \TMerFolDiff$ is a homotopy equivalence.
\end{sublemma}
\begin{proof}
1) For the proof of~\eqref{equ:torMeridian_ex_factor_shorter} it suffices to show that
\begin{equation}\label{equ:torHMeridian_torHolomId_P}
\torHMeridian = \gen{\torHolomId,\Pgrp}.
\end{equation}

Indeed, the inclusion $\gen{\torHolomId,\Pgrp} \subset \torHMeridian$ is evident.

Conversely, let $(a,b)\in\Torus$ and $A=\amatr{p}{q}{r}{s}$ be such that $\tShiftZW{a}{b}\circ\tLinDif{A}\in\torHMeridian$.
Since $\tShiftZW{a}{b}\circ\tLinDif{A}(z,w)=(a z^p w^q, b z^r w^s)$, it follows that the second coordinate function $b z^r w^s$ should not depend on $z$.
Therefore $r=0$.
Moreover, then $w \mapsto b w^s$ must be a diffeomorphism of $\Circle$, and therefore $s=\pm1$.
Thus $A = \amatr{p}{q}{0}{s}$ and since $ps = |A| = \pm1$ we obtain that $p=\pm1$ as well.
Hence
\[
    \amatr{(-1)^u}{q}{0}{(-1)^v} = \amatr{1}{0}{0}{(-1)^v} \amatr{1}{q}{0}{1} \amatr{(-1)^u}{0}{0}{1} = (-E\MRefl)^v \MTau^q \MRefl^u
\]
for some $u,v\in\{0,1\}$.
Therefore $\tLinDif{A} = (\klnYHomeo\torMeridRefl)^v \torMeridTwist^q \torMeridRefl^u$, and thus $\tShiftZW{a}{b}\circ\tLinDif{A} \in \gen{\torHolomId,\Pgrp}$.
This proves~\eqref{equ:torHMeridian_torHolomId_P}.

In particular, we see that $\torMerHolom = \torHolom \cap \TMerLPDiffIs$ and $\torParHolom = \torHolom \cap j(\CDiffPl)$ which gives the corresponding exact factoring~\eqref{equ:torMeridian_ex_factor_shorter}.

2) Now let us prove~\eqref{equ:torMeridian_ex_factor_long}.
From Lemma~\ref{lm:TMerFolDiff:3x3} we get the following semidirect products:
\begin{align*}
    \TMerFolDiff =
        \overbrace{\TMerLPDiffIs\rtimes\jcoordHom(\CDiffPl)}^{\TMerFolDiffIs}
        \rtimes \Pgrp.
\end{align*}

Moreover, by Lemma~\ref{lm:diffpl_circle}, $\CDiffPl=\CDiffEPl\btimes\SO(2)$.

Since $j(\SO(2)) = \torParHolom$, we see that $j(\CDiffPl)=j(\CDiffEPl)\btimes\torParHolom$.

Let us show that $\TMerLPDiffIs = \TeMerLPDiffIs \btimes \torMerHolom$.
Let $\tordif\in\TMerLPDiffIs$, so it preserves each meridian and is isotopic to $\id_{\Torus}$.
Hence it also preserves orientations of meridians.
In particular, $\tordif(e) = (a,1)\in\Circle\times\{1\}$, and there exists a unique rotation $\tShiftZW{a}{1} = \tShiftX{\tordif(e)}$ which sends $e$ to the point $\tordif(e)$.
This gives a well defined retraction $\mcoordProj\colon\TMerLPDiffIs\to\torMerHolom$, $\mcoordProj(\tordif) = \tShiftX{\tordif(e)}$.
It is evident that $\mcoordProj$ takes constant values on left cosets $\TMerLPDiffIs/\TeMerLPDiffIs$, whence $\TMerLPDiffIs = \TeMerLPDiffIs \btimes \torMerHolom$.

It remains to prove contractibility of $\TeMerLPDiffIs$.
Consider the following infinite cyclic covering map
\begin{equation}\label{equ:covering:RxC_T2}
    \cycliccover\colon\RxC\to\Torus,
    \qquad
    \cycliccover(s,w) = (e^{2\pi i s}, w).
\end{equation}
Evidently, its group $\bZ$ of covering translations is generated by
\[
    \covShift\colon\RxC\to\RxC,
    \qquad
    \covShift(t,w) = (t+1,w).
\]
Note that every $\tordif\in\TMerLPDiffIs$ lifts to some (not unique) diffeomorphism $\cyldif\colon\RxC\to\RxC$ which preserves each line $\bR\times\{w\}$, $w\in\Circle$, and satisfies $\cycliccover \circ \cyldif = \tordif\circ \cycliccover$.
% However such a diffeomorphism $\cyldif$ is not unique.

\begin{aclaim}\label{clm:lift_commutes_with_alpha_shift}
Let $\tordif\in\TMerLPDiffIs$ and $\cyldif\colon\RxC\to\RxC$ be any lifting of $\tordif$.
Then $\cyldif\circ\covShift=\covShift\circ\cyldif$.
\end{aclaim}
\begin{proof}
Let $x=(t,w)\in\RxC$, so $\cycliccover^{-1}(\cycliccover(x)) = (\bZ+t)\times\{w\}$.
Then $\cyldif(x) = (t+u,w)$ for some $u\in\bR$.
Since $\cycliccover\circ\cyldif=\tordif\circ \cycliccover$, it follows that
\[
    \cyldif((\bZ+t)\times\{w\}) = (\bZ+t+u)\times\{w\}.
\]
As $\restr{\cyldif}{\bR\times\{w\}}$ is a self-diffeomorphism of $\bR\times\{w\}$ and $\cyldif(t,w) = (t+u,w)$, it follows that $\cyldif$ must preserve the orders of $(\bZ+t)\times\{w\}$ and $(\bZ+t+u)\times\{w\}$, i.e.\ $\cyldif(n+t,w) = (n+t+u,w)$ for all $n\in\bZ$.
The latter identity implies that
\[
    \cyldif\circ\covShift(t,w) = \cyldif(t+1,w) = (t+1+u,w) = \covShift(t+u,w) = \covShift\circ\cyldif(t,w).
    \qedhere
\]
\end{proof}

\begin{aclaim}\label{clm:folstabis_of_e:contractible}
The group $\TeMerLPDiffIs$ is contractible.
\end{aclaim}
\begin{proof}
Let $\tordif\in\TeMerLPDiffIs$.
Since $\tordif$ is also isotopic to $\id_{\Torus}$, it lifts to a \emph{unique} diffeomorphism $\cyldif\colon\RxC\to\RxC$ which leaves invariant the lines $\bR\times\{w\}$, $w\in\Circle$, preserves their orientation, commutes with $\covShift$, and satisfies $\cyldif(0,1) = (0,1)$.

In particular, $\cyldif(s,w) = (\delta(s,w), w)$ for some $\Cinfty$ function $\delta\colon\RxC\to\bR$ such that $\delta(0,1) = 0$.
One easily checks that the map
\begin{equation}\label{equ:contr:folstabis_ofunc_e}
    \tilde{H}\colon(\RxC)\times[0;1]\to\RxC,
    \qquad
    \tilde{H}(s,w,t) = \bigl( t\delta(s,w) + (1-t)s, w \bigr),
\end{equation}
is an isotopy between $\cyldif = \tilde{H}_1$ and $\id_{\RxC} = \tilde{H}_0$ such that
$\tilde{H}_t\circ\covShift=\covShift\circ\tilde{H}_t$ and $\tilde{H}_{t}(0,1)=(0,1)$ for all $t\in[0;1]$.
Hence it induces an isotopy $H^{\tordif}\colon\Torus\times[0;1]\to\Torus$ between $\tordif = H^{\tordif}_1$ and $\id_{\Torus} = H^{\tordif}_0$ fixed at $e$.
That isotopy leaves invariant each meridian $\Circle\times\{w\}$, $w\in\Circle$, and therefore $H^{\tordif}_t\in\TeMerLPDiffIs$ for all $t\in[0;1]$.

We leave for the reader the verification that the map 
\[
    \TeMerLPDiffIs\times[0;1]\to\TeMerLPDiffIs, 
    \qquad 
    (\tordif,t) \mapsto H^{\tordif}_t,
\]
is a contraction of $\TeMerLPDiffIs$ into a point $\id_{\Torus}$.
\end{proof}

Since $j(\CDiffEPl)$ is also contractible by Lemma~\ref{lm:diffpl_circle}, the inclusions of the factors of~\eqref{equ:torMeridian_ex_factor_shorter} into the corresponding factors of~\eqref{equ:torMeridian_ex_factor_long} are homotopy equivalences.
Therefore by Lemma~\ref{lm:ex_factor_inclusions} the inclusion $\torHMeridian \subset \TMerFolDiff$ is a homotopy equivalence as well.
This proves Lemma~\ref{lm:torHMeridian_torMeridian_homot_eq}.
\end{proof}

\subsection{Diffeomorphisms fixing pointwise some collection of meridians}
\label{sect:diff-T2-fixed-on-meridians}

Let $\CYSubs[1],\ldots,\CYSubs[\ccnt]$ be a finite family of pairwise disjoint subsets each of which is either a point or a closed segment.
Denote $\CYSubs = \CYSubs[1]\cup\cdots\cup\CYSubs[\ccnt]$ and $\oclset = \Circle\times\CYSubs \subset \Torus$.
Note that the complement $\Circle\setminus\Yman$ is then a disjoint union of open intervals, and $\Torus\setminus\oclset$ is a disjoint union of open cylinders.

Let $\TCYMerFol=\TMerFolDiff\cap\diff{\Torus,\Circle\times\Yman}$ be the subgroup of $\TMerFolDiff$ consisting of diffeomorphisms fixed on $\oclset$.

Similarly to the above notations let $\TCYMerFolIs$, resp.\ $\TCYMerLP$, be the subgroup of $\TCYMerFol$ consisting of diffeomorphisms \emph{isotopic to the identity}, resp.\ \emph{preserving each meridian}.
Put 
\[\TCYMerLPIs = \TCYMerFolIs \cap \TCYMerLP.\]
We will now define certain elements $\ttwist, \yrot_{1},\ldots,\yrot_{\ccnt-1},\in\TCYMerFol$.

a) Let $\CTSubs \subset \Circle \setminus\CYSubs$ be some closed segment in the complement to $\CYSubs$.
Fix a Dehn twist $\ttwist\in\TCYMerFol$ along a meridian, which preserves each meridian and is supported in $\Circle\times\CTSubs$.
Replacing $\ttwist$ with $\ttwist^{-1}$ one can assume that $\homol(\ttwist)=\homol(\torMeridTwist)=\amatr{1}{1}{0}{1}$.

b) Let $\tordif\in\TCYMerLPIs$.
Then there exists a unique lifting $\cyldif\in\diff{\RxC}$ of $\tordif$ fixed on the last component $\bR\times\Yman_{\ccnt}$.
Since $\tordif$ is fixed on $\Circle\times\Yman_i$, $\cyldif$ must coincide with $\covShift^{n_i}$ on $\bR\times\Yman_i$ for some $n_i\in\bZ$.
In other words, $\cyldif(s,w) = (s+n_i,w)$ for all $(s,w)\in\bR\times\Yman_i$, $i=1,\ldots,\ccnt$.
Note also that $n_{\ccnt}=0$ since by assumption $\cyldif$ is fixed on $\bR\times\Yman_{\ccnt}$.

One easily check that the map
\begin{equation}\label{equ:thomo}
    \thomo\colon\TCYMerLPIs \to \bZ^{\ccnt-1},
    \qquad
    \thomo(\tordif) = (n_1,\ldots,n_{\ccnt-1}),
\end{equation}
is a homomorphism of groups.

\begin{subdefinition}
Let $\Kman\subset\Circle$ be subset, $\eps>0$, and $\Uman_{\eps}(\Kman)$ be a closed $\eps$-neighborhood of $\Kman$.
A $\Cinfty$ function $\mu\colon\Circle\to[0;1]$ will be called a \term{$(\Kman,\eps)$-bump function}, if $\mu=1$ on $\Kman$, and $\mu=0$ on some neighborhood of $\Circle\setminus\Uman_{\eps}(\Kman)$.
\end{subdefinition}

Fix sufficiently small $\eps>0$ such that $\eps$-neighborhoods 
\[
    \Uman_{\eps}(\CYSubs[1]),\ldots\Uman_{\eps}(\CYSubs[\ccnt]), \Uman_{\eps}(\CTSubs)
\]
are pairwise disjoint.
Further, for each $i=1,\ldots,\ccnt-1$ choose some $(\CYSubs[i],\eps)$-bump function, and define the
\begin{equation}\label{equ:yrot_i}
    \yrot_i\colon\Torus\to\Torus,
    \qquad
    \yrot_i(z,w) = (z e^{2\pi i \mu_i(w)}, w).
\end{equation}
One easily checks that $\yrot_i$ is a diffeomorphism belonging to $\TCYMerLPIs$ and such that $\thomo(\yrot_{i}) = (0,\ldots,1,\ldots,0)$, where $1$ stands at position $i$.
Geometrically, $\yrot_{i}$ independently makes a full rotation of $\Circle\times\Yman_i$ along meridians.
The assumption on disjoint $\eps$-neighborhoods implies that $\yrot_{1},\ldots,\yrot_{\ccnt-1},\ttwist$ pairwise commute.

Denote by $\GYrot = \gen{\yrot_{1},\ldots,\yrot_{\ccnt-1}} \cong \bZ^{\ccnt-1}$ the group generated by all $\yrot_{i}$.
Then $\thomo$ isomorphically maps $\GYrot$ onto $\bZ^{\ccnt-1}$, whence we have the following semidirect product decomposition $\TCYMerLPIs = \ker(\thomo)\rtimes\GYrot$.
Note that $\ker(\thomo)$ consists of diffeomorphisms $\tordif\in\TCYMerLPIs$ having a lifting $\cyldif\in\diff{\RxC}$ fixed on $\bR\times\Yman$.

\begin{sublemma}\label{lm:TXMerLPDiff}
The following exact factoring holds:
\begin{align*}
\TCYMerFol &=
\Bigl( \
    \underbrace{
        \overbrace{
            \ker(\thomo) \rtimes
            \underbrace{\gen{\yrot_{1},\ldots,\yrot_{\ccnt-1}}}_{\GYrot}
        }^{\TCYMerLPIs} \ \rtimes \ \gen{\ttwist}
    }_{\TCYMerLP}
\ \Bigr)
    \ \rtimes \ j(\diff{\Circle,\Yman}),
\end{align*}
Moreover, $\ker(\thomo)$ is contractible and, by Lemma~\ref{lm:diffpl_circle}, $\CDiffY$ consists of one or two contractible components.
\end{sublemma}
\begin{proof}
1) Recall that we have an epimorphism $\scoordHom\colon\TMerFolDiff\to\CDiff$ associating to each $\tordif=(\zcoord,\wcoord)\in\TMerFolDiff$ its second coordinate function $\wcoord$ regarded as a diffeomorphism of $\Circle$.
Note that for each $\phi\in\CDiffY$, the diffeomorphism $\jcoordHom(\phi)(z,w) = (z,\phi(w))$ is fixed on $\Circle\times\CYSubs$.
Hence $\scoordHom(\TCYMerFol)=\CDiffY$.
Moreover, $\TCYMerLP$ is the kernel of $\restr{\scoordHom}{\TCYMerFol}$, whence $\TCYMerFol = \TCYMerLP \rtimes \jcoordHom(\CDiffY)$.

2) Moreover, by Lemma~\ref{lm:TMerFolDiff:3x3}, $\homol(\TMerFolDiff) = \homol\bigl(\gen{\torMeridTwist, \torMeridRefl, \klnYHomeo}\bigr)$.
But $\torMeridRefl$ and $\klnYHomeo$ interchange meridians, one easily checks that $\homol(\TCYMerLP) \subset \homol\bigl(\gen{\torMeridTwist}\bigr)$.
On the other hand, $\homol(\ttwist)=\homol(\torMeridTwist)$, whence $\homol$ isomorphically maps $\gen{\ttwist}$ onto $\homol\bigl(\gen{\torMeridTwist}\bigr)$, we obtain the semidirect product decomposition 
\[\TCYMerLP = \TCYMerLPIs\rtimes\gen{\ttwist}.\]

3) We also already shown that $\TCYMerLPIs = \ker(\thomo)\rtimes\GYrot$.

4) It remains to prove that \emph{$\ker(\thomo)$ is contractible}.
Let $\tordif\in\ker(\thomo)$ and $\cyldif$ be the unique lifting of $\tordif$ fixed on $\bR\times\Yman$.
But then the isotopy $\tilde{H}$ of $\RxC$ between $\cyldif$ and $\id_{\RxC}$ by the same formula~\eqref{equ:contr:folstabis_ofunc_e} commutes with $\covShift$ and is also fixed on $\bR\times\Yman$.
Hence it induces an isotopy $H^{\tordif}\colon\Torus\times[0;1]\to\Torus$ of $\tordif$ and $\id_{\Torus}$ fixed on $\oclset=\Circle\times\Yman$ and also preserving meridians.
Again, one easily checks that the mapping $\ker(\thomo)\times[0;1]\to\ker(\thomo)$, $(\tordif,t) \mapsto H^{\tordif}_t$, is a contraction of $\ker(\thomo)$ into a point $\id_{\Torus}$.
\end{proof}

\subsection{Stabilizer of locally trivial fibrations $\Torus\to\Circle$}
\label{sect:stabilizer-of-T2-S1-fibration}
Let $\ofunc\colon\Torus\to\Circle$ be a smooth map without critical points, so it is a submersion, and thus a locally trivial fibration, whose fiber is a disjoint union of finitely many, say $\kdg\geq1$, circles.
Since all such fibrations are smoothly equivalent, one can assume that $\ofunc(z,w) = w^{\kdg}$.
Our aim is to describe the homotopy type of the stabilizer $\stab{\ofunc}$.

Note that every contours of $\ofunc$ are meridians.
Since each $\tordif\in\ofStab$ preserves level sets of $\ofunc$, it must send meridians to meridians.
In particular, $\ofStab \subset \TMerFolDiff$.

For $\kdg\geq1$ put $\unityRoot[\kdg] = e^{2\pi i /\kdg}$ and define the following diffeomorphism $\torShiftLongitK\in\torHolomId$:
\[
    \torShiftLongitK[\kdg](z,w) := \tShiftZW{1}{\unityRoot[\kdg]}(z,w) = (z, \unityRoot[\kdg]w).
\]
Denote $\SMerFolDiff = \ofStab\cap\torHolom$.
\begin{sublemma}\label{lm:ofstab_ex_factor}
The groups $\ofStab$ and $\SMerFolDiff$ factor exactly into the following subgroups:
\begin{align}
    \label{equ:ofstab_ex_factor_long}
    \ofStab \ &= \
        \overbrace{
            \underbrace{
                \TeMerLPDiffIs \ \btimes \ \torMerHolom
            }_{\TMerLPDiffIs \,=\, \ofStabId} \ \rtimes \
                \gen{\torShiftLongitK[\kdg]}
        }^{\ofStabIs} \
     \ \rtimes \
        \gen{\torMeridTwist, \torMeridRefl}.
          \\
     \label{equ:ofstab_ex_factor_shorter}
    \SMerFolDiff \ &= \
        \bigl(\{e\} \times \torMerHolom \ \times \
        \gen{\torShiftLongitK[\kdg]}\bigr) \ \rtimes \ \gen{\torMeridTwist, \torMeridRefl}.
\end{align}
Since $\TeMerLPDiffIs$ is contractible, the inclusion $\SMerFolDiff \subset \ofStab$ is a homotopy equivalence.
\end{sublemma}
\begin{proof}
First note that $\homol(\ofStab) = \homol(\gen{\torMeridTwist, \torMeridRefl})$.
Indeed, consider the induced homomorphism on first homologies:
\[
    \ofunc_1\colon H_1(\Torus,\bZ) = \bZ^2
        \xrightarrow{~(a,b) \ \mapsto \ \kdg b~}
    \bZ = H_1(\Circle,\bZ),
\]
so it is given by the $1\times 2$ matrix $(0\ \kdg)$.

Let $\tordif\in\ofStab$ and let $A = \amatr{p}{q}{r}{s}=\homol(\tordif)\in\GLZ{2}$ be the matrix of the automorphism of $H_1(\Torus,\bZ)$ induced by $\tordif$.
Since $\ofunc\circ\tordif=\ofunc$, we have that $(\ofunc\circ\tordif)_1 = \ofunc_1$, i.e.\
\[
    (0\ \kdg) \amatr{p}{q}{r}{s} = (0\ \kdg)
    \ \Longrightarrow \
    (\kdg r\ \kdg s) = (0\ \kdg).
\]
Therefore $r=0$, $s=1$, and therefore $\amatr{\pm1}{q}{0}{1} \in \homol(\gen{\torMeridTwist, \torMeridRefl})$.

Since $\homol$ is injective on $\gen{\torMeridTwist, \torMeridRefl}$, one can regard it as a retraction onto $\gen{\torMeridTwist, \torMeridRefl}$, whence $\ofStab = \ofStabIs \rtimes \gen{\torMeridTwist, \torMeridRefl}$.

Further, denote $\olev{j} = \Circle\times\{\unityRoot[\kdg]^{j}\}$, $j=0,\ldots,\kdg-1$, so $\ofunc^{-1}(1) = \mathop{\sqcup}\limits_{j=0}^{\kdg-1}\olev{j}$.
Since $\tordif(\ofunc^{-1}(1))=\ofunc^{-1}(1)$, it must cyclically shifts the circles $\olev{j}$, and this gives a homomorphism $\tsigma\colon\ofStabIs\to\bZ_{\kdg}$ associating to $\tordif$ that cyclic permutation.
Since it isomorphically maps $\gen{\torShiftLongitK[\kdg]}$ onto $\bZ_{\kdg}$, we see that $\ofStabIs = \ker(\tsigma)\rtimes\gen{\torShiftLongitK[\kdg]}$.

Finally note that $\ker(\tsigma)$ consists of diffeomorphisms isotopic to $\id_{\Torus}$ and preserving each meridian, i.e.\ it coincides with $\TMerLPDiffIs$, which in turns factors exactly into subgroups $\TeMerLPDiffIs \btimes \torMerHolom$, see Lemma~\ref{lm:torHMeridian_torMeridian_homot_eq}.
This proves exact factoring~\eqref{equ:ofstab_ex_factor_long}.

Exact factoring~\eqref{equ:ofstab_ex_factor_shorter} is straightforward, while the contractibility of $\TeMerLPDiffIs$ is proved in Claim~\ref{clm:folstabis_of_e:contractible}.
\end{proof}

\begin{sublemma}\label{lm:ofstab_ex_factor:rel}
Let $\CYSubs[1],\ldots,\CYSubs[\ccnt]$ be a finite family of pairwise disjoint subsets each of which is either a point or a closed segment,
Denote $\CYSubs = \CYSubs[1]\cup\cdots\cup\CYSubs[\ccnt]$.
Then
\[
    \stab{\ofunc,\Circle\times\CYSubs} = \TCYMerLP.
\]
\end{sublemma}
\begin{proof}
Since the meridians are contours of $\ofunc$, we have the inclusion 
\[\TCYMerLP\subset\stab{\ofunc,\Circle\times\CYSubs}.\]

Conversely, let $\tordif=(\zcoord,\wcoord)\in\stab{\ofunc,\Circle\times\CYSubs}$.
Then $\wcoord$ cyclically interchanges the elements $1,\unityRoot[\kdg],\unityRoot[\kdg]^{2},\ldots,\unityRoot[\kdg]^{\kdg-1}$, and also fixes the points from $\CYSubs$.
Hence $\wcoord = \id_{\Circle}$, and therefore $\tordif\in\TCYMerLP$.
\end{proof}

\section{Locally trivial fibration $\nfunc\colon\KleinBottle\to\Circle$}\label{sect:fibration-K-S1}

In this section we will present counterparts of results from Section~\ref{sect:fibration-T2-S1} for diffeomorphisms of the Klein bottle $\KleinBottle$.
Recall that we have an inclusion $\dlift\colon\klnDiff\to\torDiff$ identifying $\klnDiff$ with the subgroup $\centralizerpl{\inv}$ of $\torDiff$ element-wise commuting with $\inv$.
Therefore, it will be convenient to denote
\[
    \klnADiff := \dlift(\klnDiff),
\]
and let $\klnADiffId = \dlift(\klnDiffId)$ be the identity path component of $\klnADiff$.

\subsection{Diffeomorphisms of Klein bottle}
\label{subsect:diff_kln}
First let us describe the intersection:
\[
    \klnHolom := \torHolom \cap \klnADiff
\]
consisting of elements of the holomorph $\torHolom$ commuting with $\inv$.

First recall that we defined above the following elements $\klnMerTwist,\klnYHomeo\in\torHolom$:
\begin{align*}
\klnMerTwist(z,w)  &= \tShiftZW{-1}{1}(z,w) = (-z, w), &
\klnYHomeo(z,w)    &= \tLinDif{-E}(z,w) = (\bar{z}, \bar{w}).
\end{align*}
Evidently they commute with $\inv$ and therefore induces some ``real'' diffeomorphisms $\klnMerTwist'$ and $\klnYHomeo'$ of $\KleinBottle$.

\begin{subremark}\label{rem:y-diffeo}\rm
Note that $\klnMerTwist'$ is a \term{Dehn twist of $\KleinBottle$ along its meridian}, while $\klnYHomeo'$ it an \term{$Y$-homeomorphism} defined in~\cite[Section~2]{Lickorish:MPCPS:1963}.
It is worth mentioning that $\klnYHomeo$
\begin{enumerate}[label={\rm\arabic*)}, leftmargin=*]
\item leaves invariant both ``antipodal'' meridians $\Circle\times\{\pm1\}$ and reverses their orientations;
\item and exchanges another pair of ``antipodal'' meridians $\Circle\times\{\pm i\}$ in the same way as $\inv$, i.e.\ $\restr{\klnYHomeo}{\Circle\times\{\pm i\}} = \restr{\inv}{\Circle\times\{\pm i\}}$.
\end{enumerate}
Hence $\klnYHomeo'$ preserves the meridian $\doublecover(\Circle\times\{\pm1\})$ and reverses its orientation, and is also fixed on another meridian $\doublecover(\Circle\times\{\pm i\})$.
\end{subremark}

One easily checks that for each $b\in\Circle$ the following identities hold:
\begin{align*}
    &[\tShiftZW{1}{b},\klnMerTwist] =
    [\klnYHomeo,\klnMerTwist] =
    \klnYHomeo^2 = \klnMerTwist^2 = 1, &
    &\klnYHomeo\tShiftZW{1}{b}\klnYHomeo =
    \tShiftZW{1}{\bar{b}}=\tShiftZW{1}{b}^{-1}, \ (b\in\Circle).
\end{align*}

\begin{sublemma}\label{lm:klnHolom_generators}
    $\klnHolom = \gen{\klnMerTwist,\torParHolom,\klnYHomeo}
    = \bigl(\gen{\klnMerTwist} \times \torParHolom\bigr) \rtimes \gen{\klnYHomeo}$.
\end{sublemma}
\begin{proof}
Suppose $\tShiftZW{a}{b}\circ\tLinDif{A}\in\klnHolom$ for some $a,b\in\Circle$ and $A=\amatr{p}{q}{r}{s}\in\GLZ{2}$, i.e.\ it commutes with $\inv$.
Moreover, since $\klnHolom \subset \centralizerpl{\inv}$ consists of orientation preserving diffeomorphism of $\Torus$ , we should have that $|A|=1$.
Note that
\begin{align*}
    \tShiftZW{a}{b}\circ\tLinDif{A}\circ\inv(z,w)
        &= \tShiftZW{a}{b}\circ\tLinDif{A}(\bar{z},-w)
        = (a\bar{z}^p(-w)^q, b\bar{z}^r (-w)^s), \\
    \inv\circ\tShiftZW{a}{b}\circ\tLinDif{A}(z,w)
        &= \inv(a z^p w^q, b z^r w^s)
        = (\bar{a}\bar{z}^p\bar{w}^q, - b z^r w^s).
\end{align*}
Comparing the right hand sides of these identities we get that
\begin{align*}
 (-1)^q a w^q = a^{-1} w^{-q} & \quad \Longrightarrow \quad a^2 w^{2q} = (-1)^{q}, \\
 (-1)^s z^{-r} = - z^r        & \quad \Longrightarrow \quad z^{2r} = (-1)^{s+1},
\end{align*}
for all $z,w\in\Torus$.
This is possible only if and only if $q=r=0$, $s$ is odd, and $a=\pm1$.

Therefore $A=\amatr{p}{0}{0}{s}$.
Since we assume that $|A|=1$, it follows that $p=s=\pm 1$, i.e.\ $A=\pm E$.
Whence $\tLinDif{A}$ is either $\id_{\Torus} = \tLinDif{E}$ or $\klnYHomeo = \tLinDif{-E}$, while $\tShiftZW{a}{b}$ is either $\tShiftZW{1}{b}$ or $\tShiftZW{-1}{b} = \klnMerTwist\tShiftZW{1}{b}$.
\end{proof}

\begin{subtheorem}[\rm\cite{Lickorish:MPCPS:1963, EarleEells:JGD:1969, Gramain:ASENS:1973}]
\label{th:diffKln_hom_type}
The inclusion $\dlift^{-1}\colon\klnHolom \monoArrow \klnDiff$ is a homotopy equivalence.
In particular, the inclusion $\dlift^{-1}\colon\torParHolom \monoArrow\klnDiffId$ is a homotopy equivalence as well, and
\[
    \pi_0\klnDiff \cong \pi_0 \klnHolom
        = \gen{\klnMerTwist,\klnYHomeo}
        = \bZ_{2} \oplus \bZ_{2}.
\]
\end{subtheorem}
\begin{proof}
The proof that inclusion $\dlift^{-1}\colon\torParHolom \monoArrow\klnDiffId$ is a homotopy equivalence is given in~\cite[\S11(D)]{EarleEells:JGD:1969} and \cite[\S1.3]{Gramain:ASENS:1973}.
Moreover, by~\cite[Lemma~5]{Lickorish:MPCPS:1963}, $\pi_0\diff{\KleinBottle}$ consists of exactly $4$ isotopy classes of $\id_{\KleinBottle}$, $\klnMerTwist$, $\klnYHomeo$, and $\klnMerTwist\klnYHomeo$.
\end{proof}

Let us mention the following useful lemma which agrees with the observation from Theorem~\ref{th:diffKln_hom_type}.
\begin{sublemma}\label{lm:homol_klnDiff}
$\homol(\klnADiff) = \homol(\gen{\klnYHomeo}) = \{ \pm E \}$.
\end{sublemma}
\begin{proof}
Let $\tordif\in\klnADiff$ and $A = \amatr{p}{q}{r}{s} = \homol(\tordif)$.
Since $\tordif$ commutes with $\inv$, the matrix $A$ must commute with $J = \homol(\inv) = \amatr{-1}{0}{0}{1}$.
Note that $J^{-1}AJ = \amatr{-1}{0}{0}{1}\amatr{p}{q}{r}{s} \amatr{-1}{0}{0}{1} = \amatr{p}{-q}{-r}{s}$.
Hence $A = J^{-1} A J$ iff $q=r=0$.
Since, in addition $|A| = ps = 1$, we obtain that $A = \pm E$.

On the other hand, $\homol(\klnYHomeo)=-E$, whence $\homol(\klnADiff) = \{ \pm E \}$.
\end{proof}

\subsection{Diffeomorphisms preserving foliation by meridians and commuting with $\inv$}
\label{sect:klein:diffs-pres-meridians}
Let $\KMerFolDiff = \TMerFolDiff \cap \klnADiff$ be the group of diffeomorphisms of $\Torus$ sending meridians to meridians and commuting with $\inv$.

By Lemma~\ref{lm:klnHolom_generators}, $\klnHolom := \torHolom \cap \klnADiff = \gen{\klnMerTwist,\torParHolom,\klnYHomeo}$.
It is also easy to see that $\klnMerTwist, \klnYHomeo$ and $\tShiftZW{1}{b}$, $b\in\Circle$, send meridians to meridians, whence $\klnHolom \subset \KMerFolDiff$.

In Lemma~\ref{lm:kleinHMeridian_torMeridian_homot_eq} below we describe subgroups of $\KMerFolDiff$ and their intersections with $\klnHolom$ similarly to~Lemma~\ref{lm:torHMeridian_torMeridian_homot_eq}.

1) Recall that we have the homomorphism $\scoordHom\colon\TMerFolDiff\to\CDiff$, associating to each $\tordif\in\TMerFolDiff$ its second coordinate function which does not depend on $z$ and can be regarded as a diffeomorphism of $\Circle$.
Thus if $\tordif(z,w) = (\zcoord(z,w),\wcoord(w))$, then $\scoordHom(\tordif)=\wcoord$.

Suppose $\tordif\in\KMerFolDiff$, i.e.\ it commutes with $\inv$.
Since 
\begin{align*}
    \tordif\circ\inv(z,w) &= (\zcoord(\bar{z},-w),\wcoord(-w)), \\
    \inv\circ\tordif(z,w) &= (\overline{\zcoord(z,w)},-\wcoord(w)),
\end{align*}
we see that $\wcoord(-w)=-\wcoord(w)$, i.e.\ $\wcoord \in \CDiffOdd$ is odd.
In other words, $\scoordHom(\KMerFolDiff) \subset \CDiffOdd$.

Note that for every $\phi\in\CDiffOdd$, the diffeomorphism $\jcoordHom(\phi)(z,w) = (z,\phi(w))$ commutes with $\inv$, whence $\scoordHom(\KMerFolDiff) = \CDiffOdd$.

Denote by $\KMerLPDiff = \ker(\scoordHom)$ the kernel of the induced epimorphism $\scoordHom\colon\KMerFolDiff \to \CDiffOdd$.
It consists of diffeomorphisms preserving each meridian.
Then we get a semidirect product $\KMerFolDiff = \KMerLPDiff\rtimes\jcoordHom(\CDiffOdd)$.

2) Moreover, there is another homomorphism $\homol\colon\KMerFolDiff\to\GLZ{2}$ associating to each $\tordif\in\KMerFolDiff$ the corresponding automorphism of the homology group $H_1(\Torus,\bZ)$ induces by $\tordif$.
Let also 
\[\KMerFolDiffIs = \KMerFolDiff\cap\ker(\homol)=\KMerFolDiff\cap\torDiffId\]
be its kernel, so it consists of diffeomorphisms from $\KMerFolDiff$ isotopic to $\id_{\Torus}$, see Theorem~\ref{th:difft2_hom_type}.

3) Finally, denote $\KMerLPDiffIs = \KMerFolDiffIs \cap \KMerLPDiff$.
\begin{sublemma}\label{lm:KMerLPDiffIs:3x3}
We have the following $3\times3$-diagram in which all rows and columns are short exact sequences:
\begin{equation}
\begin{aligned}\label{equ:kln:3x3}
\xymatrix@C=5em{
    \KMerLPDiffIs  \ar@{^(->}[r] \ar@{=}[d] &
    \KMerFolDiffIs \ar@{->>}[r]  \ar@{^(->}[d] &
    \CDiffPlOdd \ar@{^(->}[d] \ar@/^2ex/[l]^-{\jcoordHom}
    \\
    \KMerLPDiff \ar@{^(->}[r]               \ar@{->>}[d] &
    \KMerFolDiff \ar@{->>}[r]^-{\scoordHom} \ar@{->>}[d]^-{\homol} &
    \CDiffOdd \ar@{->>}[d]
    \ar@/^2ex/[l]^-{\jcoordHom}
    \\
    \{\id\} \ar@{^(->}[r]
    &
    \{\pm E\}
       \ar@{=}[r]^-{-E \ \mapsto \ \conj }
       &
    \gen{\conj}
}
\end{aligned}
\end{equation}
\end{sublemma}
\begin{proof}
The middle horizontal row of~\eqref{equ:kln:3x3} is exact by the construction.

Since $\klnYHomeo\in\KMerFolDiff$ and $\homol(\klnADiff) = \homol(\gen{\klnYHomeo})=\{\pm E\}$ by Lemma~\ref{lm:homol_klnDiff}, we see that $\homol(\KMerFolDiff)=\{\pm E\}$ as well.
This proves exactness of the middle vertical row of~\eqref{equ:kln:3x3}.

Also note that $\klnYHomeo(z,w)=(\bar{z},\bar{w}) = (\bar{z},\conj(w))$, i.e.\  $\scoordHom(\klnYHomeo) = \conj$, which implies commutativity of all the Diagram~\eqref{equ:kln:3x3}.
\end{proof}

To formulate the principal statement on the group $\KMerFolDiff$ we need to introduce one more subgroup $\KMerLPDiffCommList$.

Let $\cycliccover\colon\RxC\to\Torus$, $\cycliccover(s,w) = (e^{2\pi i s}, w)$, be the infinite cyclic covering map~\eqref{equ:covering:RxC_T2}.
Then the composition $\doublecover\circ \cycliccover \colon \RxC\xrightarrow{\cycliccover} \Torus \xrightarrow{p} \KleinBottle$ is the covering map of the Klein bottle $\KleinBottle$ which ``unwinds'' its meridians.
Let also $\covShift\colon\RxC\to\RxC$, $\covShift(s,w) = (s+1,w)$, be the diffeomorphism generating the group $\bZ$ of covering translations.
Define another diffeomorphism
\begin{equation}\label{equ:covInv_formula}
    \covInv\colon\RxC\to\RxC,
    \qquad
    \covInv(s,w) = (-s,-w),
\end{equation}
being a lifting of $\inv$, i.e.\ $\cycliccover\circ\covInv = \inv\circ \cycliccover$.
One easily checks that $\covInv^2=\id_{\RxC}$ and $\covInv\circ\covShift\circ\covInv = \covShift^{-1}$, whence $\langle \covShift,\covInv\rangle = \Dih(\bZ) = \bZ\rtimes\bZ_{2}$.
This group is a group of covering translations of $\doublecover\circ \cycliccover$.

Now let $\tordif\in\KMerLPDiffIs$ and $\cyldif\colon\RxC\to\RxC$ be some of liftings of $\tordif$.
Then both sets
\[
    \{\cyldif \covShift^{n}\covInv\}_{n\in\bZ} =
    \{\covShift^{n}\covInv\cyldif\}_{n\in\bZ}
\]
are the collections of all liftings of $\tordif$, where for simplicity we omitted symbol ``$\circ$'' of a composition of maps.
By Claim~\ref{clm:lift_commutes_with_alpha_shift}, $\cyldif$ commutes with $\covShift$.
However, in general, $\cyldif\covInv = \covShift^{n_{\cyldif}}\covInv\cyldif$ for some $n_{\cyldif}\in\bZ$ which depends on $\cyldif$.

For instance, consider the diffeomorphism $\klnMerTwist(z,w) = \tShiftZW{-1}{1}(z,w) = (-z,w)$ inducing a Dehn twist of Klein bottle along its meridian.
Then $\liftklnMeridTwist(s,w) = (s+\tfrac{1}{2}, w)$ is one of the liftings of $\klnMerTwist$ satisfying $\liftklnMeridTwist\covInv = \covShift\covInv\liftklnMeridTwist$:
\begin{align*}
    \liftklnMeridTwist\covInv(s,w) &= \liftklnMeridTwist(-s,-w) = (-s+\tfrac{1}{2}, -w),
    \\
    \covShift\covInv\liftklnMeridTwist(s,w)
        &= \covShift\covInv(s+\tfrac{1}{2},w)
         = \covShift(-s-\tfrac{1}{2}, -w)
         = (-s+\tfrac{1}{2}, -w).
\end{align*}

Denote by $\KMerLPDiffCommList$ the subgroup of $\KMerLPDiffIs$ consisting of diffeomorphisms admitting a lifting which commutes with $\covInv$.

\begin{sublemma}\label{lm:homo_lambda}
{\rm1)}~Let $\tordif\in\KMerLPDiffIs$ and $\cyldif\colon\RxC\to\RxC$ be its lifting satisfying $\cyldif \covInv = \covShift^{n} \covInv \cyldif$ for some $n\in\bZ$.
Then $\covShift \cyldif = \cyldif \covShift$ is also a lifting of $\tordif$ satisfying
\[
    (\cyldif \covShift) \covInv = \covShift^{n+2} \covInv (\cyldif \covShift)
\]

{\rm2)}~Conversely, let $\tordif\in\KMerLPDiffIs$ and $\cyldif,\cyldif'\colon\RxC\to\RxC$ be any two liftings of $\tordif$, so
\begin{align}\label{equ:cyldif_covInv}
    \cyldif \covInv &= \covShift^{n}  \covInv \cyldif, &
    \cyldif'\covInv &= \covShift^{n'} \covInv \cyldif'
\end{align}
for some $n,n'\in\bZ$.
Then $n = n' (\bmod\,2)$.

{\rm3)}~Let $\tordif,\tordif'\in\KMerLPDiffIs$, and $\cyldif,\cyldif'$ be some of their liftings, so
\begin{align}\label{equ:tordif_tordif_liftings}
 \tordif  \cycliccover &= \cycliccover \cyldif, &
 \tordif' \cycliccover &= \cycliccover \cyldif', &
 \cyldif  \covInv      &= \covShift^{n} \covInv\cyldif, &
 \cyldif' \covInv      &= \covShift^{n'}\covInv\cyldif',
\end{align}
for some $n,n'\in\bZ$.
Then $(\cyldif\cyldif')\covInv = \covShift^{n+n'} \covInv(\cyldif\cyldif')$.

{\rm4)}~Hence we have a well-defined homomorphism
\begin{align*}
    \lambda\colon\KMerLPDiffIs\to\bZ_{2},
    \qquad
    \lambda(\tordif) = n_{\cyldif} \bmod 2,
\end{align*}
where $\cyldif$ is any lifting of $\tordif$ and $\cyldif\covInv = \covShift^{n_{\cyldif}}\covInv\cyldif$.
Moreover, $\lambda$ isomorphically maps $\langle\klnMerTwist\rangle$ onto $\bZ_{2}$, and $\ker(\lambda) = \KMerLPDiffCommList$.
Therefore
\[\KMerLPDiffIs = \KMerLPDiffCommList \rtimes\gen{\klnMerTwist}.\]
\end{sublemma}
\begin{proof}
1) We have that
\[
    (\cyldif \covShift) \covInv =
    \cyldif \covInv \covShift^{-1} =
    \covShift^{n} \covInv \cyldif \covShift^{-1} =
    \covShift^{n} \covInv \cyldif \covShift^{-2} \covShift =
    \covShift^{n} \covInv \covShift^{-2}\cyldif  \covShift =
    \covShift^{n+2} \covInv (\cyldif \covShift).
\]

2) Since $\cyldif'$ and $\cyldif$ are liftings of the same $\tordif$, we have that $\cyldif' = \covShift^{a}\covInv^{b}\cyldif$ for some $a\in\bZ$ and $b\in\{0,1\}$.

Suppose $b=0$, so $\cyldif' = \covShift^{a}\cyldif$.
Then the identity $\covShift^{n'}\covInv\cyldif' = \cyldif'\covInv$ can be rewritten as follows:
\[ %\begin{equation}\label{equ:rel_between_liftings:b=0}
    \covShift^{n'}\covInv(\covShift^{a}\cyldif) =
    (\covShift^{a}\cyldif)\covInv =
    \covShift^{a}(\cyldif\covInv) \stackrel{\eqref{equ:cyldif_covInv}}{=}
    \covShift^{a} \covShift^{n} \covInv \cyldif.
\] %\end{equation}
Hence $\covShift^{n'}\covInv\covShift^{a}=\covShift^{n'-a}\covInv = \covShift^{a+n}\covInv$, and therefore $n'-n=2a$.

On the other hand, if $b=1$, then
\[ %\begin{equation}\label{equ:rel_between_liftings}
    \covShift^{n'}\covInv(\covShift^{a}\covInv\cyldif) =
    (\covShift^{a}\covInv\cyldif)\covInv =
    \covShift^{a}\covInv(\cyldif\covInv) \stackrel{\eqref{equ:cyldif_covInv}}{=}
    \covShift^{a}\covInv \covShift^{n} \covInv \cyldif,
\] %\end{equation}
which implies that $\covShift^{n'-a}\covInv = \covShift^{a-n}\covInv$, whence $n'+n=2a$, so $n = n' (\bmod\,2)$ as well.

3) Suppose that $\tordif,\tordif'\in\KMerLPDiffIs$ and $\cyldif,\cyldif'\in\diff{\RxC}$ satisfy~\eqref{equ:tordif_tordif_liftings}.
Then
\[
    \cyldif\cyldif'\covInv
        = \cyldif\covShift^{n'}\covInv\cyldif'
        = \covShift^{n'} \cyldif\covInv\cyldif'
        = \covShift^{n'} \covShift^{n}\covInv\cyldif\cyldif'
        = \covShift^{n+n'}\covInv\cyldif\cyldif'.
\]

Statement 4) follows from 1)-3).
\end{proof}

\begin{sublemma}\label{lm:ker_lambda_contractible}
$\KMerLPDiffCommList$ is contractible.
\end{sublemma}
\begin{proof}
Let $\tordif\in\KMerLPDiffIs$ and $\cyldif\in\diff{\RxC}$ be some of its liftings, i.e.\ $\cycliccover\circ \cyldif = \tordif\circ \cycliccover$.
Note that $\cyldif(s,w) = (\delta(s,w),w)$ for some $\Cinfty$ function $\delta\colon\RxC\to\bR$.
One easily checks that
\begin{itemize}[leftmargin=*]
\item commuting $\cyldif$ with $\covShift$ is equivalent to the assumption 
\[\delta(s+1,w) = \delta(s,w)+1;\]
\item while commuting $\cyldif$ with $\covInv$ is equivalent to the assumption 
\[\delta(-s,-w) = -\delta(s,w).\]
\end{itemize}

Now suppose $\tordif\in\KMerLPDiffCommList$, and let $\cyldif\in\diff{\RxC}$ be its unique lifting which commutes with $\covInv$.
As in Claim~\ref{clm:folstabis_of_e:contractible} define the following isotopy by the same formula as~\eqref{equ:contr:folstabis_ofunc_e}:
\begin{align*}
    &\tilde{H}\colon(\RxC)\times[0;1]\to\RxC, &
    &\tilde{H}(s,w,t) = \bigl( t\delta(s,w) + (1-t)s, w \bigr).
\end{align*}
One easily checks that then $\tilde{H}_t$ also commutes with $\covShift$ and $\covInv$, and therefore it induces an isotopy $H^{\tordif}\colon\Torus\times[0;1]\to\Torus$ between $\tordif = H^{\tordif}_1$ and $\id_{\Torus} = H^{\tordif}_0$ commuting with $\inv$.
That isotopy leaves invariant each meridian $\Circle\times\{w\}$, $w\in\Circle$, and therefore $H^{\tordif}_t\in\KMerLPDiffIs$ for all $t\in[0;1]$.

Again, we leave for the reader the verification that the following mapping $\KMerLPDiffCommList\times[0;1]\to\KMerLPDiffCommList$, $(\tordif,t) \mapsto H^{\tordif}_t$, is a contraction of $\KMerLPDiffCommList$ into a point $\id_{\Torus}$.
\end{proof}

As a consequence we get the following
\begin{sublemma}\label{lm:kleinHMeridian_torMeridian_homot_eq}
The groups $\KMerFolDiff$ and $\klnHolom$ factor exactly into the following subgroups:
\begin{align}
    \label{equ:kleinMeridian_ex_factor_long}
    \KMerFolDiff \ &= \
    % \Bigl( \
        \overbrace{
            \underbrace{
                \KMerLPDiffCommList \ \btimes \ \gen{\klnMerTwist}
            }_{\KMerLPDiffIs} \ \rtimes \
            \underbrace{
                \jcoordHom(\CDiffEPlOdd) \ \btimes \ \torParHolom
            }_{\jcoordHom(\CDiffPlOdd)}
        }^{\KMerFolDiffIs} \
     \ \rtimes \
        \gen{\klnYHomeo},
          \\
     \label{equ:kleinMeridian_ex_factor_shorter}
    \klnHolom  \ &= \
        \bigl(\{e\} \times \gen{\klnMerTwist}  \ \times \
        \{e\} \times \torParHolom\bigr) \ \rtimes \ \gen{\klnYHomeo}.
    %     \TeMerLPDiffIs \ \btimes \
    %     j(\CDiffEPl) \ \btimes \
    %     \torHMeridian.
\end{align}
Since the groups $\KMerLPDiffCommList$ and $\CDiffEPlOdd$ are contractible, the inclusion $\klnHolom \subset \KMerFolDiff$ is a homotopy equivalence.
\end{sublemma}
\begin{proof}
Existence of exact factorization~\eqref{equ:kleinMeridian_ex_factor_shorter} is proved in Lemma~\ref{lm:klnHolom_generators}.
Further, by Lemmas~\ref{lm:KMerLPDiffIs:3x3} and~\ref{lm:homo_lambda}, 
\[
\KMerFolDiff =
    \bigl(
        (\KMerLPDiffCommList \rtimes\gen{\klnMerTwist}) \rtimes \jcoordHom(\CDiffPlOdd)
    \bigr) \rtimes\gen{\klnYHomeo}.
\]

Moreover, by Lemma~\ref{lm:diffpl_circle}, $\CDiffPlOdd=\CDiffEPlOdd\btimes\SO(2)$.
Since $j(\SO(2)) = \torParHolom$, we see that $j(\CDiffPlOdd)=j(\CDiffEPlOdd)\btimes\torParHolom$.
This proves~\eqref{equ:kleinMeridian_ex_factor_long}.
\end{proof}

\subsection{Diffeomorphisms fixing pointwise some collection of meridians and commuting with $\inv$}
\label{sect:diff-K-fixed-on-meridians}

Let $\nclset \subset \KleinBottle$ be a compact submanifold having $\ccnt\geq1$ connected components each of which is either a meridian or a subsurface whose boundary consists of meridians.
Our aim is to describe the group $\KXMerFolDiff$ of diffeomorphisms of $\KleinBottle$ fixed on $\nclset$ and leaving invariant each meridian.
Let us emphasize, that in contrast to other groups considered in this section $\KXMerFolDiff$ is a group of diffeomorphisms of the Klein bottle $\KleinBottle$ itself (``real'' diffeomorphisms), and not the diffeomorphisms of $\Torus$ commuting with $\inv$.

Denote $\oclset = \doublecover^{-1}(\nclset)$.
Then $\oclset = \Circle\times\Yman$, where $\Yman\subset\Circle$ is a disjoint union of $2\ccnt$ subsets $\Yman_{1,0},\ldots,\Yman_{\ccnt,0},\Yman_{1,1},\ldots,\Yman_{\ccnt,1}$ each of which is either a point or a closed segment, and $\inv(\Circle\times\Yman_{i,0}) = \Circle\times\Yman_{i,1}$ and $\inv(\Circle\times\Yman_{i,1}) = \Circle\times\Yman_{i,0}$ for all $i=1,\ldots,\ccnt$.

For a subset $\Aman\subset\Circle$ we will denote by $-\Aman:=\{-w \mid w\in\Aman\}$ the subset consisting of opposite points.
Also for $s\in\bR$ denote
\begin{align*}
    \Aman_{s} &= \Circle\cap\bigl(\bR\times(-\infty;s]\bigr), &
    \Bman^{s} &= \Circle\cap\bigl(\bR\times[s;+\infty)\bigr).
\end{align*}

In particular, $\CYSubs[i,1] = -\CYSubs[i,0]$ for all $i$.
Not loosing generality one can assume that $1\ne \CYSubs$.
Then $-1\ne\CYSubs$ as well.
Hence there exists $d>0$ such that $\mathop{\cup}\limits_{i}\CYSubs[i,0] \subset \Aman_{-d}$ and $\mathop{\cup}\limits_{i}\CYSubs[i,1] \subset \Bman^{d}$.

Consider the following group:
\[
    \KCYMerFol = \uobrackets{\klnADiff}{\cap}{\TMerFolDiff}{\cap}{\diff{\Torus,\Circle\times\CYSubs}}{\KMerFolDiff}{\TCYMerFol},
\]
so it consists of diffeomorphisms of $\Torus$ sending meridians to meridians, commuting with $\inv$, and fixing $\Circle\times\CYSubs$ pointwise.
Our aim is to split it into certain subgroups.
% To formulate the main result, we need to define several subgroups and elements of $\KCYMerFol$.

1) As above, let $\KCYMerFolIs$, resp.\ $\KCYMerLP$, be the subgroup of $\KCYMerFol$ consisting of diffeomorphisms \emph{isotopic to the identity}, resp.\ \emph{preserving each meridian}.
Put
\[
    \KCYMerLPIs = \KCYMerFolIs \cap \KCYMerLP.
\]

2) Let $\tordif\in\TCYMerLPIs$ and $\cyldif\in\diff{\RxC}$ be its unique lifting fixed on $\bR\times\Yman_{\ccnt,1}$.
Thus $\cyldif(s,w) = (\delta(s,w), w)$ for some $\Cinfty$ function $\delta\colon\RxC\to\bR$.
As noted above $\cyldif$ commutes with $\covShift$, whence for each $i=1,\ldots,\ccnt$, $j=0,1$, there exists $n_{i,j}\in\bZ$ such that $\delta(s,w) = s+n_{i,j}$ on $\bR\times\CYSubs[i,j]$.
Since $\cyldif$ is fixed on $\CYSubs[\ccnt,1]$, we have that $n_{\ccnt,1} = 0$.
Moreover, the correspondence
\[
    \tordif\mapsto(n_{1,0},\ldots,n_{\ccnt,0},n_{1,1},\ldots,n_{\ccnt-1,1})
\]
is an epimorphism $\thomo\colon\TCYMerLPIs\to\bZ^{2\ccnt-1}$.

3) Suppose $\tordif\in\KCYMerLPIs$, i.e.\ it commutes with $\inv$.
Then by Lemma~\ref{lm:homo_lambda}, for every lifting $\cyldif$ of $\tordif$ there exists $n_{\cyldif}\in\bZ$ such that $\cyldif\covInv=\covShift^{n_{\cyldif}}\covInv\cyldif$.
However, in the situation described by that lemma we have that $\CYSubs=\varnothing$, so there is no ``canonical'' lifting of $\tordif$.
For that reason that number $n_{\cyldif}$ turns out to be determined by $\tordif$ only modulo $2$.
In our case $\CYSubs\ne\varnothing$ and we do have a unique lifting $\cyldif'$ fixed on $\bR\times\CYSubs[\ccnt,1]$.
The following two statements imply that $n_{\cyldif'} = n_{\ccnt,0}$ and so the correspondence $\tordif\mapsto n_{\cyldif'}$ is now a homomorphism $\KCYMerLPIs\to\bZ$.
\begin{sublemma}
Let $\tordif\in\KCYMerLPIs$ and $\cyldif\in\diff{\RxC}$ be a unique lifting of $\tordif$ fixed on $\bR\times\CYSubs[\ccnt,1]$, so $\cyldif\covInv = \covShift^{k}\covInv\cyldif$ for some $k\in\bZ$.
Then $n_{i,1} + n_{i,0} = k$ for all $i=1,\ldots,\ccnt$.
In particular, since $n_{\ccnt,1}=0$, we have that $n_{\ccnt,0} = k$.
\end{sublemma}
\begin{proof}
Note that $\cyldif\covInv(s,w) = (\delta(-s,-w),-w)$ and
\[
    \covShift^{k}\covInv\cyldif(s,w) =
    \covShift^{k}\covInv(\delta(s,w),w) =
    \covShift^{k}(-\delta(s,w),-w) =
    (-\delta(s,w) + k,-w)
\]
Hence $\delta(s,w) + \delta(-s,-w) = k$.

In particular, let $w\in\CYSubs[i,0]$, so $\cyldif(s,w) = (s+n_{i,0},w)$.
But then $-w\in\CYSubs[i,1]$ and therefore $\cyldif(s,-w) = (s+n_{i,1},-w)$.
Hence
\[
    k = \delta(s,w) + \delta(-s,-w)
      = (s+n_{i,0}) + (-s + n_{i,1}) = n_{i,0} + n_{i,1}.
    \qedhere
\]
\end{proof}

\begin{figure}[htbp!]
\includegraphics[height=5cm]{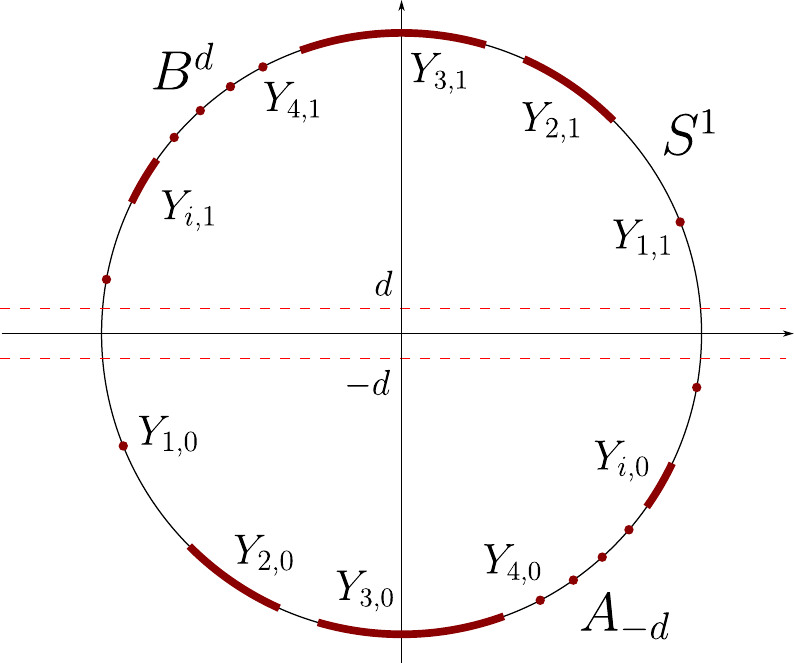}
\caption{Subsets $Y_{i,j}$}\label{fig:yij}
\end{figure}

4) We will now describe the image of $\thomo$.
Take sufficiently small $\eps>0$ such that
\begin{align*}
    &\mathop{\cup}\limits_{i}\Uman_{\eps}(\CYSubs[i,0])\subset \Aman_{-d}, &
    &\mathop{\cup}\limits_{i}\Uman_{\eps}(\CYSubs[i,1])\subset \Bman^{d},
\end{align*}
see Figure~\ref{fig:yij}.
Further, fix $\Cinfty$ functions $\hat{\nu},\hat{\mu}_1,\ldots,\hat{\mu}_{\ccnt}\colon\Circle\to[0;1]$ such that
\begin{itemize}
\item $\hat{\nu}=1$ on $\Aman_{-d}$ and $\hat{\nu}=0$ on $\Bman^{d}$;
\item $\hat{\mu}_{i} = 1$ on $\CYSubs[i,0]$ and $\hat{\mu}_{i}=0$ on $\Circle\setminus\Uman_{\eps}(\CYSubs[i,0])$ for all $i=1,\ldots,\ccnt-1$,
\end{itemize}
and define another functions $\nu,\mu_1,\ldots,\mu_{\ccnt}\colon\Circle\to[0;1]$ by
\begin{align*}
    \nu(w)     &= \tfrac{1}{2}\bigl( \hat{\nu}(w) - \hat{\nu}(-w) + 1 \bigr), &
    \mu_{i}(w) &= \hat{\mu}_{i}(w) - \hat{\mu}_{i}(-w).
\end{align*}
Then for each $i=1,\ldots,\ccnt-1$
\begin{align*}
    &\nu(w) + \nu(-w) = 1, &
    &\mu_{i}(w) + \mu_i(-w) = 0.
\end{align*}
The following statement is straightforward.

\begin{sublemma}\label{lm:tkhomo}
{\rm1)}~The following maps $\tktwist,\ykrot_1,\ldots\ykrot_{\ccnt-1}\colon\Torus\to\Torus$
\begin{align*}
    \tktwist(z,w)   &= (z e^{2\pi i \nu(w)}, w), &
    \ykrot_{i}(z,w) &= (z e^{2\pi i \mu_i(w)}, w).
\end{align*}
are diffeomorphisms belonging to $\KCYMerLPIs$.

{\rm2)}~The diffeomorphisms $\tktwist,\ykrot_1,\ldots\ykrot_{\ccnt-1}\in\diff{\RxC}$,
\begin{align*}
    \tktwist(s,w)   &= (s + \nu(w), w), &
    \ykrot_{i}(s,w) &= (s + \mu_i(w), w).
\end{align*}
are their respective unique liftings fixed on $\bR\times\CYSubs[\ccnt,1]$.

{\rm3)}~Moreover,
\begin{align*}
\thomo(\tktwist)   &= (\underbrace{1,\ldots,1}_{\ccnt-1},1, \underbrace{0,\ldots,0}_{\ccnt-1}),&
\thomo(\ykrot_{i}) &= (
        \underbrace{0,\ldots,1,\ldots,0}_{\ccnt-1}, 0,
        \underbrace{0,\ldots,-1,\ldots,0}_{\ccnt-1}
    ),
\end{align*}
where in the last formula $1$ stands at position $i$, while $-1$ stands at position $\ccnt + i$.

{\rm4)}~In particular, we obtain an epimorphism
\[
    \tkhomo\colon\KCYMerLPIs\to\bZ^{\ccnt},
    \qquad
    \tkhomo(\tordif) = (n_{1,0},\ldots,n_{\ccnt-1,0}, \ n_{\ccnt,0}).
\]
which isomorphically maps $\gen{\ykrot_1,\ldots\ykrot_{\ccnt-1},\tktwist}$ onto $\bZ^{\ccnt}$.
Hence
\[\KCYMerLPIs = \ker(\tkhomo) \rtimes\gen{\ykrot_1,\ldots\ykrot_{\ccnt-1},\tktwist}.\]
Moreover, $\ker(\tkhomo)$ is contractible.
\end{sublemma}
\begin{proof}
Statements 1)-3) are straightforward.

4) Suppose that $\tordif\in\KCYMerLPIs$ belongs to $\ker(\tkhomo)$.
This means that it has a lifting $\cyldif\in\diff{\RxC}$ fixed on $\bR\times\CYSubs$.
Then the same homotopy $\tilde{H}$ as in the proof of Lemma~\ref{lm:ker_lambda_contractible} deforms $\cyldif$ to $\id_{\RxC}$ relatively $\bR\times\CYSubs$ and commutes with $\covShift$ and $\covInv$.
Therefore it induces an isotopy between $\tordif$ and $\id_{\Torus}$ in $\KCYMerLP$, and this implies contractibility of $\ker(\tkhomo)$.
\end{proof}

\begin{sublemma}\label{lm:char_Qa_restr}
Suppose $\nclset$ contains a meridian $\Qman_{a} = \doublecover(\Circle\times\{\pm a\})$ for some $a\in\Circle$.
Let $\kldif\in\KXMerFolDiff$, $\tordif=(\zcoord,\wcoord)=\dlift(\kldif)$ be the unique lifting of $\kldif$ preserving orientation of $\Torus$, and $A = \homol(\tordif)\in\GLZ{2}$ be the matrix of the corresponding automorphism of $H_1(\Torus,\bZ)$ induces by $\tordif$.
Then the following conditions are equivalent:
\begin{enumerate}[label={\rm(\alph*)}]
\item\label{enum:lm:char_Qa_restr:pres} $\tordif$ preserves $\Circle\times\{a\}$;
\item\label{enum:lm:char_Qa_restr:fix} $\tordif$ is fixed on $\Circle\times\{a\}$;
\item\label{enum:lm:char_Qa_restr:A} $A = E$;
\item\label{enum:lm:char_Qa_restr:wcoord} $\wcoord$ preserves orientation of $\Circle$.
\end{enumerate}
\end{sublemma}
\begin{proof}
Since by assumption $\kldif\circ\doublecover=\doublecover\circ\tordif$ and $\kldif$ is fixed on $\Qman_{a}$, it follows that the restriction $\restr{\tordif}{\Circle\times\{\pm a\}}$ is a lifting of the identity map $\id_{\nclset}$, and therefore it coincides either with $\id_{\Circle\times\{\pm a\}}$ or $\restr{\inv}{\Circle\times\{\pm a\}}$.
Since $\inv$ interchanges those meridians, we see that~\ref{enum:lm:char_Qa_restr:pres} and~\ref{enum:lm:char_Qa_restr:fix} are equivalent.

The equivalence~\ref{enum:lm:char_Qa_restr:A}$\Leftrightarrow$\ref{enum:lm:char_Qa_restr:wcoord} follows from Diagram~\eqref{equ:kln:3x3}.

\ref{enum:lm:char_Qa_restr:fix}$\Leftrightarrow$\ref{enum:lm:char_Qa_restr:A}
Finally, if $\tordif$ is fixed on $\Circle\times\{\pm a\}$, then $A$ fixes the corresponding homology class $\avect{1}{0}$, and therefore $A=E$.
On the other hand, if $\tordif$ exchanges $\Circle\times\{\pm a\}$, then it also reverses their orientations, and therefore $A$ sends $\avect{1}{0}$ to $\avect{-1}{0}$.
Hence $A=-E$.
\end{proof}

\begin{sublemma}\label{lm:factor-KXMerFolDiff}
{\rm1)}~Suppose $\nclset\subset\KleinBottle$ is a single meridian, so not losing generality, one can assume that  $\doublecover^{-1}(\nclset) = \Circle\times\{\pm i\}$, so $\CYSubs = \{\pm i\}$.
Then
\[
    \dlift(\KXMerFolDiff) = \KCYMerFol \rtimes \gen{\klnYHomeo}.
\]

{\rm2)}~If $\nclset$ contains more than one meridian, then $\dlift(\KXMerFolDiff) = \KCYMerFol$.

{\rm3)}~The following exact factorization holds:
\begin{align*}
    \KCYMerFol &= \KCYMerFolIs \\ &=
    \underbrace{
            \bigl(
                \ker(\tkhomo) \rtimes
                \gen{\ykrot_{1},\ldots,\ykrot_{\ccnt-1}, \tktwist}
            \bigr)
    }_{\KCYMerLPIs = \KCYMerLP}
        \rtimes \jcoordHom(\CDiffYPlOdd).
\end{align*}
\end{sublemma}
\begin{proof}
1) Suppose $\nclset = \doublecover(\Circle\times\{\pm i\})$.
Let $\kldif\in\KXMerFolDiff$ and $\tordif=\dlift(\kldif)$.
Then $\tordif$ preserves or exchanges the meridians $\Circle\times\{\pm i\}$.
This gives a homomorphism $\pi\colon\dlift(\KXMerFolDiff) \to \bZ_{2}$ associating to each $\kldif$ the permutation of meridians $\Circle\times\{\pm i\}$.
The equivalence of conditions \ref{enum:lm:char_Qa_restr:pres} and~\ref{enum:lm:char_Qa_restr:fix} from Lemma~\ref{lm:char_Qa_restr} means that $\ker(\pi) = \KCYMerFol$.
Moreover, note that $\klnYHomeo \in \dlift(\KXMerFolDiff)$ and $\pi(\klnYHomeo) = 1$, see Remark~\ref{rem:y-diffeo}.
Therefore, $\pi$ isomorphically maps $\gen{\klnYHomeo}$ onto $\bZ_{2}$, and we get a semidirect product decomposition $\dlift(\KXMerFolDiff) = \KCYMerFol \rtimes \gen{\klnYHomeo}$.

2) Suppose $\nclset$ contains at least two meridians.
Since 
\[\KCYMerFol \subset \dlift(\KXMerFolDiff),\]
we need to prove the converse inclusion $\dlift(\KXMerFolDiff) \subset \KCYMerFol$.

Let $\kldif\in\KXMerFolDiff$ and $\tordif=(\zcoord,\wcoord)=\dlift(\kldif)$
It suffices to prove that for any pair $\pm a, \pm b\in\CYSubs$ antipodal points, $\tordif$ is fixed on $\Circle\times\{\pm a, \pm b\}$.
Let $A=\homol(\tordif)$ and $\tordif=(\zcoord, \wcoord)$ be coordinate functions of $\tordif$.
Then $\wcoord$ preserves each pair $\{\pm a\}$ and $\{\pm b\}$.

a) If $A=E$, then by Lemma~\ref{lm:char_Qa_restr}\ref{enum:lm:char_Qa_restr:A}, $\tordif$ must be fixed on $\Circle\times\{\pm a, \pm b\}$.

b) Conversely, suppose $A=-E$.
Then $\wcoord$ is an odd and reversing orientation diffeomorphism of the circle, exchanging each pair of antipodal points $\{\pm a\}$ and $\{\pm b\}$.
This contradicts to Lemma~\ref{lm:rev_or_circle}.
Hence the case $A=-E$ is impossible.

Thus $\tordif$ is fixed on $\Circle\times\{\pm a, \pm b\}$.
Since $b$ is an arbitrary point of $\CYSubs$, we obtain that $\tordif$ must be fixed on $\Circle\times\CYSubs$.

3) Let $\tordif=(\zcoord,\wcoord)\in\KCYMerFol$.
Then $\homol(\tordif) = E$, and thus $\tordif$ is isotopic to $\id_{\Torus}$ and thus belongs to $\KCYMerFolIs$.
Hence 
\[\KCYMerFol=\KCYMerFolIs.\]
This also implies that $\KCYMerLP = \KCYMerLPIs$.

Moreover, $\wcoord$ is an odd and orientation preserving diffeomorphism of $\Circle$ fixed on $\CYSubs$, so $\scoordHom(\tordif) = \wcoord \in \CDiffYPlOdd$.
On the other hand, for each $\phi\in\CDiffYPlOdd$ the diffeomorphism $\jcoordHom(\phi)(z,w) = (z,\phi(w))$ is fixed on $\CYSubs$ and belongs to $\KCYMerFol$.
This gives a semidirect product decomposition $\KCYMerFol=\KCYMerLP\rtimes\jcoordHom(\CDiffYPlOdd)$.

The final factorization of $\KCYMerLP$ is shown in Lemma~\ref{lm:tkhomo}.
\end{proof}

\section{Proofs of Theorems~\ref{th:main:maps-no-critical-points} and~\ref{th:main:maps-no-critical-points:relat}}\label{sect:proofs}
Let $\ofunc\colon\Torus\to\Circle$, $\ofunc(z,w) = w^{2\kdg}$ be a locally trivial fibration whose fiber consists of $2\kdg$ circles, for some $\kdg\geq1$.
Further, let $\inv\colon\Torus\to\Torus$, $\inv(z,w)=(\bar{z},-w)$, be an orientation reversing involution without fixed points.
Finally, let $\doublecover\colon\Torus\to\Torus/\gen{\inv} = \KleinBottle$ be the corresponding orientable double covering map.
Since $\inv$ preserves $\ofunc$, $\ofunc = \nfunc\circ\doublecover$, where $\nfunc\colon\KleinBottle\to\Circle$ is a certain locally trivial fibration whose fiber consists of $\kdg$ circles.

\subsection{Proof of Theorem~\ref{th:main:maps-no-critical-points}}
\label{sect:proof:th:rel_sdo_torus_kln}
Let Inner\eqref{equ:st_diff_incl:ids} and Outer\eqref{equ:st_diff_incl:ids} be the inner and outer subdiagrams of~\eqref{equ:st_diff_incl:ids}
We should prove that
\begin{enumerate}[label={\rm\alph*)}]
\item[a)] the inclusion Inner\eqref{equ:st_diff_incl:ids} $\subset$ Outer\eqref{equ:st_diff_incl:ids} is a homotopy equivalence;
\item[b)] diagram~Inner\eqref{equ:st_diff_incl:ids} is isomorphic to~\eqref{equ:q_i__th_q_pathcomps_klein}.
\end{enumerate}

a) The following lemma can be proved similarly to Lemma~\ref{lm:ofstab_ex_factor}, and we leave it for the reader.

\begin{sublemma}\label{lm:nfstab_ex_factor}
The groups $\dlift(\nfStab)$ and $\nSMerFolDiff := \dlift(\nfStab)\cap\klnHolom$ factor exactly into the following subgroups:
\begin{align}
    \label{equ:nfstab_ex_factor_long}
    \dlift(\nfStab) \ &= \
            (\KMerLPDiffCommList \ \btimes \ \gen{\klnMerTwist}) \ \rtimes \ \gen{\torShiftLongitK[2\kdg]},
          \\
     \label{equ:nfstab_ex_factor_shorter}
    \nSMerFolDiff \ &= \
        \{e\} \times \gen{\klnMerTwist}  \times
        \gen{\torShiftLongitK[2\kdg]}.
\end{align}
Since $\KMerLPDiffCommList$ is contractible, the inclusion $\nSMerFolDiff \subset \dlift(\nfStab)$ is a homotopy equivalence.
\end{sublemma}

Now by Theorems~\ref{th:difft2_hom_type}, \ref{th:diffKln_hom_type} and Lemmas~\ref{lm:ofstab_ex_factor} and~\ref{lm:nfstab_ex_factor} the inclusion of the following diagrams (i.e.\ dashed arrows between the inner and outer left squares of~\eqref{equ:st_diff_incl:ids}) are homotopy equivalences:
\[
\xymatrix@R=1ex{
    \ofGStab  \ar@{^(->}[r] & \torHolom  &&&
    \ofStab   \ar@{^(->}[r] & \torDiff \\
    && \ar@{^(-->}[r] & \\
    \nfGStab  \ar[uu]^-{\dlift} \ar@{^(->}[r] &
    \klnHolom \ar[uu]^-{\dlift}  &&&
    \nfStab   \ar[uu]^-{\dlift} \ar@{^(->}[r] &
    \klnDiff  \ar[uu]^-{\dlift}
}
\]
Hence by Lemma~\ref{lm:serre_fibration_homeq}, the corresponding dashed arrows $\oOincl$ and $\nOincl$ in~\eqref{equ:st_diff_incl:ids} are homotopy equivalences as well.

b) By \eqref{equ:torus_holomorph}, \eqref{equ:kleinMeridian_ex_factor_shorter}, \eqref{equ:ofstab_ex_factor_shorter}, \eqref{equ:nfstab_ex_factor_shorter} the left diagram is isomorphic to the following one:
\[
    \xymatrix@C=1.2em{
        \bigl(\torMerHolom  \times
        \gen{\torShiftLongitK[2\kdg]}\bigr) \rtimes  \gen{\torMeridTwist, \torMeridRefl}
        \ar@{^(->}[r]  &
        (\torMerHolom \times  \torParHolom) \rtimes \GLZ{2}  \\
        \gen{\klnMerTwist}  \times \gen{\torShiftLongitK[2\kdg]} \times \gen{1}
            \ar@{^(->}[r] \ar[u]^-{\dlift} &
        \bigl(\gen{\klnMerTwist} \times \torParHolom\bigr) \rtimes \gen{\klnYHomeo}
        \ar[u]_-{\dlift}
    }
\]
``Restricting'' the latter diagram to the identity path components of there groups in the right column, i.e.\ to $\torDiffId$ and $\klnDiffId$, we obtain that the following inclusion is also a homotopy equivalence:
\[
\xymatrix@R=1ex@C=1.2em{
    \torMerHolom  \times \gen{\torShiftLongitK[2\kdg]}  \ar@{^(->}[r] &
    \torMerHolom \times \torParHolom  &&&
    \ofStabIs   \ar@{^(->}[r] &
    \torDiffId \\
    && \ar@{^(-->}[r] & \\
    \gen{\klnMerTwist} \times \gen{\torShiftLongitK[2\kdg]} \ar[uu]^-{\dlift} \ar@{^(->}[r] &
    \gen{\klnMerTwist} \times \torParHolom \ar[uu]^-{\dlift}  &&&
    \nfStabIs   \ar[uu]^-{\dlift} \ar@{^(->}[r] &
    \klnDiffId  \ar[uu]^-{\dlift}
}
\]

This finally, implies that the internal diagram from~\eqref{equ:st_diff_incl:ids} is isomorphic to
\[
\xymatrix@C=7em@R=1.8em{
    \Circle \times \bZ_{2\kdg} \ar@{^(->}[r]^-{} &
    \Circle\times\Circle  \ar[r]^-{\ofunc\colon(z,w) \,\mapsto\, w^{2\kdg}} &
    \Circle  \\
    \bZ_{2\kdg}
        \ar@{^(->}[r]^-{s \,\mapsto\, e^{2\pi i (s/2\kdg)}}  \ar[u]^-{s \,\mapsto\, (1, s)} &
    \Circle
        \ar[r]^-{w \,\mapsto\, w^{2\kdg}}
        \ar[u]^-{w \,\mapsto\, (1,w)} &
    \Circle
        \ar@{=}[u]_-{\id_{\Circle}}
}
\]
which coincides with~\eqref{equ:q_i__th_q_pathcomps_klein}.
This proves Theorem~\ref{th:main:maps-no-critical-points}.

\subsection{Proof of Theorem~\ref{th:main:maps-no-critical-points:relat}}
\label{sect:proof:th:main:maps-no-critical-points:relat}
Let $\nclset\subset\KleinBottle$ be a non-empty $\nfunc$-adapted submanifold having $\ccnt$ connected components.
Then $\oclset = \doublecover^{-1}(\nclset)$ is $\ofunc$-adapted submanifold of $\Torus$ being also invariant under $\inv$.
Hence $\oclset = \Circle\times\CYSubs$, where $\CYSubs=-\CYSubs$ is a collection $2\ccnt$ mutually disjoint closed segments and points.

By Lemma~\ref{lm:ofstab_ex_factor:rel}, $\stab{\ofunc,\Circle\times\CYSubs} = \TCYMerLP$.
Hence 
\begin{gather*}
    \stabis{\ofunc,\Circle\times\CYSubs} = \TCYMerLPIs, \\
    \dlift(\stab{\nfunc,\nclset}) = \stab{\ofunc,\oclset} \cap \klnADiff  =
    \TCYMerLP  \cap \klnADiff = \KCYMerLP.
\end{gather*}
Moreover, $\KCYMerLP=\KCYMerLPIs$, so $\stab{\nfunc,\nclset} = \stabis{\nfunc,\nclset}$.
In other words, the following diagrams are isomorphic:
\[
\xymatrix{
    \stabis{\ofunc,\oclset}  \ar@{^(->}[r] &
    \stab{\ofunc,\oclset}
     \\
    \stabis{\nfunc,\nclset}  \ar@{^(->}[r] \ar[u]^-{\dlift}&
    \stab{\nfunc,\nclset} \ar[u]^-{\dlift}
}
\qquad\qquad
\xymatrix{
    \TCYMerLPIs  \ar@{^(->}[r] &
    \TCYMerLP
     \\
    \KCYMerLPIs  \ar@{=}[r] \ar@{^(->}[u]&
    \KCYMerLP \ar@{^(->}[u]
}
\]

Now by Lemma~\ref{lm:TXMerLPDiff}, the latter diagram is isomorphic to the following one:
\[
\xymatrix{
    \ker(\thomo) \rtimes\gen{\yrot_{1},\ldots,\yrot_{2\ccnt-1}}  \ar@{^(->}[r] &
    \ker(\thomo) \rtimes\gen{\yrot_{1},\ldots,\yrot_{2\ccnt-1}}\ \rtimes \ \gen{\ttwist}
    \\
    \ker(\tkhomo) \rtimes\gen{\ykrot_1,\ldots\ykrot_{\ccnt-1},\tktwist}
    \ar@{^(->}[u]^-{\dlift} \ar@{=}[r] &
    \KCYMerLPIs
    \ar@{^(->}[u]^-{\dlift}
}
\]
Moreover, by Lemmas~\ref{lm:TXMerLPDiff} and~\ref{lm:tkhomo}, $\ker(\thomo)$ and $\ker(\tkhomo)$ are contractible, and on the level of $\pi_0$ groups that diagram is isomorphic to
\[
\xymatrix@C=4em{
    \bZ^{2\ccnt-1} \ar[r]^-{x \ \mapsto \ (x,0)} &
    \bZ^{2\ccnt-1}\times \bZ \\
    \bZ^{\ccnt} \ar@{=}[r] \ar[u]^-{\gamma}  &
    \bZ^{\ccnt} \ar[u]_-{y \ \mapsto \ (\gamma(y), 0)}
}
\]
where $\gamma(a_1,\ldots,a_{\ccnt-1}, k) = (a_1,\ldots,a_{\ccnt-1}, k, k - a_1,\ldots,k - a_{\ccnt-1})$.

\section{Liftings of diffeomorphisms to orientable double coverings of nonorientable surfaces}\label{sect:lift_diff_nsurf}
In this section we discuss relations between diffeomorphism groups of nonorientable surfaces and their orientable double coverings.

\newcommand\llHom{\mathbf{L}}
\newcommand\liftllHom{\widetilde{\llHom}}
\newcommand\mmHom{\mathbf{M}}
\newcommand\liftmmHom{\widetilde{\mmHom}}

\newcommand\llloop{\lambda}
\newcommand\liftllloop{\widetilde{\llloop}}
\newcommand\mmloop{\mu}
\newcommand\liftmmloop{\widetilde{\mmloop}}

\subsection{Homotopy types of diffeomorphism groups of surfaces}
\label{sect:diff_surf_homtypes}
Let $\nsurf$ be a connected compact smooth surface (orientable or not).
A (possibly empty) compact subset $\nclset \subset \nsurf$ will be called a \term{good} submanifold of $\nsurf$ if it is a smooth submanifold such that every of its connected components is either
\begin{itemize}
\item a point in $\Int{\nsurf}$,
\item a smoothly embedded simple closed curve in $\Int{\nsurf}$ or a boundary component of $\nsurf$, or
\item a smooth subsurface such that its boundary components are as in the previous item.
\end{itemize}

The following theorem summarizes known results about the homotopy types of diffeomorphism groups of surfaces.

\begin{subtheorem}[{\rm e.g.\ \cite{Smale:ProcAMS:1959, EarleEells:JGD:1969, EarleSchatz:DG:1970, Gramain:ASENS:1973}}]
\label{th:diffid_hom_types}
Let $\nsurf$ be a compact surface and $\nclset\subset\nsurf$ be a good submanifold.
\begin{enumerate}[leftmargin=*]
\item\label{enum:th:diffid_hom_types:contractible}
The group $\diffid{\nsurf,\nclset}$ is contractible if and only if $|\nclset| > \chi(\nsurf)$, i.e.\ when $\nclset$ contains a greater number of points than the Euler characteristic $\chi(\nsurf)$ of $\nsurf$.

\item\label{enum:th:diffid_hom_types:non_contractible}
For all other cases, the homotopy types of the groups $\diffid{\nsurf,\nclset}$ are presented in the following Table~\ref{tab:homotopy-type-diffeomorphisms}.

\item\label{enum:th:diffid_hom_types:pi2_diffid}
In particular, $\pi_2\diffid{\nsurf,\nclset} = 0$ for all pairs $(\nsurf,\nclset)$.
\begin{table}[htbp]
\centering
\caption{Homotopy type of $\diffid{\surf,\nclset}$}
\label{tab:homotopy-type-diffeomorphisms}
\begin{tabular}{l | c c c c c c c}
& $D^2$ & $\Annulus$ & $\Torus$ & $\Sphere$ & $\Mobius$ & $\KleinBottle$ & $\RP{2}$
\\
\midrule
$\nclset=\varnothing$ & $\Circle$ & $\Circle$ & $\Torus$ & $\SO(3)$ & $\Circle$ & $\Circle$ & $\SO(3)$
\\
$|\nclset|=1$ & $\Circle$ & $\Singelton$ & $\Singelton$ & $\Circle$ & $\Singelton$ & $\Singelton$ & $\Circle$
\\
$|\nclset|=2$ & $\Singelton$ & $\Singelton$ & $\Singelton$ & $\Circle$ & $\Singelton$ & $\Singelton$ & $\Singelton$ \\
\end{tabular}
\end{table}
\end{enumerate}
\end{subtheorem}

Thus except for the case when $\surf=\Sphere$ or $\RP{2}$, the group $\diffid{\surf,\nclset}$ is aspherical, and its homotopy type is determined by the fundamental group $\pi_1\diffid{\surf,\nclset}$.
Let us also recall the explicit homotopy equivalences, see e.g.\ \cite[\S1.3]{Gramain:ASENS:1973}, for non-trivial cases of Table~\ref{tab:homotopy-type-diffeomorphisms}.
The case of torus and Klein bottle is considered in detail in Theorems~\ref{th:difft2_hom_type} and~\ref{th:diffKln_hom_type}.

\subsection*{1) $2$-disk}
Let $\surf = D^2 = \{|\zpt|\leq 1\}$ be the unit disk in the complex plane $\bC$.
Then, see e.g.\ \cite[\S1.3]{Gramain:ASENS:1973}, the following inclusions:
\[
    \alpha\colon\Circle\to\diffid{D^2,0} \subset \diffid{D^2},
    \quad \alpha(\apt)(\zpt) = \apt\zpt, \
\]
for $\apt\in\Circle$ and $\zpt\in D^2$, are homotopy equivalences.
Note that $\alpha$ makes a full rotation of $D^2$ and fixes the origin $0\in D^2$.

\subsection*{2) Annulus and M\"obius band}
Let $\Annulus = \Circle\times[-1;1]$ be the annulus.
Define the following the reversing orientation involution without fixed points $\inv\colon\Annulus\to\Annulus$, $\inv(\zpt,s) = (-\zpt,-s)$.
Then the quotient $\Mobius = \Annulus/\gen{\inv}$ is a M\"obius band, and the corresponding quotient map $\doublecover\colon\Annulus\to\Mobius$ is an orientable double covering for $\Mobius$.

Notice that we have the following commutative diagram:
\[
    \xymatrix{
        \centralizerpl{\inv} \ar@{^(->}[r] & \diffid{\Annulus} \\
        \Circle
            \ar[u]^-{\widetilde{\alpha}}
            \ar[r]^-{\alpha} &
        \diffid{\Mobius}
            \ar[lu]_-{\dlift}
            \ar[u]_-{\dlift}
    }
\]
in which
\[
    \widetilde{\alpha}\colon\Circle\to \centralizerpl{\inv} \subset \diffid{\Annulus},
    \quad
    \widetilde{\alpha}(\apt)(\zpt, s) = (\apt\zpt, s),
\]
and $\alpha = \dlift^{-1}\circ\widetilde{\alpha}$.
Thus $\alpha$ yields a rotation of $\Annulus$ along circles $\Circle\times s$, $s\in[-1,1]$ (similarly to the case of $2$-disk).
Moreover, these rotations commute with $\inv$, and therefore induce some ``rotation'' $\alpha$ of $\Mobius$ band.

Then due to \cite[\S1.3]{Gramain:ASENS:1973}, the $\widetilde{\alpha}$ and $\alpha$ are homotopy equivalences.
Therefore $\dlift$ is a homotopy equivalence as well.
This describes the third and sixth columns of Table~\ref{tab:homotopy-type-diffeomorphisms}.

\subsection*{3) $2$-sphere and projective plane}
Let $\Sphere = \{x^2+y^2+z^2\}$ be the unit sphere in $\bR^3$.
Similarly to the previous cases define the following the reversing orientation involution without fixed points: $\inv\colon\Sphere\to\Sphere$, $\inv(x,y,z) = (-x,-y,-z)$.
Then $\RP{2} = \Sphere/\gen{\inv}$ is the projective plane, and the corresponding quotient map $\doublecover\colon\Sphere\to\RP{2}$ is its orientable double covering.

Notice that every orthogonal map $A\in SO(3)$ leaves $\Sphere$ invariant, and thus induces a diffeomorphism $A|_{\Sphere} \in \diffid{\Sphere}$.
Moreover, since $A$ is linear, it commutes with $\inv$, and therefore it also yields a certain diffeomorphism of $\RP{2}$.
This finally gives the following commutative diagram:
\[
    \xymatrix{
        \centralizerpl{\inv} \ar@{^(->}[r] & \diffid{\Sphere} \\
        SO(3)
            \ar[u]^-{\widetilde{\alpha}}
            \ar[r]^-{\alpha} &
        \diffid{\RP{2}}
            \ar[lu]_-{\dlift}
            \ar[u]_-{\dlift}
    }
\]
where $\widetilde{\alpha}(A) = A|_{\Sphere}$, and $\alpha = \dlift^{-1}\circ\widetilde{\alpha}$.
Then again, e.g.\ by \cite[\S1.3]{Gramain:ASENS:1973}, $\widetilde{\alpha}$, $\alpha$, and therefore $\dlift$ are homotopy equivalences.
Note that for $\widetilde{\alpha}$ this was initially proved by Smale in~\cite{Smale:ProcAMS:1959}.

Further, let $SO(2)$ be the subgroup of $SO(3)$ consisting of rotations in the $xy$-plane $\bR^2$.
Then $SO(2)$ has exactly two fixed points $u=(0,0,1)$, $v=(0,0,-1) \in \Sphere$, and they represent the same point $w = \doublecover(u)=\doublecover(v) \in \RP{2}$.
Hence we get the following commutative diagram:
\[
    \xymatrix{
        \diffid{\Sphere, \{u\}} \ar@{^(->}[r] & \diffid{\Sphere, \{u,v\}} \\
        SO(2)
            \ar[u]^-{\widetilde{\alpha}}
            \ar[r]^-{\alpha} &
        \diffid{\RP{2}, \{w\}}
            \ar[u]_-{\dlift}
    }
\]
and again by \cite[\S1.3]{Gramain:ASENS:1973} all the arrows in this diagram are homotopy equivalences.

The following statement summarize injectivity of the left vertical arrow in Diagram~\eqref{equ:morphism_pik__nsdo_osdo:rp2:k_1}.
\begin{subcorollary}[{\rm\cite{Smale:ProcAMS:1959, EarleEells:JGD:1969, EarleSchatz:DG:1970, Gramain:ASENS:1973, BirmanHilden:AnnM:1973}}]
\label{cor:explicit_diffid}
Let $\nsurf$ be a nonorientable compact surface, $\doublecover\colon\osurf\to\nsurf$ be its oriented double covering, and $\nclset\subset\nsurf$ be a good submanifold.
Then $\oclset = \doublecover^{-1}(\nclset)$ is a good submanifold of $\osurf$ as well.
Moreover, consider the induced map from Corollary~\ref{cor:lift_nonor_did__or_did}:
\begin{equation}\label{equ:iota_diffid}
    \dlift\colon\diffid{\nsurf,\nclset} \to \diffid{\osurf,\oclset}.
\end{equation}

\begin{enumerate}[leftmargin=*]
\item\label{enum:cor:explicit_diffid:klein_bottle}
If $\nsurf=\KleinBottle$ is a Klein bottle, so $\osurf = \Torus$, and $\nclset=\varnothing$, then~\eqref{equ:iota_diffid} is homotopy equivalent to the inclusion $\Circle\subset\Circle\times\Circle$, $\apt \mapsto (\apt,1)$.

\item\label{enum:cor:explicit_diffid:prj_plane}
Suppose $\nsurf=\RP{2}$ is a projective plane, so $\osurf = \Sphere$.
If $|\nclset| \leq 1$, then the map $\dlift\colon\diffid{\RP{2},\nclset}\to \diffid{\Sphere,\oclset}$ is a homotopy equivalence.

\item\label{enum:cor:explicit_diffid:other}
In all other cases of $(\nsurf,\nclset)$ both groups $\diffid{\nsurf,\nclset}$ and $\diffid{\osurf,\oclset}$ are contractible, so~\eqref{equ:iota_diffid} is still a homotopy equivalence.
\end{enumerate}
\end{subcorollary}
\begin{proof}
The statement that $\oclset$ is a good submanifold of $\osurf$ is evident.

Statement~\ref{enum:cor:explicit_diffid:klein_bottle} is about the middle vertical arrow from Diagram~\eqref{equ:q_i__th_q_pathcomps_klein}.
It follows from Theorems~\ref{th:difft2_hom_type} and~\ref{th:diffKln_hom_type}, and it already proved in Theorem~\ref{th:main:maps-no-critical-points}, see Section~\ref{sect:proof:th:rel_sdo_torus_kln}.

\ref{enum:cor:explicit_diffid:other}
If $\diffid{\nsurf,\nclset}$ is not contractible, then~\eqref{equ:iota_diffid} is a homotopy equivalence due to the above items 1) and 2).

Assume that $\diffid{\nsurf,\nclset}$ is contractible, i.e.\ $\chi(\nsurf) < |\nclset|$.
Since $\doublecover$ is a double covering, $\chi(\osurf) = 2 \chi(\nsurf)$ and $|\oclset| = 2|\nclset|$, where we assume that $2\cdot\infty=\infty$.
Hence $\chi(\osurf) < |\oclset|$ as well, i.e.\ $\diffid{\osurf,\oclset}$ is also contractible.
Therefore~\eqref{equ:iota_diffid} is a homotopy equivalence, as a continuous map between contractible spaces.
\end{proof}

\section{Functions on surfaces}\label{sect:funct-on-surfaces}
In this section we recall several known results on the homotopy types of stabilizers of smooth functions on surfaces, see Theorem~\ref{th:shift_func_stabid} and Lemma~\ref{lm:homtype_stab_nonor}.
Let $\osurf$ be an orientable surface and $\ofunc\in\fclass{\osurf,\onemanif}$.

\subsection{Morse equalities}
Let $\nsurf$ be a surface (not necessarily compact), $\nfunc\in\Ci{\nsurf}{\onemanif}$ be a smooth map, and $\vfld$ be a vector field on $\nsurf$.
Say that $\vfld$ is \term{gradient-like} for $\nfunc$ if
\begin{itemize}
\item $\vfld(z) = 0$ for all $\critpt{\nfunc}$;
\item $d\nfunc(\vfld)(z)>0$ for all $z\in\nsurf\setminus\critpt{\nfunc}$.
\end{itemize}
In particular, $\vfld$ is transversal to level sets of $\nfunc$ at each regular point of $\nfunc$.

For $r>0$ let $\Circle_{r} = \{x^2+y^2=r\}$ be the circle of radius $r$ centered at the origin.
Let $\Uman\subset\bR^2$ be an open neighborhood of $0\in\bR^2$ and $\vfld$ be a vector field on $\bR^2$ for which the origin is a single zero of $\vfld$, i.e.\ $\vfld(0)=0$ and $\vfld\ne0$ on $\Uman\setminus\{0\}$.
In this case one can define the \term{index} of $0$ with respect to $\vfld$ as the degree of the map
\[
    \gamma_{r}\colon \Circle_r \to \Circle_1,
    \qquad
    \gamma_{r}(w) = \frac{\vfld(w)}{|\vfld(w)|},
\]
where $r$ is any sufficiently small $r$ such that $\Circle_{r}\subset\Uman$.
That degree does not depend on $r$ and denoted by $\vind{\vfld}{0}$.
The following lemma is easy and well known:
\begin{sublemma}\label{lm:index_of_l-saddle}
Let $\fung = \prod_{i=1}^{l} L_i \prod_{j=1}^{q} Q_j^{k_j}$ be a homogeneous  polynomial having no multiple linear factors.
Then for any gradient like vector field $\vfld$ near the origin,
$\vind{\vfld}{0} = 1 - l$.
\end{sublemma}
Recall that the number $l$ is called \term{saddle degree} and denoted by $\sdeg{0}$.
We also say that $0$ is a \term{saddle} if $\sdeg{0}\geq1$.
As a consequence of Poincar\'e-Hopf theorem we get the following analogue of Morse equalities:
\begin{sublemma}\label{lm:morse-equalities}
Let $\nsurf$ be a compact surface.
Then for any $\nfunc\in\fclass{\nsurf,\onemanif}$ we have that
\[
    \chi(\nsurf) = \sum_{z\in\critpt{\nfunc}} (1 - \sdeg{z}).
\]
\end{sublemma}

\begin{subcorollary}\label{cor:existence-of-saddles}
Let $\nsurf$ be a compact non-orientable surface and $\nfunc\in\fclass{\nsurf,\onemanif}$.
Suppose $\nfunc\colon\nsurf\to\onemanif$ has at least one critical point.
Then it also has a saddle.
\end{subcorollary}
\begin{proof}
Suppose that $\nfunc$ has $k\geq1$ critical points, and each of them is a $0$-saddle, i.e.\ a local extreme.
Then by Lemma~\ref{lm:morse-equalities}, 
\[\chi(\nsurf) = \sum\limits_{z\in\critpt{\nfunc}} (1 - \sdeg{z}) = k \geq 1.\]
This is possible only if $\chi(\nsurf) = k = 1$, i.e.\ $\nsurf$ is a projective plane.
But then $\nfunc$ must have at least two local extremes: local minimum and local maximum, which contradicts to the assumption that $k=1$
\end{proof}

\subsection{Hamiltonian-like vector fields}
\begin{subdefinition}
Let $\fung\colon\bR^2\to\bR$ be a non-zero real homogeneous polynomial having \emph{no multiple linear factors}, as in Axiom~\ref{cond:H}, so $\fung = \prod_i L_i \prod_j Q_j^{k_j}$, where $L_i(x,y) = a_i x + b_i y$ and $Q_j = c_j x^2 + d_j xy + e_j y^2$ are non-zero real polynomials, $k_j\geq1$, each $Q_j$ is irreducible over $\bR$, and $L_{i}/L_{i'}$ and $Q_{j}/Q_{j'}$ are not constant for $i\ne i'$ and $j\ne j'$.
Note that the partial derivatives $\fung'_{x}$ and $\fung'_{y}$ are divided by $Q = \prod_j Q_j^{k_j-1}$.
Then the following vector field:
\[
    H_g = - \frac{\fung'_y}{Q} \frac{\partial}{\partial x} + \frac{\fung'_x}{Q} \frac{\partial}{\partial y}
\]
will be called the \term{reduced Hamiltonian} vector field of $\fung$.
\end{subdefinition}

\begin{subdefinition}\label{def:ham_like}
% Let $\osurf$ be an orientable surface and $\ofunc\in\fclass{\osurf,\onemanif}$.
A vector field $\vfld$ on $\osurf$ will be called \term{Hamiltonian-like for $\ofunc$} whenever it has the following three properties:
\begin{enumerate}[label={\rm(H\arabic*)}]
\item\label{enum:ham_like:const_along_oribts}
$d\ofunc(\vfld)=0$, that is $\ofunc$ takes constant values along orbits of $\vfld$;
\item\label{enum:ham_like:zeros}
$\vfld(z)=0$ for some point $z\in\osurf$ if and only if $z$ is a critical point of $\ofunc$;
\item\label{enum:ham_like:normal_form}
for each critical point $z$ of $\ofunc$ there is a coordinate representation
\[
    \fung\colon(\bR^2,0)\to(\bR,0),
    \qquad
    \fung=\prod_i L_i \prod_j Q_j^{k_j},
 \]
of the germ $(\ofunc,z)$ being a homogeneous real polynomial of two variables having \term{no multiple linear factors} and in those coordinates $\vfld$ coincides with the reduced Hamiltonian vector field $H_g$ of $\fung$ near $0\in\bR^2$.
\end{enumerate}
\end{subdefinition}

Notice that $\ofunc$ induces a partition of $\osurf$ whose elements are critical points of $\ofunc$ and connected components of the sets $\ofunc^{-1}(c) \setminus\critpt{\ofunc}$, $c\in\bR$.
This partition exactly coincides with the orbits of each Hamiltonian-like flow $\flow$ for $\ofunc$.
In particular, due to Axiom~\ref{cond:B}, every Hamiltonian-like vector field is tangent to $\partial\osurf$, and therefore it generates a flow $\flow\colon\rnumbers\times\osurf\to\osurf$ which will also be called \term{Hamiltonian-like}.

Suppose $\inv\colon\osurf\to\osurf$ is an orientation reversing involution without fixed points.
It defines a free action of $\bZ_{2}$ so that $\nsurf = \osurf/\gen{\inv}$ is a nonorientable surface and the corresponding quotient map $\doublecover\colon\osurf\to\nsurf$ is an orientable double covering for $\nsurf$.

A vector field $\vfld$ on $\osurf$ will be called \term{$\inv$-skew-symmetric} if $\inv^{*}\vfld=-\vfld$.
Suppose $\vfld$ is tangent to $\partial\osurf$ and let $\flow\colon\rnumbers\times\osurf\to\osurf$ be the flow on $\osurf$ generated by $\vfld$.
Then it is easy to see that the $\inv$-skew-symmetry of $\vfld$ is equivalent to the following property of $\flow$:
\[
    \flow[t]\circ\inv=\inv\circ\flow[-t], \quad t\in\bR.
\]
Such a flow $\flow$ will be also called \term{$\inv$-skew-symmetric}.

\begin{sublemma}\label{lm:ainv_plus_a_0}
Let $\inv\colon\osurf\to\osurf$ be an orientation reversing involution without fixed points, and $\flow\colon\osurf\times\bR\to\osurf$ be some $\inv$-skew-symmetric flow.
Let also $\alpha\in\Ci{\osurf}{\bR}$ be such that $\flow[\alpha]$ commutes with $\inv$, and $\beta = \alpha\circ\inv + \alpha$.
Then $\flow[\alpha\circ\inv] = \flow[-\alpha]$ and $\flow[\beta] = \id_{\osurf}$.
\end{sublemma}
\begin{proof}
Since $\inv^2=\id_{\osurf}$, then the assumption that $\flow[\alpha]$ commutes with $\inv$ is equivalent to the identity $\inv\circ\flow[\alpha]\circ\inv=\flow[\alpha]$.
Hence for each $x\in\osurf$ we have that
\begin{align*}
\flow(x,-\alpha(x)) &=
\flow[-\alpha](x) =
\inv\circ\flow[-\alpha]\circ\inv(x) =
\inv\circ\flow[-\alpha\circ\inv(x)](\inv(x)) \\ &=
\flow[\alpha\circ\inv(x)]\circ\inv(\inv(x)) =
\flow(x,\alpha\circ\inv(x)).
\end{align*}
This proves that $\flow[\alpha\circ\inv] = \flow[-\alpha]$.

Further note that $\beta = \alpha\circ\inv - (-\alpha)$.
Hence, if $x$ is a non-periodic point, we must have $\alpha\circ\inv(x) = -\alpha(x)$, i.e.\ $\beta(x)=0$, and thus $\flow(x,\beta(x))=x$.
On the other hand, if $x$ is periodic of period $\theta_x$, then 
\[\alpha\circ\inv(x) - (-\alpha(x)) = \beta(x) = n\theta_x\]
for some $n\in\bZ$, whence $\flow(x,\beta(x))=\flow(x,n\theta_x)=x$.
Thus $\flow[\beta]$ is fixed on the open and everywhere dense set $\osurf\setminus\critpt{\ofunc}$ of non-fixed points of $\flow$.
Hence $\flow[\beta]$ must be fixed on all of $\osurf$, i.e.\ $\flow[\beta] = \id_{\osurf}$.
\end{proof}

\subsection{Stabilizers of functions}

\begin{sublemma}[{\rm\cite[Lemma~5.1]{Maksymenko:AGAG:2006} or \cite[Lemma~16]{Maksymenko:ProcIM:ENG:2010}}]
For each $\ofunc\in\fclass{\osurf,\onemanif}$ there exists a Hamiltonian-like vector field $\vfld$.
Moreover, for every orientation reversing involution $\inv\colon\osurf\to\osurf$ without fixed points one can choose $\vfld$ to be $\inv$-skew-symmetric.
\end{sublemma}

Let $\vfld$ be some Hamiltonian-like vector field for $\ofunc$, and $\flow\colon\osurf\times\bR\to\osurf$ be the flow generated by $\vfld$.
Given a $\Cinfty$ function $\alpha\colon\osurf\to\bR$ define the following map
\[
    \flow[\alpha]\colon\osurf\to\osurf,
    \qquad
    \flow[\alpha](x) = \flow(x,\alpha(x)).
\]
We will call $\flow[\alpha]$ the \term{shift along orbits of $\flow$ via $\alpha$}, and $\alpha$ will be called in turn a \term{shift function} for $\flow[\alpha]$.
This gives the following map
\[
    \shmap\colon\Ci{\osurf}{\bR}\to\Ci{\osurf}{\osurf},
    \qquad
    \shmap(\alpha) = \flow[\alpha],
\]
which we will call the \term{shift map} along orbits of $\flow$.

Consider also the following \term{convex} subset of $\Ci{\osurf}{\bR}$:
\[
    \ShFDiff{\vfld} = \{ \alpha\in\Ci{\osurf}{\bR} \mid d\alpha(\vfld) > -1 \},
\]
where $d\alpha(\vfld)\colon\osurf\to\bR$ is the Lie derivative of $\alpha$ along $\vfld$.
Also for a $\ofunc$-adapted submanifold $\oclset \subset \osurf$ let
\[
    \ShFDiff{\vfld,\oclset} = \{ \alpha\in\ShFDiff{\vfld} \mid \alpha=0 \ \text{on} \ \Cl{\oclset \setminus \critpt{\ofunc}} \}
\]
be the set of functions from $\ShFDiff{\vfld}$ vanishing on $\oclset$ perhaps except for its isolated points (being thus critical points of $\ofunc$).
Note that $\ShFDiff{\vfld,\oclset}$ is also \term{convex}.

\begin{subtheorem}[{\rm\cite[Theorem~3.7]{Maksymenko:OsakaJM:2011}}]
\label{th:shift_func_stabid}
Let $\osurf$ be an orientable compact surface, $\ofunc\in\fclass{\osurf,\onemanif}$, $\vfld$ be some Hamiltonian-like vector field for $\ofunc$, and $\shmap\colon\alpha\mapsto\flow[\alpha]$ be the corresponding shift map along orbits of the flow $\flow$ generated by $\vfld$.
Suppose $\ofunc$ has at least one saddle critical point (i.e.\ being not a local extreme).
Then $\ShFDiff{\vfld} = \shmap^{-1}\bigl(\ofStabId\bigr)$ and the restriction map $\restr{\sh}{\ShFDiff{\vfld}}\colon \ShFDiff{\vfld} \to \ofStabId$ is a \term{homeomorphism}, and thus $\ofStabId$ is contractible.

Moreover, $\shmap(\ShFDiff{\vfld,\oclset}) = \stabid{\ofunc,\oclset}$ for each $\ofunc$-adapted submanifold $\oclset\subset\osurf$.
Hence $\stabid{\ofunc,\oclset}$ is contractible as well.
\end{subtheorem}

Let $\doublecover\colon\osurf\to\nsurf$ be an oriented double covering of a connected nonorientable compact surface $\nsurf$, and $\inv\colon\osurf\to\osurf$ be the corresponding reversing orientation involution without fixed points so that $\nsurf = \osurf/\gen{\inv}$ and $\doublecover\colon\osurf\to\nsurf$ is the quotient map.
Let also $\nfunc\in\fclass{\nsurf,\onemanif}$ and $\ofunc = \nfunc\circ\doublecover$.
Since the covering map $\doublecover$ is a local diffeomorphism, it follows that $\ofunc\in\fclass{\osurf,\onemanif}$, i.e.\ it satisfies Axioms~\ref{cond:B} and~\ref{cond:H}.
Moreover, if $\nclset\subset\nsurf$ is a $\nfunc$-adapted submanifold, then $\oclset = \doublecover^{-1}(\nclset)$ is a $\ofunc$-adapted submanifold of $\osurf$.

Take any $\inv$-skew-symmetric Hamiltonian-like vector field $\vfld$ for $\ofunc$, and let $\shmap\colon\alpha\mapsto\flow[\alpha]$ be the corresponding shift map along orbits of the flow $\flow$ generated by $\vfld$.
% Let also $\nclset\subset\nsurf$ be a $\nfunc$-adapted submanifold.
Consider the lifting map $\dlift\colon\stabid{\nfunc} \to \ofStabId$ associating to each $\ndif\in\stabid{\nfunc}$ its unique preserving orientation lifting which commutes with $\inv$ (i.e.\ belongs to the centralizer $\centralizerpl{\inv}$ of $\inv$ in $\diff{\osurf}$).
Since $\dlift\bigl( \stab{\nfunc} \bigr)=\ofStab \cap \centralizerpl{\inv}$ it follows that
\[
    \dlift\bigl( \stabid{\nfunc} \bigr)
        \subset
    \ofStabId \cap \centralizerpl{\inv}.
\]
Define also the following \term{convex} subset of $\ShFDiff{\vfld}$:
\[
    E_{0} := \{ \alpha\in\ShFDiff{\vfld} \mid \alpha \circ\inv + \alpha = 0 \}.
\]
More generally, for a subset $\oclset\subset\osurf$ let
\[
    E_{0,\oclset} := E_{0} \cap \ShFDiff{\vfld,\oclset}.
\]

\begin{sublemma}[{\rm\cite[Lemma~4.9]{Maksymenko:AGAG:2006}}]
\label{lm:homtype_stab_nonor}
Suppose that $\nfunc$ has at least one saddle critical point.
Then $\dlift \bigl(\stabid{\nfunc}\bigr) = \shmap(E_{0}) = \ofStabId \cap \centralizerpl{\inv}$ and the restriction $\restr{\shmap}{E_0}\colon E_0 \to \dlift \bigl(\stabid{\nfunc}\bigr)$ is a homeomorphism.
In particular, $\stabid{\nfunc}$ is contractible.
\end{sublemma}
\begin{subcorollary}\label{cor:homtype_stab_nonor:rel}
Let $\nclset$ be a $\nfunc$-adapted submanifold $\nclset$ of $\nsurf$, and $\oclset=\doublecover^{-1}(\nclset)$.
Then
\[
    \dlift \bigl(\stabid{\nfunc,\nclset}\bigr) =
    \shmap(E_{0,\oclset}) = \stabid{\ofunc,\oclset} \cap \centralizerpl{\inv}.
\]
Hence $\stabid{\nfunc,\nclset}$ is contractible as well since $E_{0,\oclset}$ is convex.
\end{subcorollary}
\begin{proof}
By Theorem~\ref{th:shift_func_stabid} and Lemma~\ref{lm:homtype_stab_nonor} the shift map $\sh$ induces homeomorphism between the following diagrams:
\[
\xymatrix@R=1.5ex{
    E_{0} \ar@{^(->}[r] &    \ShFDiff{\vfld} &&&
    \ofStabId \cap \centralizerpl{\inv} \ar@{^(->}[r] & \ofStabId
     \\
     && \ar[r]^-{\sh} & \\
    E_{0,\oclset} = E_{0} \cap \ShFDiff{\vfld,\oclset} \ar@{^(->}[r] \ar@{^(->}[uu] &
    \ShFDiff{\vfld,\oclset}  \ar@{^(->}[uu] &&&
    \stabid{\ofunc,\oclset} \cap \centralizerpl{\inv} \ar@{^(->}[r] \ar@{^(->}[uu] &
    \stabid{\ofunc,\oclset} \ar@{^(->}[uu]
}
\]
In particular, $\shmap(E_{0,\oclset}) = \stabid{\ofunc,\oclset} \cap \centralizerpl{\inv}$.
It is also clear that \[ \dlift(\stabid{\nfunc,\nclset}) \subset \stabid{\ofunc,\oclset} \cap \centralizerpl{\inv}.\]
Hence we need to verify the inverse inclusion.

Let $\tordif\in\stabid{\ofunc,\oclset} \cap \centralizerpl{\inv} = \shmap(E_{0,\oclset})$.
This means that $\tordif = \flow[\alpha]$ for a unique $\Cinfty$ function $\alpha\colon\osurf\to\bR$ such that $\alpha+\alpha\circ\inv = 0$ and $\alpha=0$ on $\oclset$.

Moreover, $\tordif=\dlift(\kldif)\in\centralizerpl{\inv} = \dlift(\klnDiff)$ for some $\kldif\in\klnDiff$.
We need to show that $\kldif\in\stabid{\nfunc,\nclset}$.

Consider the following isotopy 
\[
    \tilde{H}\colon\osurf\times[0;1]\to\osurf, 
    \qquad 
    \tilde{H}(x,t) = \flow[t\alpha](x) = \flow(x,t\alpha(x)),
\]
connecting $\tilde{H}_1 = \tordif$ with $\tilde{H}_0=\id_{\osurf}$.
Note that $(t\alpha) + (t\alpha)\circ\inv = 0$ and $t\alpha=0$ on $\oclset$ as well.
Hence $\tilde{H}_t$ preserves $\ofunc$, commutes with $\inv$ and fixes $\oclset$ pointwise.
Therefore it induces an isotopy $H\colon\nsurf\times[0;1]\to\nsurf$ between $H_1=\kldif$ and $H_0=\id_{\nsurf}$ preserving $\nfunc$ and fixed on $\nclset$.
Hence $\kldif\in\stabid{\nfunc,\nclset}$.
\end{proof}

\section{Proof of Theorem~\ref{th:main:maps-with-critical-points}}\label{sect:ptoof:th:main:maps-with-critical-points}
Let $\nsurf$ be a connected compact nonorientable surface, $\doublecover\colon\osurf\to\nsurf$ be an oriented double covering of $\nsurf$, and $\inv\colon\osurf\to\osurf$ be the corresponding smooth orientation reversing involution without fixed points generating the group $\bZ_{2}$ of covering transformations of $\osurf$, i.e.\ $\doublecover\circ\inv=\doublecover$ and $\inv^2 = \id_{\osurf}$.
Let also $\centralizerpl{\inv} \subset \diff{\osurf}$ be the subgroup consisting of diffeomorphisms commuting with $\inv$ and preserving orientation.
Then, by Lemma~\ref{lm:lift_nonor_diff}, we have an isomorphism of topological groups $\dlift\colon\diff{\nsurf}\to\centralizerpl{\inv}$ associating to each $\ndif\in\diff{\nsurf}$ its unique lifting $\odif\in\diff{\osurf}$ which also preserves orientation, so $\doublecover\circ\odif=\ndif\circ\doublecover$.

Further let $\nfunc\in\fclass{\nsurf,\onemanif}$ be a map having at least one critical point, $\ofunc = \nfunc\circ\doublecover\in\fclass{\osurf,\onemanif}$, $\nclset\subset\nsurf$ be a $\nfunc$-adapted submanifold, and $\oclset=\doublecover^{-1}(\nclset)$.

Fix any $\inv$-skew-symmetric Hamiltonian-like vector field $\vfld$ for $\ofunc$ and $\flow\colon\osurf\times\bR\to\osurf$ be the corresponding flow generated by $\vfld$.

1) We need to prove that \emph{$\stabid{\nfunc,\nclset}$ and $\stabid{\ofunc,\oclset}$ are contractible}.
As $\nfunc$ has critical points, we get from Corollary~\ref{cor:existence-of-saddles} that $\nfunc$ has a critical point $z$ being not a local extreme.

Further let $\ofunc = \nfunc\circ\doublecover\in\Ci{\osurf}{\onemanif}$, $\nclset\subset\nsurf$ be a $\nfunc$-adapted submanifold, and $\oclset=\doublecover^{-1}(\nclset)$.
Then $\doublecover^{-1}(z)$ consists of two critical points of $\ofunc$ being not local extremes.
Therefore, by Theorem~\ref{th:shift_func_stabid}, the corresponding shift map $\sh\colon\ShFDiff{\vfld}\to\stabid{\ofunc}$, $\sh(\alpha) = \flow[\alpha]$, is a homeomorphism.
Moreover, it homeomorphically maps $\ShFDiff{\vfld,\oclset}$ onto $\stabid{\ofunc,\oclset}$.
In particular, $\stabid{\ofunc,\oclset}$ is contractible.
Finally, by Corollary~\ref{cor:homtype_stab_nonor:rel}, $\stabid{\nfunc,\nclset}$ is contractible as well.

2) Contractibility of $\stabid{\ofunc,\oclset}$ and $\stabid{\nfunc,\nclset}$ implies that $\pi_{k}\stabis{\nfunc,\nclset} = \pi_{k}\stabis{\ofunc,\oclset}=0$ for $k\geq1$, and in the Diagram~\eqref{equ:morphism_pik__nsdo_osdo:rp2:k_geq_2}
\[
\xymatrix{
    \pi_k\diffid{\osurf,\oclset}  \ar[r]^-{\actmap_{\ofunc}} &
    \pi_k\orbsub{\ofunc}{\ofunc,\oclset}
     \\
    \pi_k\diffid{\nsurf,\nclset}  \ar[u]^-{\dlift} \ar[r]^-{\actmap_{\nfunc}} &
    \pi_k\orbsub{\nfunc}{\nfunc,\nclset} \ar[u]^-{\flift}
}
\]
the horizontal arrows are isomorphisms.
Moreover, by Corollary~\ref{cor:explicit_diffid}, the left vertical arrow $\dlift$ is an isomorphism as well.
Hence the right vertical arrow $\flift$ is also an isomorphism.

3) Let us show that \emph{$\dlift_0\colon\pi_0\stabis{\nfunc,\nclset}\to\pi_0\stabis{\ofunc,\oclset}$ is injective.}
Indeed, let $\kldif\in\stabis{\nfunc,\nclset}$ be such that $\dlift_0([\kldif]) = 0\in\pi_0\stabis{\ofunc,\oclset}$.
In other words, the lifting $\dlift(\kldif)\in\stabid{\ofunc,\oclset} \cap \centralizerpl{\inv}$.
But by Corollary~\ref{cor:homtype_stab_nonor:rel},
\[
    \stabid{\ofunc,\oclset} \cap \centralizerpl{\inv}
    = \dlift \bigl(\stabid{\nfunc,\nclset}\bigr).
\]
Since $\dlift$ is injective, we see that $\kldif = \dlift^{-1}(\dlift(\kldif))\in\stabid{\nfunc,\nclset}$.

4) Consider the final part of~\eqref{equ:morphism_pik__nsdo_osdo}:
\[
\xymatrix@R=1.6em{
    0\ar[r]  &
    \pi_1\diffid{\osurf,\oclset}
        \ar[r]^-{\actmap_{\ofunc}} &
    \pi_1\orbsub{\ofunc}{\ofunc,\oclset} \ar@{->>}[r]^-{\partial} &
    \pi_{0}\stabis{\ofunc,\oclset}
     \\
    0\ar[r] \ar@{=}[u] &
    \pi_1\diffid{\nsurf,\nclset}
        \ar[r]^-{\actmap_{\nfunc}}
        \ar[u]^-{\dlift} &
    \pi_1\orbsub{\nfunc}{\nfunc,\nclset} \ar[u]^-{\flift} \ar@{->>}[r]^-{\partial} &
    \pi_{0}\stabis{\nfunc,\nclset}  \ar[u]^-{\dlift}
}
\]
Since the left vertical arrow is an epimorphism (even an isomorphism), while both arrows $\dlift$ are monomorphisms, then by Four lemma the arrow $\flift$ is a monomorphism as well.
This completes the proof of Theorem~\ref{th:main:maps-with-critical-points}.

\subsection*{Tool use}
For preparation of this paper the authors used text editors (VS Code, TexMaker) with their grammar- and spell-checking extensions, and the AI assistant Claude (Anthropic).
Their use was limited to language and consistency checking: verifying grammar and reviewing the formulations and proofs for correctness.